\documentclass[11pt]{amsart}
\usepackage{nicematrix}
\usepackage{amsmath,amsthm,amssymb,hyperref,enumerate,xcolor}
\usepackage{mathrsfs}

\usepackage{amsaddr}
\usepackage[all]{xy}
\usepackage[margin=1in]{geometry}

\usepackage{scrextend}
\newtheorem{thm}{Theorem}[section]
\newtheorem{cor}[thm]{Corollary}
\newtheorem{lem}[thm]{Lemma}
\newtheorem{prop}[thm]{Proposition}
\newtheorem{conj}[thm]{Conjecture}

\theoremstyle{definition}
\newtheorem{definition}[thm]{Definition}
\newtheorem{rmk}[thm]{Remark}
\newtheorem{notation}[thm]{Notation}
\newtheorem{example}[thm]{Example}

\def\Res{\mathrm{Res}}

\def\LCM{\mathrm{LCM}}
\def\diag{\mathrm{diag}}

\def\lt{\mathrm{LT}}

\def\Hilb{\mathrm{Hilb}}

\def\Tr{\mathrm{Tr}}

\def\F{\mathbb F}

\def\Ycal{\mathcal Y}
\def\Pcal{\mathrm{Prim}}
 
\def\Sq{\mathrm{Sq}}

\def\GL{\mathrm{GL}}  
\def\SL{\mathrm{SL}}

\def\Bcal{\mathcal{B}}

\def\Qcal{\mathcal{Q}}

\def\D{\mathbf{D}}
\def\R{\mathbf{R}}
\def\Pb{\mathbf{P}}

\def\Pa{\mathrm{P}} % parabolic
\def\Bo{\mathrm{B}} % Borel
 
\newcommand{\bmt}[1]{\begin{bmatrix}#1\end{bmatrix}}
\newcommand{\vmt}[1]{\begin{vmatrix}#1\end{vmatrix}}

\begin{document}
	\title[A proof of the Lewis-Reiner-Stanton conjectures]{A proof of the Lewis-Reiner-Stanton conjectures on invariants of polynomial rings modulo Frobenius powers}
	\author[Ha]{Le Minh Ha}
	\address{Faculty of Mathematics-Mechanics-Informatics, University of Science, Vietnam National University, Hanoi}
    \email{leminhha@hus.edu.vn}
	\author[Hai]{Nguyen Dang Ho Hai}
	\address{Department of Mathematics, College of Sciences, University of Hue, Vietnam}
	\email{ndhhai@husc.edu.vn}
	\begin{abstract}
For each parabolic subgroup $\Pa$ of the general linear group $\GL_n(\F_q)$, a conjecture due to Lewis, Reiner and Stanton predicts a closed formula for the Hilbert series of the invariant space $\Qcal_m(n)^{\Pa}$, where $\Qcal_m(n)$ is the truncated polynomial ring $\F_q[x_1,\ldots,x_n]/(x_1^{q^m},\ldots,x_n^{q^m})$. In a previous paper, we proved this conjecture for the Borel subgroup $\Bo$ by constructing an explicit linear basis for $\Qcal_m(n)^{\Bo}$. We also proposed in that paper a refined version of the conjecture, which describes an explicit basis for the invariant space of each parabolic subgroup. In this paper, we prove this refined version, first for the full general linear group, and then for all of its parabolic subgroups. As an application, we show that for $q>2$ the coinvariant algebra of $\GL_n(\F_q)$ has no invariant in positive degree. It follows that for such $q$ the Hilbert ideal, the ideal of generalized invariants and the ideal of stable invariants of $\GL_n(\F_q)$ all coincide. The first two of these ideals in fact coincide over every finite field. 
\end{abstract}
	\maketitle
	
	\tableofcontents	
 	\section{Introduction and Statement of Results}\label{sec: introduction}
In this paper, we prove a family of conjectures due to Lewis, Reiner and Stanton \cite{LewisReinerStanton2017} about the invariants of the general linear group $\GL_n(\F_q)$, and of its parabolic subgroups, acting on a polynomial algebra modulo Frobenius powers. What we obtain is more precise than what the conjectures predict. The conjectures give the Hilbert series of the invariant rings, while we construct explicit bases for these rings. In this way we also prove the refined conjecture proposed in \cite{HHN-TAMS}, for every parabolic subgroup, in every rank, and for all values of the parameters. We then apply these bases to the coinvariant algebra of $\GL_n(\F_q)$, and prove a further conjecture concerning its ideals of stable and generalized invariants over every finite field $\F_q$, except for the case when $q=2$. Over $\F_2$, our preliminary calculation indicates that the stable invariant ideals can be quite complicated, and deserve further investigation.  

Let $\F_q$ denote the finite field of $q$ elements, where $q$ is a power of a prime $p$, and let $S = \F_q[x_1,\ldots,x_n]$ denote the polynomial algebra on generators $x_i$ of degree one. The general linear group $\GL_n := \GL_n(\F_q)$ acts on $S$ by linear substitution of the variables, namely  
\begin{equation}\label{eq: G action on S}
    g \cdot f(x_1,\ldots,x_n)=f(g x_1,\ldots,g x_n),
\end{equation}
where $g x_j=\sum_{i=1}^n g_{ij}x_i$ for each $g =(g_{ij})\in \GL_n(\F_q)$.
A celebrated theorem due to Dickson \cite{Dickson11} says that the ring of invariants is again a polynomial algebra,
\begin{equation}\label{eq: Dickson algebra}
    S^{\GL_n} = \F_q[Q_{n,0},\ldots,Q_{n,n-1}],
\end{equation}
on the Dickson invariants $Q_{n,i}$, which are constructed explicitly as bialternants (see \S\ref{sec: dickson}). This invariant ring, denoted as $\D_n$, is one of the basic objects of modular invariant theory, and it has become part of the standard toolbox in algebraic topology and in group cohomology.

For a positive integer $m$, let $I_{n,m} = (x_1^{q^m},\ldots,x_n^{q^m})$ denote the $m$-th Frobenius power ideal of the polynomial ring in $n$ variables $\mathbb{F}_q [x_1, \ldots, x_n]$, and let
\begin{equation}\label{eq: truncated ring}
    \Qcal_m(n) = \F_q[x_1,\ldots,x_n]/I_{n,m},
\end{equation}
denote the associated truncated polynomial ring. Since $I_{n,m}$ is stable under the action of $\GL_n$, this action descends to an action on the quotient $\Qcal_m(n)$. Despite its simple definition, this object exhibits a rich structure, and has attracted considerable interest well beyond  the field of invariant theory. For example, Kuhn drew on its $\GL_n$-module structure in his analysis \cite{Kuhn1987} of the rank of the Morava $K$-theory of finite groups. When $q=2$, the ring $\Qcal_m(n)$ can be identified with the mod-$2$ cohomology of the $n$-fold product of the truncated real projective space $\mathbb{R}P^{2^m-1}$. The actions of $\GL_n$ and the Steenrod algebra on this ring have consequently been the subject of extensive study in algebraic topology; see for example, Boardman \cite{Boardman1993} and Meyer and Smith \cite{meyer2005poincare}. More recently, Deng \cite{Deng_2023} has investigated invariants and coinvariants of truncated polynomial rings in connection with the study of torsion classes in the cohomology of $\SL_2(\mathbb{Z})$.
 
It is now evident that considering the symmetric group on $n$ letters as the limit when $q \to 1$ of the general linear groups $\GL_n(\F_q)$ is not merely a convenient analogy, but a very useful generalization. Moreover, the hidden symmetry of many combinatorial objects can be revealed once these objects are placed in the representation theory and the invariant theory of $\GL_n(\F_q)$. In a 2004 paper, Reiner, Stanton and White \cite{ReinerStantonWhite2004} introduced the \emph{cyclic sieving phenomenon} as a general framework for situations of this kind. It encodes the symmetry of a finite set under a cyclic action through the evaluation of a generating function at roots of unity, often with a deep connection to geometry and representation theory.

The invariant rings of the parabolic subgroups of $\GL_n$ acting on the polynomial ring $\mathbb{F}_q [x_1, \ldots, x_n]$  were also known, see Hewett \cite{Hewett96} and Kuhn-Mitchell \cite{Kuhn1986}. The structure of the invariant ring of $\Qcal_m(n)$, on the other hand, remained largely mysterious until the work of Lewis, Reiner and Stanton \cite{LewisReinerStanton2017}, who approached it from a completely new perspective. 

In their investigation of the cyclic sieving phenomenon, and of analogues of the $q$-Catalan and $q$-Fuss-Catalan numbers in the representation theory of rational Cherednik algebras, Lewis, Reiner and Stanton \cite{LewisReinerStanton2017} proposed a remarkable family of conjectures about the Hilbert series of the invariant subspaces of $\Qcal_m(n)$ under the action of the parabolic subgroups of $\GL_n$. To state them, let $\alpha = (\alpha_1,\ldots,\alpha_\ell)$ be a composition of $n$, that is, an ordered sequence of positive integers whose sum equals $n$, and write $\bar\alpha_i = \alpha_1 + \cdots + \alpha_i$ for its partial sums. Following Reiner and Stanton \cite{Reiner-Stanton2010}, the $(q,t)$-multinomial coefficient is a refinement of the usual binomial and $q$-binomial coefficients, defined by the formula: 
\begin{equation}\label{eq: (q,t)-mult coeff}
\bmt{n\\ \alpha}_{q,t} = \frac{\prod_{j=0}^{n-1}\bigl(1-t^{q^n-q^{j}}\bigr)}{\prod_{i=1}^{\ell}\prod_{j=1}^{\alpha_i}\bigl(1-t^{q^{\bar\alpha_i}-q^{\bar\alpha_i-j}}\bigr)}.
\end{equation}
For example, if $k \leq n$, then  
\begin{equation}\label{eq: (q,t) binom coeff}
    \bmt{n\\ k}_{q,t} = \frac{(1-t^{q^n-1}) \ldots (1-t^{q^n-q^{k-1}})}{(1-t^{q^k-1}) \ldots (1-t^{q^k-q^{k-1}})}, 
\end{equation}
which is the Hilbert series of the quotient ring of the invariant ring $S^{\Pa_{(k,n-k)}}$ under the parabolic subgroup corresponding to the partition $(k,n-k)$, by the ideal generated by $\GL_n$-invariants with zero constant term. 

Write $\Pa_\alpha$ for the parabolic subgroup of $\GL_n$ associated with $\alpha$, that is, the group of all block upper triangular matrices with invertible diagonal
blocks of sizes $\alpha_1,\ldots,\alpha_\ell$. The main conjecture of Lewis, Reiner and Stanton reads as follows.
\begin{conj}[Parabolic conjecture, {\cite[1.5]{LewisReinerStanton2017}}]\label{conj: LRS parabolic}
The Hilbert series of the graded $\F_q$-vector space $\Qcal_m(n)^{\Pa_\alpha}$ equals
\[
C_{\alpha,m}(t) = \sum_{\beta \le \alpha,\ |\beta| \le m} t^{e(m,\alpha,\beta)}\,\bmt{m\\ \beta, m-|\beta|}_{q,t},
\]
where $\beta$ runs over weak compositions with $\beta \le \alpha$, $|\beta|\le m$, and 
\[
e(m,\alpha,\beta) = \sum_{i=1}^{\ell}(\alpha_i-\beta_i)(q^m - q^{\bar\beta_i}),\quad \bar\beta_i = \beta_1 + \cdots + \beta_i.
\] 
\end{conj}
Here a weak composition is simply an ordered sequence of non-negative integers. The set of weak compositions is given a partial order by requiring that $\beta \leq \beta'$ if $\beta_i \leq \beta_i'$ for all $i$. 

The most interesting case of Conjecture \ref{conj: LRS parabolic} is that of the full general linear group, that is, $\alpha = (n)$, where the formula becomes
\begin{conj}[$\GL$ conjecture, {\cite[1.2]{LewisReinerStanton2017}}]\label{conj: LRS GL} The Hilbert series of the graded $\F_q$-vector space $\Qcal_m(n)^{\GL_n}$ equals
\begin{equation}\label{eq: intro GL formula}
C_{n,m}(t) = \sum_{s=0}^{\min(m,n)} t^{(n-s)(q^m-q^s)}\,\bmt{m\\ s}_{q,t}.
\end{equation}
\end{conj}
Two features of these conjectures should be mentioned here. The first one is the appearance of the $(q,t)$-multinomial coefficients, whose role in the series was  initially quite mysterious. We believe that our work provides evidence that these $(q,t)$-multinomial coefficients should be an essential toolkit for anyone working with graded vector spaces over finite fields. The second one concerns their consequences. Lewis, Reiner and Stanton show in \cite{LewisReinerStanton2017} that the Hilbert series of $\Qcal_m(n)^{\GL_n}$ determines the Hilbert series of the cofixed space 
\[
S_{\GL_n} :=S/\langle gf-f \colon g\in \GL_n, f\in S\rangle,
\] 
of the polynomial ring $S$. Surprisingly, while the invariant ring $S^{\GL_n}$ has been completely determined since the beginning of the 20th century by the fundamental work of Dickson \cite{Dickson11}, the structure of the cofixed space 
is still not known. 

Before the present series of papers, the conjectures above were verified only in low ranks. Lewis, Reiner and Stanton provided evidence for their conjectures by verifying the case $n=2$ for all $m$. In \cite{Goyal}, Goyal obtained some information for small $m$ and $n$. In particular, he constructed an explicit family of $\GL_n$-invariants of $\Qcal_m(n)$ which are not Dickson invariants. A version of the parabolic conjecture was investigated in \cite{DrescherShepler2020} by Drescher and Shepler. In \cite{HHN-TAMS}, we proved the parabolic conjecture for the Borel subgroup, that is, when $\alpha = 1^n$, for all $m$ and $n$, by constructing an explicit linear basis for its invariant space. The construction is based on an operator $\delta$ which produces new invariants of higher rank from old invariants of lower ranks, applied to certain \emph{core subsets} $\Delta^m_s$ of the Dickson algebra $\D_s = \F_q[x_1,\ldots,x_s]^{\GL_s}$ whose Hilbert series is exactly the $(q,t)$-binomial coefficient $\bmt{m\\s}_{q,t}$. We also proposed in that paper a refined version of the Lewis-Reiner-Stanton conjecture, which predicts not only the Hilbert series but an explicit $\F_q$-basis for $\Qcal_m(n)^{\Pa_\alpha}$, for each parabolic subgroup $\Pa_\alpha$ of $\GL_n$. The statement of the refined conjecture in \cite[8.5]{HHN-TAMS} is in recursive form, we prefer to use the following explicit form from \cite[1.3]{HHN-JA}: 

\begin{conj}[{The refined parabolic conjecture \cite[1.3]{HHN-JA}}]\label{conj: modified parabolic}
Let $\alpha=(\alpha_1,\ldots,\alpha_\ell)$ be a composition of $n$. The following elements form an $\mathbb{F}_q$-basis for $\Qcal_m(n)^{\Pa_\alpha}$:
		$$\delta_{\bar\beta_1+1}^{\alpha_1-\beta_1}\bigg(f_1\delta_{\bar\beta_2+1}^{\alpha_2-\beta_2}\big(\cdots f_{\ell-1} \delta_{\bar\beta_\ell+1}^{\alpha_\ell-\beta_\ell}(f_\ell )\big)\bigg)$$
		where $\beta\le \alpha$, $|\beta|\le m$, and each $f_i$ runs over the subset 
		$\Phi^{\bar\beta_{i-1}}\Delta^{m-\bar\beta_{i-1}}_{\beta_{i}}$ of the Dickson algebra $\D_{\bar\beta_i}$. 
      \end{conj}
      Here, as above, $\bar\beta_i=\beta_1+\cdots+\beta_i$, and by convention, $\bar\beta_0=0$. 
The Frobenius-like operator $\Phi$ is a ring map from $\D_s$ to $\D_{s+1}$ which sends
$Q_{s,i}$ to $Q_{s+1,i+1}$, so that $\Phi^{\bar\beta_{i-1}}\Delta^{m-\bar\beta_{i-1}}_{\beta_{i}}$ has Hilbert series $\bmt{m-\bar \beta_{i-1}\\ \beta_i }_{q,t^{ q^{\bar \beta_{i-1}} }}$, and the basis in this conjecture realizes the Hilbert series in the parabolic conjecture (see \cite[Lemma 3.2]{HHN-JA}). We denote by $\mathcal{B}_m (\alpha)$ the set of elements of the form in Conjecture \ref{conj: modified parabolic}. 
  
Following \cite{HHN-TAMS, HHN-JA}, we will refer to Conjecture \ref{conj: modified parabolic} as the refined parabolic conjecture. In \cite{HHN-JA}, we verified this refined conjecture, and with it the original one, for all parabolic subgroups in ranks $n \le 3$.

The aim of this paper is to prove the refined conjecture in general, that is, for the general linear group and for every parabolic subgroup, in all ranks and for all $m$. This is done in the following two theorems. The first one concerns the full general linear group.
\begin{thm}\label{thm: intro GL}
For each $0\le s\le\min(m,n)$ there exists a subset $B^m_s$ of the Dickson algebra $\D_s$ whose span has Hilbert series $\bmt{m\\ s}_{q,t}$, such that
\[
\bigl\{\, \delta_{s+1}^{\,n-s}(f) \;\colon\; f \in B^m_s,\ 0 \le s \le \min(m,n)\,\bigr\}
\]
forms an $\F_q$-basis for $\Qcal_m(n)^{\GL_n}$. One may take $B^m_s = \Delta^m_s$. In particular, the refined conjecture for $\GL_n$ holds, and the $s$th summand in formula \eqref{eq: intro GL formula} counts the elements of $B^m_s$, their degrees shifted by $(n-s)(q^m-q^s)$ on account of the operator $\delta_{s+1}^{n-s}$.
\end{thm}
Another choice for $B^m_s$, as pointed out in \ref{rmk: chromatic}, is the set $\nabla^m_s$ defined in \ref{cor: nabla basis}.  

The second theorem treats all parabolic subgroups at the same time.
\begin{thm}\label{thm: intro parabolic}
The refined parabolic conjecture (Conjecture \ref{conj: modified parabolic}) holds for every composition $\alpha$ of every $n$ and all $m \ge 1$. It follows that the Lewis-Reiner-Stanton parabolic conjecture (Conjecture \ref{conj: LRS parabolic}) holds in full generality.
\end{thm}
Taken together, these two theorems give a proof of the Lewis-Reiner-Stanton conjecture which is uniform in $\alpha$ and which works at the level of bases: each space of parabolic invariants is obtained from the core subspaces $\Delta^m_s$ of the Dickson algebra by applying iterated delta operators.

These results have several applications. The first application is the computation of the Hilbert series of the cofixed space mentioned above. As proved in \cite{LewisReinerStanton2017}, Theorem \ref{thm: intro GL} implies the following closed formula for the Hilbert series of $\F_q[x_1,\ldots,x_n]_{\GL_n}$, which was not known before. 
 \begin{cor}\label{cor: hilbert series cofixed}
     The Hilbert series of the cofixed space $\F_q[x_1,\ldots,x_n]_{\GL_n}$ equals 
     \[
     1+\frac{t^{n(q-1)}}{(1-t^{q-1})}+\frac{t^{n(q^2-1)}}{(1-t^{q^2-1})(1-t^{q^2-q})}+\cdots+\frac{t^{n(q^n-1)}}{(1-t^{q^n-1})(1-t^{q^n-q})\cdots (1-t^{q^n-q^{n-1}})}.
     \]
 \end{cor}
 By using Theorem \ref{thm: intro parabolic}, it is also possible to write down similar series for the cofixed space under parabolic subgroups (\cite[Parabolic conjecture 1.6, Corollary 3.5]{LewisReinerStanton2017}). An explicit basis for this cofixed space, together with its structure as a module over the Dickson algebra, will be treated in details in a subsequent work. We note, however, that Remark \ref{rmk: minimal spanning set of S_G} reduces the problem of finding a minimal spanning set for $\F_q[x_1,\ldots,x_n]_{\GL_n}$, as a module over the Dickson algebra, to a computation inside $\Qcal_n(n)^{\GL_n}$. 

The second application, which we develop in \S\ref{sec: coinvariant}, concerns the ideals of \emph{stable} and \emph{generalized invariants} of $\GL_n(\F_q)$. Following Kac and Peterson \cite{kac1985torsion, kacpeterson1985}, the Hilbert ideal $J_1 = (\D_n^+)$ generated by the Dickson invariants of positive degree is the first term of an ascending chain of ideals $J_1 \subseteq J_2 \subseteq \cdots$, whose union $J_\infty$ is called the ideal of stable invariants. Between $J_1$ and $J_\infty$ there is a third ideal, the ideal $\mathcal I = \mathcal I(\mathscr S)$ of generalized invariants which depends on a choice $\mathscr S$ of pseudo-reflection generators, see also Neumann, Neusel and Smith \cite{neumann-neusel-smith1996} for a detailed investigation of theses ideals. In the introduction of \cite{aguade2016}, Aguad\'e mentioned that for $\GL_n(\F_q)$ all three ideals were conjectured to coincide. Our results on this conjecture are the following.
\begin{thm}\label{thm: S/D has no G-inv}
Let $\mathscr S$ be any set of pseudo-reflection generators of $\GL_n (\mathbb{F}_q)$.
\begin{enumerate}
\item For every prime power $q$, the ideal $\mathcal I(\mathscr S)$ of generalized invariants coincides with the Hilbert ideal $(\D_n^+)$. In particular, it does not depend on the choice of $\mathscr S$.
\item If $q > 2$, then the only $\GL_n (\mathbb{F}_q)$-invariant element of the quotient ring $S/(\D_n^+)$ is the ground field in degree zero. Consequently, for $q>2$, the Hilbert ideal, the ideal of generalized invariants and the ideal of stable invariants of $\GL_n (\mathbb{F}_q)$ are all the same.
\end{enumerate}
\end{thm}
The two parts are proved by different methods. Part \textup{(1)} is elementary and does not depend on $q$. It uses only the fact that the degrees $q^n - q^i$ of the Dickson generators are close to each other, the largest one being smaller than twice the smallest one. Part \textup{(2)} uses the bases constructed in this paper. It is deduced from a description of the \emph{determinant-relative} invariants of the truncated ring: for $q>2$ and $m \ge n$, the set $\Delta^m_n\cdot L_n$ is an $\F_q$-basis of $\Qcal_m(n)^{\det}$, where $L_n$ denotes the determinant $\det (x_i^{q^{j-1}})_{1 \leq i, j \leq n}$.

The case $q=2$ is different. Part \textup{(1)} of Theorem \ref{thm: S/D has no G-inv} still identifies the ideal of generalized invariants with the Hilbert ideal. The ideal of stable invariants $J_\infty(\GL_n(\F_2))$, however, can be strictly larger than $J_1$, and this already happens for $n=2$, see \cite[Example 1.10]{neumann-neusel-smith1996}. In this case the invariant space $\Qcal_n(n)^{\GL_n}$ is used in the following way. Multiplication by $L_n$ identifies the coinvariant algebra $S/(\D_n^+)$ with the subspace of $\Qcal_n(n)$ annihilated by the Dickson invariants of positive degree. Thus the computation of the ideals $J_k(\GL_n(\F_2))$ becomes a computation in the basis of Theorem \ref{thm: intro GL}. The same identification is also relevant to the problem, mentioned above, of finding a minimal spanning set for the cofixed space $S_{\GL_n}$ over the Dickson algebra $S^G$. We carry out this computation for $n \le 4$. In these cases the chain $J_k(\GL_n(\F_2))$ becomes constant at $k = n-1$, and we propose this as a conjecture for all $n \ge 3$.

We now briefly describe our approach. The delta operator was introduced in \cite{HHN-TAMS}, but its two basic properties, polynomiality and invariance, were established by rather ad hoc arguments. In \S\ref{sec:delta} we revisit the construction of the operator from first principles using elementary methods. We also establish several deeper properties which are needed in the  proofs presented here. 

A second ingredient is a Gr\"obner basis description of the ideal $\R_{s,m} \subset \D_s$ whose quotient $\D_s/\R_{s,m}$ has $\Delta^m_s$ as a basis. It is obtained from Macdonald's $7^{\text{th}}$ variation of the Schur functions \cite{Macdonald-Schur} and from the fundamental equation. The same method also gives a short construction of a reduced Gr\"obner basis for the ideal generated in the polynomial algebra by the Dickson invariants of positive degree. This construction can be regarded as a $q$-analogue of the basis of symmetric functions of Mora and Sala \cite{mora2003grobner}. 

The proof of Theorem \ref{thm: intro GL} is done in two steps. Firstly, we exhibit a spanning set for $\Qcal_m(n)^{\GL_n}$, obtained by applying iterated delta operators to the whole Dickson algebra. Secondly, we show that in this spanning set the Dickson algebra $\D_s$ can be replaced by the much smaller subset $\Delta^m_s$, and we then use the lower bound for the total dimension given in \cite{HHN-JA} to conclude. Note that the natural map $S^{\GL_n} \to \Qcal_m(n)^{\GL_n}$ is not surjective as soon as $n>1$. The main point is that the core pieces $\Delta^m_s$ of the Dickson algebras of the various ranks $s$ are together enough to describe $\Qcal_m(n)^{\GL_n}$.

Our bases contain more information than is needed for the Hilbert series, and we record part of it along the way. In \S\ref{subsec: parabolic modules} we describe the parabolic invariant rings as free modules over the Dickson algebra, with explicit bases. This answers a question raised by Reiner and Stanton \cite[Question 12.1]{Reiner-Stanton2010}. In \S\ref{sec: proof-main} we describe a filtration of $\Qcal_m(n)^{\GL_n}$ by the rank $s$ of the core subspace from which an invariant comes, and we present it by a ``chromatic'' diagram.

 The proof of Theorem \ref{thm: intro parabolic} is an induction on the length $k$ of
the composition $\alpha=(n_1,\ldots,n_k)$, the case $k=1$ being Theorem \ref{thm: intro GL}. Let
$F$ be $\Pa_{n_1,\ldots,n_k}$-invariant and expand it as a linear combination of products
$\delta_{s+1}^{n_1-s}(f)\cdot g(x_{n_1+1},\ldots,x_n)$ with
$\delta_{s+1}^{n_1-s}(f)\in\Bcal_m(n_1)$. The key point is Proposition
\ref{prop: LT parabolic}, which shows that in the minimal such term the second factor is
 a $q^s$-th power, $g=h^{q^{s}}$, whose root $h$ is
$\Pa_{n_2,\ldots,n_k}$-invariant at the lower level $m-s$. The inductive
hypothesis can then be applied to $h$. Proposition
\ref{prop: LT parabolic} is in turn obtained by viewing $F$ as an invariant of
the larger group $\Pa_{n_1,1^{n_2+\cdots+n_k}}$, for which Proposition
\ref{basis for hook partition} supplies an explicit basis; that proposition is
proved in \S\ref{subsec: Borel}--\S\ref{subsec: hook shape}, first for the Borel
subgroup, then for $\Pa_{n,1}$ by the argument of the $\GL_n$ case, and finally
for $\Pa_{n,1^d}$ by induction on $d$, the inductive step resting on the fact
that the minimal monomials of the Borel basis are pairwise distinct and behave
predictably under the $q$-th power map (Lemma \ref{lem: admissible properties}).

The layout of this paper is as follows. In \S\ref{sec: dickson} we recall the Dickson algebra and Macdonald's $7^{\text{th}}$ variation of the Schur functions, we introduce the core subspaces $\Delta^m_s$, and we give the Gr\"obner basis description of $\D_s/\R_{s,m}$ together with the results on free modules over the Dickson algebra. In \S\ref{sec:delta} we develop the delta operator and its properties from the beginning. In \S\ref{sec: proof-main} we prove the general linear case, Theorem \ref{thm: intro GL}, and we describe explicit choices for the basis $B^m_s$. In \S\ref{sec: parabolic} we prove the parabolic case, Theorem \ref{thm: intro parabolic}, first for the hook-shaped compositions and then in general. The last section \S\ref{sec: coinvariant} is devoted to the coinvariant algebra of $\GL_n(\F_q)$. There we recall the ideals of stable and generalized invariants in \S\ref{subsec: stable and generalized}, we determine the determinant-relative invariants of $\Qcal_m(n)$ and settle the case $q>2$ in \S\ref{subsec: det invariants}, we prove part \textup{(1)} of Theorem \ref{thm: S/D has no G-inv} in \S\ref{subsec: gen inv ideal} and we study the ideal of stable invariants over $\F_2$ in \S\ref{subsec: stable inv F2}.

\subsection*{Notation} Throughout the paper we work with an arbitrary but fixed number of variables $n$, and an arbitrary but fixed Frobenius power $m$. To simplify the notation, we will often drop one or both of these parameters whenever no confusion can arise. Thus we write $\Qcal = \Qcal_m(n)$, $I_m$ for $I_{n,m}$, and similarly for the other objects.

For the $q$-analog of a non-negative integer $n$, we use the usual notation 
\[
[n]_q = \frac{1-q^n}{1-q}.
\]
with the convention that $[0]_q = 0$.  

A partition $\lambda = (\lambda_1, \ldots, \lambda_s)$, of length $s$, is a finite sequence of non-negative integers in decreasing order. We will often work with partitions of a fixed length, and so partitions such as $(2,1), (2,1,0), (2,1,0,0)$ are considered as different. The number of parts of $\lambda$ is the count of positive summands. 

\subsection*{AI declaration.}  AI is used to check grammar and punctuation. 
\subsection*{Acknowledgement}
The authors are very grateful to the Vietnam Institute for Advanced Study in Mathematics (VIASM) for its hospitality and for providing excellent working conditions during the preparation of this paper. We are especially grateful to Geoffrey Powell for his careful reading of an earlier version of the manuscript and for his many helpful comments and suggestions. We also thank Phan H. Chon, Nguyen V. Nghia, and Le X. Hoang for many fruitful discussions. Finally, we dedicate this paper to our teachers: Huynh Mui, Lionel Schwartz, and Charles McGibbon, with our deepest gratitude for their guidance and encouragement over many years.

This research is funded by the Vietnam National Foundation for Science and Technology Development under grant number NAFOSTED-TT-NCB-DL-2026-001.

%%%%%%%%%%%%%%%%%%%%%%%%%%%%%%%%%%%%%%%%%%%%%%%%%%%%%%%%
    \section{The Dickson algebra and Macdonald's 7th variation of the Schur functions}\label{sec: dickson}
In this section, we recall the Dickson algebra and Macdonald's $7^{\text{th}}$ variation of the Schur functions, we also introduce the core subspaces $\Delta^m_s$ on which the whole construction rests.

The truncation map $\mathbb{F}_q [x_1, \ldots, x_n] \twoheadrightarrow \mathbb{F}_q [x_1, \ldots, x_n]/(x_1^{q^m}, \ldots, x_n^{q^m})$ restricts to a natural $\mathbb{F}_q$-algebra homomorphism $S^G \to \Qcal^G$ from the Dickson algebra $S^G$ to the invariants of the truncated ring. As Lewis-Reiner and Stanton already observes \cite[page 857]{LewisReinerStanton2017}, this map fails to be surjective as soon as $n > 1$. Nevertheless, our basis will show that certain \emph{core pieces} of the Dickson algebras of various ranks build $\Qcal^G$ in a precise sense. This section constructs these core pieces and establishes their basic properties. 
  
 The core piece in rank $s$ is a graded vector space whose Hilbert series is the $(q,t)$-binomial coefficient $\bmt{m\\ s}_{q,t}$. Such a space appears already, if implicitly, in \cite[(7.4)]{LewisReinerStanton2017}, where the authors speculate that, for large $m$, a certain set of Dickson monomials (in our notation $\Delta^m_n$) ought to form part of an $\mathbb{F}_q$-basis of $\Qcal_m(n)^G$ corresponding to the $s=n$ summand in the conjectured Hilbert series \ref{conj: LRS GL}, precisely because its Hilbert series equals $\bmt{m\\ n}_{q,t}$. We will confirm this intuition. Once the delta operator of \S\ref{sec:delta} shifts them appropriately, the sets $\Delta^m_s$, for $0 \leq s \leq \min(m,n)$, assemble into an $\mathbb{F}_q$-basis of $\Qcal^G$.

The main point of this section can be summarized as follows: the core piece in rank $s$ admits four descriptions, which we identify with one another: 
\begin{enumerate}
\item the span $\Delta^m_s$ of the Dickson monomials that are \emph{$q$-compatible} with partitions fitting inside an $s \times (m-s)$ rectangle (\S\ref{subsec: Delta subspace});
\item the quotient $\D_s/\R_{s,m}$ of the Dickson algebra by an explicit ideal $\R_{s,m}$ (\S\ref{subsec: Delta subspace});
\item the quotient $\D_{s,m-s}/(\D_m^+)$ of a parabolic invariant ring (\S\ref{subsec: parabolic modules});
\item the span $\nabla^m_s$ of a family of Macdonald Schur functions (\S\ref{subsec: another basis}).
\end{enumerate}
The identification of \textup{(1)} with \textup{(2)} uses a Gr\"obner basis computation. The other identifications follow from the  fundamental equation satisfied by the Dickson invariants. Before this, we need a larger supply of invariant polynomials. These are provided by Macdonald's $7^{\text{th}}$ variation of the Schur functions \cite[\S 7]{Macdonald-Schur}, which generalizes the Dickson invariants and which gives the building blocks of the $\Delta$- and $\nabla$-constructions.
 
\subsection{Macdonald's $\GL_n(\mathbb{F}_q)$-invariant Schur functions}\label{subsec: macdonald}
Let $n$ be a positive integer and let $S = \mathbb{F}_q [x_1, \ldots, x_n]$ denote the polynomial ring in the $n$ variables $x_1, \ldots, x_n$  over $\mathbb{F}_q$. If $\alpha = (\alpha_1, \ldots, \alpha_n)$ is an $n$-tuple of nonnegative integers, denote by $A_{\alpha}$ the determinant 
\begin{equation}\label{eq: A_alpha}
A_{\alpha} = \det (x_i^{q^{\alpha_j}})_{1 \leq i, j \leq n} \in S.
\end{equation} 
Following Dickson, we will sometimes write 
\begin{equation} \label{eq: det-bracket}
    A_{\alpha} = [\alpha_1, \ldots, \alpha_n],
\end{equation}
and we adopt this notation from time to time. One verifies by direct computation that if $g \in \GL_n (\mathbb{F}_q)$, then 
\[
g A_{\alpha} = \det (g) A_{\alpha}. 
\]
Hence for any partition $\lambda = (\lambda_1 \geq \ldots \geq \lambda_n)$  of length $n$, the (rational) function 
\begin{equation}\label{eq: macdonald 7th schur function}
    S_{\lambda} (x_1, \ldots, x_n) = \frac{A_{\lambda + \delta}}{A_{\delta}} = \frac{[\lambda_1 + n-1, \lambda_2 + n-2, \ldots, \lambda_n+0]}{[n-1,n-2, \ldots, 0]},
\end{equation}
 is $\GL_n (\mathbb{F}_q)$-invariant. Here $\delta = (n-1, n-2, \ldots, 1, 0)$, and we add $n$-tuples component-wise. One can show that $A_{\delta}$ equals the product of all linear combinations $a_1 x_1 + \ldots + a_n x_n$, $a_i \in \mathbb{F}_q$, whose first non-zero coefficient $a_i$ equals $1$. It follows that $A_{\delta}$ divides $A_{\lambda+ \delta}$, and hence that $S_{\lambda}$ is a $\GL_n (\mathbb{F}_q)$-invariant homogeneous polynomial of degree $\sum_{i=1}^n (q^{\lambda_i}-1) q^{n-i}$.  

This construction goes by the name of Macdonald's $7^{th}$ variation of the classical Schur function \cite{Macdonald-Schur}, or, following Stanley \cite[Page 444]{stanley1999enumerative}, the $\GL_n (\mathbb{F}_q)$-invariant Schur function. One may also define a skew version $S_{\lambda/\mu}$ for any pair of partitions $(\lambda, \mu)$, but we will not need this general version here. 

For $0 \leq i \leq n$, denote by $Q_{n,i}$ the $\GL_n (\mathbb{F}_q)$-invariant Schur function corresponding to the partition $(1, \ldots, 1, 0, \ldots,0)$, in which the entries $1$ and $0$ occur $(n-i)$ and $i$ times respectively.
More explicitly, in the notation of \eqref{eq: det-bracket}, we have 
\begin{equation}\label{eq: Qni}
Q_{n,i}= \frac{[n,n-1,\ldots,\hat i, \ldots,1,0]}{[n-1,\ldots,1,0]}, 
\end{equation}
where the hat marks a deleted index. Note that $Q_{n,n} = 1$ and $Q_{n,0} = L_n^{q-1}$ where 
\begin{equation}\label{eq: Ln}
    L_n:=[0,1,\ldots,n-1] = (-1)^{n(n-1)/2} A_{\delta}.
\end{equation}
By convention we set $Q_{n,i}=0$ whenever $i<0$ or $i > n$. 
\begin{notation}\label{not: Macdonald E}
With $n$ fixed, Macdonald's notation \cite{Macdonald-Schur} $E_{n-i}$ for $Q_{n,i}$ will sometimes be more convenient to use.  Note that $E_0 = Q_{s,s} =1$ and, by convention, $E_i = 0$ for $i< 0$ or $i > s$.
\end{notation}
L. E. Dickson computed the algebra $\D_n$ of all $\GL_n(\mathbb{F}_q)$-invariants of the polynomial algebra $\F_q[x_1,\ldots,x_n]$ as far back as 1911 \cite{Dickson11}. 
	\begin{thm}[Dickson's Theorem \cite{Dickson11}]\label{thm: Dickson} 
		The $\GL_n(\mathbb{F}_q)$-invariants of $\F_q[x_1,\ldots,x_n]$ form a polynomial subalgebra generated by the $Q_{n,i}$, $0 \leq i \leq n-1$. That is, 
        \[
        S^G = \F_q[Q_{n,0},\ldots,Q_{n,n-1}].
        \]
	\end{thm}
	For this reason one also calls the polynomials $Q_{n,i}$ the Dickson invariants. The fundamental equation furnishes another useful construction of the Dickson invariants. Let $X$ be an indeterminate and, following Mui \cite{Mui75}, set  
  \begin{equation}\label{eq: V function}
V(x_1,\ldots,x_n,X)=\prod_{a_1,\ldots,a_{n}\in \F_q}(a_1 x_1+\cdots +a_{n}x_{n}+X) \in S[X]. 
\end{equation}
A computation \cite[(7.7)]{Macdonald-Schur} then shows that, in the expansion of $V(x_1, \ldots, x_n, X)$ as a polynomial in $X$, only $q$-power exponents of $X$ carry non-trivial coefficients. More precisely,
\begin{equation}\label{eq:fund eq}
    V(x_1,\ldots,x_n,X)= X^{q^n} - Q_{n,n-1} X^{q^{n-1}} + \ldots + (-1)^n Q_{n,0} X = \sum_{i=0}^{n}(-1)^{n-i} Q_{n,i}X^{q^{i}}.
\end{equation} 
This equation shows that each $Q_{n,i}$ is a $\GL_n(\mathbb{F}_q)$-invariant of degree $q^n-q^i$. We call it \textit{the fundamental equation}, and we will use it repeatedly in what follows. 

 \begin{notation}\label{not: V and bar}
For given indeterminates $x_1, \ldots, x_n$, set $V_k = V(x_1, \ldots, x_{k-1}, x_k)$ for $1 \leq k \leq n$. We also write $V (x_1, \ldots, x_n, x) = \bar{x}$ whenever the set $(x_1, \ldots, x_n)$ is fixed or clear from the context.    
 \end{notation}
 
The following relations are classical \cite{Mui75}: 
 \begin{equation}\label{eq: Q and V relations}
	L_n = V_1 \cdots V_n,\qquad Q_{n,i}=Q_{n-1,i-1}^q+Q_{n-1,i}V_n^{q-1}.
 \end{equation}
 The first identity is immediate. 
	The second is a special case of a much more general formula of Macdonald \cite[(7.18)]{Macdonald-Schur}, which we call the diagonal formula. For completeness, we record here the statement and the proof of a special case which is needed later. 
	\begin{prop}[Macdonald's diagonal formula]
    \label{Macdonald-diagonal}  For a given positive integer $r$ such that $1\le r< n$, we have 
		\[ 
        Q_{n,i}=\sum_{a+b=i}Q_{r,b}^{q^a} (x_1, \ldots, x_r)  \; Q_{n-r,a}(\bar x_{r+1},\ldots,\bar x_n),
        \]
	\end{prop}
    Formula \eqref{eq: Q and V relations} is the special case when $r = n-1$. 
	\begin{proof} The argument parallels the proof of formula \eqref{eq: Q and V relations} in \cite{Wilkerson1983} via the fundamental equation. Since all exponents of $X$ in $V(x_1, \ldots, x_r, X)$ are $q$-powers, $V(x_1,\ldots,x_r,X)$ is additive in $X$, and we have the following equalities, all are by definition or by the fundamental equation \eqref{eq:fund eq}.
		\begin{eqnarray*}
			V(x_1,\ldots,x_n,X) &=& 
			\prod_{a_j\in \F_q } (a_1 x_1 +\cdots+a_n x_n+X)\\
   &=& 
			\prod_{a_j\in \F_q } V(x_1,\ldots,x_r,a_{r+1}x_{r+1}+\cdots+a_n x_n+X)\\
   &=&
			\prod_{a_j\in \F_q, r+1 \leq j \leq n } \big(
			a_{r+1} \bar x_{r+1}+\cdots + a_n \bar x_n +\bar X\big)\\
			&=& 
			V(\bar x_{r+1}, \ldots,\bar x_n,\bar X) \\
			&=&   \sum_{a=0}^{n-r} (-1)^{n-r-a} \bar X^{q^a}  Q_{n-r,a}(\bar x_{r+1}, \ldots,\bar x_n)\\
			&=&   \sum_{a=0}^{n-r} \sum_{b=0}^r (-1)^{n-a-b} Q_{r,b}^{q^a} Q_{n-r,a} (\bar x_{r+1}, \ldots,\bar x_n) X^{q^{a+b}}.
		\end{eqnarray*}
		Comparing the coefficients of $X^{q^i}$ yields the desired identity.
	\end{proof}

One important feature of the Dickson algebra is the fractal property \cite[page 271]{NS02}, linking the Dickson algebra of different ranks. More precisely, the $q$-power map $f \mapsto f^q$ from $\D_n$ to itself factors through $\D_{n+1}$. Indeed, it is the composition 
\[
\D_n \xrightarrow{\Phi} \D_{n+1} \to \D_n, 
\]
in which $\Phi \colon \D_n \to \D_{n+1}$ is the unique algebra homomorphism determined on algebra generators $Q_{n,i}$, $0 \leq i \leq n-1$ by setting
\begin{equation}\label{eq: Phi}
  \Phi \colon  Q_{n,i} \mapsto Q_{n+1,i+1},
\end{equation}
and the second map is just evaluation at $x_{n+1} = 0$. The Dickson monomials in $\D_{n+1}$ which are not divisible by $Q_{n+1,0}$ span the image of $\Phi$. More generally, using Jacoby-Trudy formula \cite[7.10]{Macdonald-Schur} for the $\GL_n (\mathbb{F}_q)$-Schur function, it is easy to verify the following formula for the action of the Frobenius-like operator $\Phi$:  
 \begin{equation}
  \label{eq: Phi on Schur}
  \Phi (S_{(\lambda_1, \ldots, \lambda_n)}) = S_{(\lambda_1, \ldots, \lambda_n, \lambda_{n+1}=0)}. 
 \end{equation}
The fact that a genuine $\GL_n (\mathbb{F}_q)$-invariant polynomial $f$ can be lifted to a $\GL_{n+1} (\mathbb{F}_q)$-invariant $\Phi f$ will be important for our construction in Section \ref{sec: proof-main}. In a sense, we show that 
$\GL_n (\mathbb{F}_q)$-invariants of $\Qcal_m(n)$ can also be lifted in a similar way. 

	\subsection{The Delta set and the Delta subspace}\label{subsec: Delta subspace}
  Let $m$ and $s$ be positive integers with $m \geq s$. We now review the construction of a certain subset $\Delta^m_s \subseteq \D_s$ consisting of Dickson monomials whose set of exponents are restricted in the rectangular $s \times (m-s)$. As $s$ runs from $0$ to $\min (m,n)$, the sets $\Delta^m_s$ serve as the building blocks of our construction.   
  Suppose $\lambda$ is a partition with at most $s$ parts, that is 
\[
      \lambda = (\lambda_1 \geq \lambda_2 \geq   \ldots \geq \lambda_s \geq \lambda_{s+1}=0).    
\]
Following Reiner and Stanton (\cite[5.4]{Reiner-Stanton2010}), we say that a Dickson monomial 
$E_1^{e_1}\cdots E_s^{e_s}$ is \emph{$q$-compatible} with $\lambda$ if the following inequality holds for each $1 \leq i \leq s$: 
   \begin{equation}\label{eq: exponent condition q-compatible}
      \frac{q^{\lambda_i}-q^{\lambda_{i+1}}}{q-1} \leq e_i <  \frac{q^{\lambda_i+1}-q^{\lambda_{i+1}}}{q-1}.
   \end{equation}
Given a set of exponents $(e_1, \ldots, e_s)$, it is easy to see that the partition $\lambda$ is determined uniquely from the above inequality. Equivalently, every Dickson monomial is $q$-compatible with a unique partition of length $\leq s$. 
  \begin{definition}\label{def: Delta space}
For a pair of positive integers $m \geq s$, let $\Delta^m_s$ denote the set of all Dickson monomials that are $q$-compatible with partitions $\lambda$ fitting inside an $s \times (m-s)$ rectangle, that is, partitions $\lambda$ with at most $s$ parts and $m-s \geq \lambda_1$.    
  \end{definition}
We extend our definition to non-negative integers by setting $\Delta^m_s$ empty if $s > m$, and $\Delta^m_0 = \{1 \in \mathbb{F}_q\}$. 

\begin{prop}[{\cite[Theorem 5.6]{Reiner-Stanton2010}}]
\label{prop: hilbert of Delta} 
The Hilbert series of the graded vector space spanned by $\Delta^m_s$ is $\bmt{m\\s }_{q,t}.$
\end{prop}
For our purposes, we will need a different interpretation of $\Delta^m_s$, namely as a basis for a certain quotient of the Dickson algebra $\D_s$. 

We introduce another family of $\GL_n (\mathbb{F}_q)$-invariant polynomials as follows. 
\begin{definition} \label{def: R generator and ideal}
Let $m \geq s \geq 1$ be positive integers. For $0 \leq i \leq s-1$, denote by $R_{m,s,i}$ the $\GL_s (\mathbb{F}_q)$-Schur function \eqref{eq: macdonald 7th schur function} that corresponds to the hook-shaped partition $\lambda = (m-s+1, 1, \ldots, 1, 0, \ldots, 0)$,  where $0$ and $1$ occur $i$ and $(s-i-1)$ times, respectively. More explicitly, 
 
\[
R_{m,s,i} =  \frac{[0, \ldots, \hat{i}, \ldots, s-1,m]}{L_s},
\]
where the hatted row indicates its deletion. Let $\R_{s,m}$ denote the ideal of $\D_s$ generated by $R_{m,s,i}$, $0\le i\le s-1$.  
\end{definition}
Thus, when $m=s$, $R_{m,s,i}$ reduces to the usual Dickson invariant $Q_{s,i}$, and $\R_{s,m}$ coincides with $(\D_s^{+})$, the Hilbert ideal generated by the positive-degree $\GL_n (\mathbb{F}_q)$-invariant polynomials. We have   
\begin{lem}\label{rem: Hilbert series Ds/Jm} 
		For $m \geq s \geq 1$, the Hilbert series of the quotient space $\D_s/\R_{s,m}$ equals $\bmt{m\\ s }_{q,t}$.
	\end{lem}
	\begin{proof}
	Consider the $(s+1) \times (s+1)$ determinant 
		$$\begin{vmatrix}
			x_1 & \cdots &x_s & x \\
			\vdots & \ddots & \vdots & \vdots \\
			x_1^{q^{s-1}} & \cdots & x_s^{q^{s-1}} & x^{q^{s-1}}\\
			x_1^{q^{m}} & \cdots & x_s^{q^{m}} & x^{q^{m}}
		\end{vmatrix}.$$
		Taking the Laplace expansion along the last column, we see that if $x$ is a linear combination of the variables $x_i$, then the following equation holds:  
		\begin{equation}\label{eq:fund equation for Ri}
        x^{q^{m}}+\sum_{i=0}^{s-1} (-1)^{s-i} x^{q^i}  R_{m,s,i}=0. 
       \end{equation}
        In particular, each $x_i^{q^m}$ belongs to the ideal $\R_{s,m}$ in $\F_q[x_1,\ldots,x_s]$. It follows that there is an algebra homomorphism which is onto 
        \[
        \Qcal_m(s) = \mathbb{F}_q [x_1, \ldots, x_s]/(x_1^{q^m}, \ldots, x_s^{q^m}) \twoheadrightarrow \F_q[x_1,\ldots,x_s]/(R_{m,s,0},\ldots,R_{m,s,s-1}).
        \]
        In particular, the quotient $\F_q[x_1,\ldots,x_s]/(R_{m,s,0},\ldots,R_{m,s,s-1})$ is a finite-dimensional vector space. Equivalently, $\F_q[x_1,\ldots,x_s]$ is finitely generated as a module over $\F_q[R_{m,s,0},\ldots,R_{m,s,s-1}]$. When $m=s$,  $\F_q[x_1,\ldots,x_s]$ is finitely generated as a module over $\D_s$, whence $\D_s$ too is finitely generated as a module over $\F_q[R_{m,s,0},\ldots,R_{m,s,s-1}]$. We now invoke a standard result from commutative algebra \cite[Section 3]{stanley1979}: since the polynomial algebra is Cohen-Macaulay, it follows that $R_{m,s,0},\ldots,R_{m,s,s-1}$ are algebraically independent and $\D_s$ is free over $\F_q[R_{m,s,0},\ldots,R_{m,s,s-1}]$. To compute the Hilbert series of $\D_s/\R_{s,m}$, we need only divide the corresponding Hilbert series 
        \[
\frac{\Hilb(\F_q[Q_{s,0},\ldots,Q_{s,s-1}];t)}{\Hilb (\F_q[R_{m,s,0},\ldots,R_{m,s,s-1}];t)},
        \]
    which is exactly $\bmt{m\\s }_{q,t}$ since $\deg R_{m,s,i} = q^m-q^i$.  
	\end{proof}
     Reiner-Stanton's computation (Proposition \ref{prop: hilbert of Delta}) and the calculation above of the Hilbert series of $\D_s/\R_{s,m}$ suggest a relationship between the set $\Delta^m_s$ and the quotient space $\D_s/\R_{s,m}$. This is indeed the case. We will determine a Gr\"obner basis for $\R_{s,m}$ in $\D_s$ with respect to a suitable order. The computation will then make it clear that $\Delta^m_s$ forms a basis for the $\mathbb{F}_q$-vector space $\D_s/\R_{s,m}$. 
     
Fix a positive integer $s$, the number of indeterminates. Here we find Macdonald's notation $E_i$ far more convenient than $Q_{s,s-i}$. We impose the reverse lexicographic order on the Dickson $E$-monomials. More precisely, 
\begin{equation}\label{eq: order on Dickson monomial}
    E_1^{e_1} \ldots E_s^{e_s} \ge E_1^{e'_1} \ldots E_s^{e'_s} \quad \text{iff $(e_s,\ldots,e_1)\le (e_s',\ldots,e_1')$ in the lexicographic order}.
\end{equation}
\begin{definition}\label{def: Msm}
For positive integers $m \geq s$, denote by $\mathcal{M}_{s,m}$ the set of all $\GL_s (\mathbb{F}_q)$-Schur functions $S_{\mu}$, where $\mu = (\mu_1, \ldots, \mu_s)$ is a partition with at most $s$ parts and $\mu_1 = m-s+1$. 
\end{definition}
 For example, $R_{m,s,i} = S_{(m-s+1, 1^{s-i-1}, 0^i})$ belongs to $\mathcal M_{s,m}$. 
    \begin{prop}\label{prop: Grobner}
 The set $\mathcal{M}_{s,m}$ is the reduced Gr\"obner basis for the ideal $\R_{s,m}$ in $\D_s$ and $\Delta^m_s$ forms a basis for the quotient space $\D_s/\R_{s,m}$. 
    \end{prop}
\begin{proof}
First of all, we claim that each $S_{\mu} \in \mathcal{M}_{s,m}$ lies in the ideal $\R_{s,m}$. This again follows from the fundamental equation \eqref{eq:fund eq}: we have
\[
x^{q^s} = \sum_{i=0}^{s-1} (-1)^{s-i-1} Q_{s,i} x^{q^i}, 
\]
whenever $x$ is one of the $x_i$, $1 \leq i \leq s$, and we recall that 
\begin{equation*}
    S_{\mu} = \frac{[\mu_s+0, \mu_{s-1}+1, \ldots, \mu_{1}+s-1]}{[0, 1, \ldots s-1]}.
\end{equation*}
 Note that $\mu_1 + s-1 = m$, and for $2 \leq i \leq s$, if $\mu_i + s-i \geq s$, we may express $S_{\mu}$ as a $\D_s$-linear combination of Schur functions in which strictly smaller exponents replace $\mu_i + s-i$. Iterating this process as needed, we arrive at either zero or one of the $R_{m,s,i}$. Hence 
 the ideal generated by $\mathcal{M}_{s,m}$ coincides with $\R_{s,m}$. 

Next we compute the leading term of $S_{\mu}$. The Jacobi-Trudi formula \cite[(7.10)]{Macdonald-Schur} expresses $S_{\mu}$ in terms of the Dickson invariants, as the determinant of a $k \times k$ matrix whose entries are $q$-powers of Dickson invariants: 
\begin{equation}\label{eq: Smu in terms of Q}
S_{\mu} =  \det(E^{q^{j-1}}_{\mu_i'-i+j} )_{1\le i,j\le k}=\sum_{\sigma \in \Sigma_k } (-1)^\sigma 
	E_{\mu_1'-1+\sigma(1) }^{q^{\sigma(1)-1} } \cdots E_{\mu_k'-k+\sigma(k) }^{q^{\sigma(k)-1} }.
\end{equation}
Here $\mu'$ denotes the conjugate partition of $\mu$ and $k = \mu_1 = m-s+1$. We claim that the term corresponding to the identity permutation, namely
\begin{equation}\label{eq: leading term of Smu}
   E_{\mu_1'}^{q^0} E_{\mu_2'}^{q^1} \ldots E_{\mu_{k}'}^{q^{k-1}} =  E_1^{\frac{q^{\mu_1}-q^{\mu_2}}{q-1}}\cdots E_{s-1}^{\frac{q^{\mu_{s-1}}-q^{\mu_s}}{q-1}} E_s^{\frac{q^{\mu_s}-1}{q-1}},
\end{equation}
 is the leading term $\lt(S_\mu)$ of $S_\mu$ in the revlex order \eqref{eq: order on Dickson monomial}. The displayed equality reflects the standard duality between a partition and its conjugate: 
\[
\mu_k = \text{Card} \{j \colon \mu_j' \geq k\} = \text{Card} \{j \colon s- \mu_j' \leq s- k\}. 
\] 
 To see that this monomial is the leading term of $S_{\mu}$, suppose $\sigma$ is a permutation different from the identity. 
	We may assume that $0\le \mu'_j-1+\sigma(j)\le s$ for all $1 \leq j \leq k$, so that the corresponding Dickson monomial is non-trivial. 
    
	Let $i$ be the first index with $\sigma(i)\not = i$, so necessarily $\sigma(i)>i$. The term corresponding to $\sigma$ then takes the form:
	$$E_{\mu_1'} E_{\mu_2'}^q \cdots E_{\mu'_{i-1}}^{q^{i-2} } E_{\mu_i'-i+\sigma(i) }^{q^{\sigma(i)-1} }  \cdots E_{\mu_k'-k+\sigma(k) }^{q^{\sigma(k)-1} }.$$
	It remains to compare $E_{\mu_i'-i+\sigma(i) }^{q^{\sigma(i)-1} }  \cdots E_{\mu_k'-k+\sigma(k) }^{q^{\sigma(k)-1} }$ with $E_{\mu_i' }^{q^{i-1} }  \cdots E_{\mu_k' }^{q^{k-1} }$. 
	By assumption, we have 
    \[
    \mu_i'-i+\sigma(i)>\mu_i'\ge \cdots \ge \mu_k',
    \]
    and so $E_{\mu_i'-i+\sigma(i) }^{q^{\sigma(i)-1} }  \cdots E_{\mu_k'-k+\sigma(k) }^{q^{\sigma(k)-1} }$ is smaller than 
	$E_{\mu_i' }^{q^{i-1} }  \cdots E_{\mu_k' }^{q^{k-1} }$
	in the order \eqref{eq: order on Dickson monomial}. 
  
 To finish the proof, the following simple combinatorial lemma is needed: 
 \begin{lem}\label{lem: delta divisible leading term}
  A Dickson monomial $q$-compatible to a partition $\lambda = (\lambda_1, \ldots, \lambda_s)$ with at most $s$ parts is divisible by the leading term $\lt (S_\mu)$ for some $S_{\mu} \in \mathcal{M}_{s,m}$ if and only if $\lambda_1 \geq m-s+1$. Moreover, no monomial in $S_\nu$ is divisible by $\lt(S_{\mu})$ for different $S_\mu$ and $S_\nu$ in $\mathcal M_{s,m}$. 
 \end{lem}
Granting this lemma, we complete the proof of Proposition \ref{prop: Grobner} as follows. The lemma states that $\Delta^m_s$ is a basis for the quotient of $\D_s$ by the ideal generated by all leading terms of the $S_{\mu} \in \mathcal{M}_{s,m}$. We then have 
\[
\bmt{m\\s }_{q,t} = \Hilb(\Delta^m_s; t) = \Hilb(\D_s/\lt(\mathcal{M}_{s,m}); t) \leq  \Hilb (\D_s/\lt(\R_{s,m});t) = \Hilb(\D_s/\R_{s,m};t) = \bmt{m\\s }_{q,t}, 
\]
where the third equality is the classical theorem of Macaulay \cite[Page 488]{cox2015}. Thus $\lt(\mathcal{M}_{s,m}) = \lt(\R_{s,m})$, so $\mathcal{M}_{s,m}$ is a Gr\"obner basis for $\R_{s,m}$. The second part of the lemma shows that it is reduced.
\end{proof}

\begin{proof}[Proof of Lemma \ref{lem: delta divisible leading term}] 
Suppose $E = E_1^{e_1} \ldots E_s^{e_s}$ is a Dickson monomial $q$-compatible with a partition $\lambda = (\lambda_1, \ldots, \lambda_s)$ of at most $s$ parts. Then for each $1 \leq i \leq s$, we have 
\[
q^{\lambda_{i+1}} + \ldots + q^{\lambda_{i}-1} \leq e_i < q^{\lambda_{i+1}} + \ldots + q^{\lambda_{i}}.
\]
Here note that $e_i = 0$ whenever $\lambda_i = \lambda_{i+1}$. 

If $\lambda_1 \geq m-s+1$, let $\mu$ denote the partition formed by intersecting $\lambda$ with the $s\times (m-s+1)$ rectangle. Then $E$ is clearly divisible by $\lt (S_{\mu})$. 
 
Conversely, suppose $E$ is divisible by $\lt (S_{\mu})$ for some $\mu \in \mathcal{M}_{m,s}$. Then $e_i \geq \frac{q^{\mu_{i}}-q^{\mu_{i+1}}}{q-1}$ for all $i$. In particular, 
\[
\frac{q^{\lambda_s+1}-1}{q-1} > e_s \geq \frac{q^{\mu_s}-1}{q-1},
\]
hence $\lambda_s \geq \mu_s$. Assuming $\lambda_{i+1} \geq \mu_{i+1}$, the inequality 
\[
\frac{q^{\lambda_i+1} -q^{\lambda_{i+1}}}{q-1} > e_i \geq \frac{q^{\mu_i} -q^{\mu_{i+1}}}{q-1},
\]
yields $\lambda_{i} \geq \mu_i$. In particular $\lambda_1 \geq \mu_1 = m-s+1$, which proves the first part of the lemma.

For the second part, we first observe that the exponents of $\lt(S_\nu)$ sum to $[\nu_1]_q=[k]_q$ for any $\nu \in \mathcal{M}_{m,s}$. Suppose some partition $\nu \in \mathcal{M}_{m,s}$ and permutation $\sigma \in \Sigma_k$ render the summand 
\[
E(\nu;\sigma)=E_{\nu_1'-1+\sigma(1) }^{q^{\sigma(1)-1} } \cdots E_{\nu_k'-k+\sigma(k) }^{q^{\sigma(k)-1} },
\]
of $S_{\nu}$ divisible by the leading term $\lt(S_\mu)$ of another partition $\mu \in \mathcal{M}_{m,s}$. 

Since the exponents of each monomial in $S_\nu$ sum to at most $[k]_q$, we must have $E(\nu;\sigma)=\lt(S_\mu)$.  

If $\sigma$ is the identity permutation, this gives $\lt(S_\nu)=\lt(S_\mu)$, which forces $\nu=\mu$, as inspection of the leading terms shows. 

If $\sigma$ is not the identity, it admits an inversion $i<j$ with $\sigma(i)>\sigma(j)$, and $E(\nu;\sigma)$ is then divisible by the monomial $E_{\nu'_i-i+\sigma(i)}^{q^{\sigma(i)-1}}E_{\nu'_j-j+\sigma(j)}^{q^{\sigma(j)-1}}$, which has the form $E_{a}^{q^{e_a}}E_b^{q^{e_b}}$ with $s\ge a>b\ge 1$ and $k-1\ge e_a>e_b\ge 0$. This is a contradiction, since no such monomial can occur in the leading term 
\[
E_s^{1+q+\cdots +q^{\mu_s-1}}\cdots E_{2}^{q^{\mu_3}+\cdots +q^{\mu_{2}-1} }  E_1^{q^{\mu_2}+\cdots +q^{\mu_1-1}}.
\]
This proves the second part.
\end{proof}

 We close this section with a remark on the reduced Gr\"obner basis for the ideal $(\D_n^{+})$ generated by the positively graded $\GL_n (\mathbb{F}_q)$-invariants in the polynomial ring $S = \mathbb{F}_q [x_1, \ldots x_n]$, which we call the Dickson ideal. This basis was described by Campbell et al.\ in \cite{campbell1996}, and was made more explicit by Sezer and \"Unl\"u in \cite{SezerUnlu2009}. Using the $\GL_n (\mathbb{F}_q)$-Schur functions and the fundamental equation \eqref{eq:fund eq}, we obtain the following formulation, whose proof is much shorter:    
\begin{prop}\label{prop: Grobner basis for Dickson ideal} In the graded lexicographic order with $x_1<\ldots<x_n$,
the set 
\[
\mathcal G_n=\{R_{n,s,s-1}\colon 1\le s\le n \},
\] 
is the reduced Gr\"obner basis for the Dickson ideal in $S$.      
\end{prop}

\begin{proof} Recall that $E_{n-i}$ denotes the Dickson invariant $Q_{n,i}$.
	Invoking the fundamental equation \eqref{eq:fund eq} once more, we have 
    \begin{eqnarray*}R_{n,s,s-1}=
		\frac{[n,s-2,\ldots,1,0]}{[s-1,s-2,\ldots,1,0]}=\sum_{i=s-1}^{n-1}(-1)^{n-i-1}
		\frac{[i,s-2,\ldots,1,0]}{[s-1,s-2,\ldots,1,0]}E_{n-i}.
	\end{eqnarray*}
	Hence a triangular matrix with coefficients in $S$ and ones on the diagonal relates $\mathcal G_n$ to $\{ E_1,\ldots,E_n \}$, so the two sets generate the same ideal. The determinant form of $R_{n,s,s-1}$ further shows that its leading term equals $x_s^{q^n-q^{s-1}}$. These leading terms are pairwise coprime, and therefore $\mathcal G_n$ is a Gr\"obner basis for the Dickson ideal. It is reduced, since no monomial of $R_{n,r,r-1}$ with $r\ne s$ is divisible by $x_s^{q^n-q^{s-1}}$: if $r>s$ then $R_{n,r,r-1}$ has smaller degree than $R_{n,s,s-1}$, and if $r<s$ then $x_s$ does not occur in $R_{n,r,r-1}$.
 	\end{proof}
\begin{rmk}\label{rmk: G bases for Dickson and for symmetric}
Mora and Sala constructed the reduced Gr\"obner basis for the ideal generated by the symmetric invariants with zero constant term in \cite{mora2003grobner}. Let $h_{k}(x_1, \ldots, x_n)$ denote the complete (homogeneous) symmetric function of degree $k$ in the $n$ variables $x_1, \ldots, x_n$. They proved that the set 
\[
\{h_{1} (x_1, \ldots, x_n), h_{2}(x_1, \ldots, x_{n-1}), \ldots, h_{n}(x_1)\},
\]
is the reduced Gr\"obner basis for the ideal generated by the elementary symmetric functions, with respect to the lexicographic order $x_1 < x_2 \ldots < x_n$. One may regard our reduced basis for the Dickson invariants as a $q$-analogue of the Mora-Sala basis. Note that the polynomial $R_{n,s,s-1}$ of Proposition \ref{prop: Grobner basis for Dickson ideal} is $H_{n-s+1}(x_1,\ldots,x_s)$ in Macdonald's notation \cite{Macdonald-Schur}. From our standpoint, this result, like the classical symmetric case, follows as a simple consequence of the fundamental equation, by an argument akin to the proof in Sturmfels \cite[Theorem 1.2.7]{Sturmfels-algorithms}. Mora and Sala, by contrast, relied on a crucial explicit identity linking the Gr\"obnerian symmetric functions to the elementary symmetric functions, whose proof in \cite{mora2003grobner} is rather involved.    
\end{rmk}

    %%%%%%%%%%%%%%%%%%%%%%%%%%%%%%%%%%%

\subsection{Parabolic invariants as modules over the Dickson algebra}\label{subsec: parabolic modules}

%\textbf{[This section should be simplified and be put in the Delta subspace section.]}
	
To answer a question raised in \cite[Question 12.1]{Reiner-Stanton2010}, and also to prepare an alternative basis for $\D_s/\R_{s,m}$ in the next subsection, we pass to another quotient. 
 
 Let $\D_{s,m-s}$ denote the ring $\F_q[x_1,\ldots,x_m]^{\Pa_{s,m-s}}$ of invariants under the parabolic subgroup $\Pa_{s,m-s}$. By Kuhn-Mitchell \cite{Kuhn1986}, $\D_{s,m-s}$ is a polynomial algebra, namely 
 \begin{equation}
 \label{eq: parabolic invariant (s,m-s)}
     \D_{s,m-s}=\F_q[Q_{s,0},\ldots,Q_{s,s-1},\  Q_{m,s},\ldots, Q_{m,m-1}].
 \end{equation} 
 We have then a natural surjection 
 $$\D_s\twoheadrightarrow \D_{s,m-s}/(\D_m^+),$$
 induced by the inclusion $\D_s \subset \D_{s,m-s}$ of Kuhn-Mitchell generators. 
Here it is understood that $(\D_m^+) = (Q_{m,0}, \ldots, Q_{m,m-1})$ is an ideal in $\D_{s,m-s}$, not the entire polynomial ring in $m$ variables.  
% Note that the Hilbert series of the quotient $\D_{s,m-s}/(\D_m^+)$ is $\bmt{m\\ s }_{q,t}$. 
 
\begin{prop} \label{prop: Dickson to parabolic}
The natural surjection 
 $\D_s\twoheadrightarrow \D_{s,m-s}/(\D_m^+)$ induces an isomorphism
    $$\pi: \D_s/\R_{s,m} \xrightarrow{\cong}\D_{s,m-s}/(\D_m^+).$$
\end{prop}

 \begin{proof}
   Recall from the fundamental equation that, if $X$ is a linear combination of $x_1,\ldots,x_m$, then
 $$X^{q^m}=\sum_{j=0}^{m-1} (-1)^{m-j-1} Q_{m,j}X^{q^{j}}.$$
 Using the Laplace expansion, this yields an equality  \[
R_{m,s,i}=\frac{[0,\ldots,\hat i,\ldots,s-1,m]}{L_s}=\sum_{j=0}^{m-1} (-1)^{m-j-1} \frac{[0,\ldots,\hat i,\ldots,s-1,j]}{L_s}Q_{m,j}
\]
for each $0\le i\le s-1$. For $0\le j\le s-1$, the determinant $[0,\ldots,\hat i,\ldots,s-1,j]$ vanishes if $j\not =i$, and equals $(-1)^{s-i-1}L_s$ if $j=i$. The above equality then gives 
\begin{equation}\label{eq: Rmsi in terms of Qm}
 R_{m,s,i} = (-1)^{m-s} Q_{m,i} + \sum_{j=s}^{m-1} (-1)^{m-j-1} R_{j,s,i} Q_{m,j}.    
\end{equation}
Since each $R_{j,s,i}$ is a $\GL_s$-invariant,  it follows from \eqref{eq: Rmsi in terms of Qm} that the first $s$ generators $Q_{m,0},\ldots, Q_{m,s-1}$ of the ideal $(\D_m^+)$ can be replaced by $R_{m,s,0},\ldots,R_{m,s,s-1}$, that is, the ideal $(\D_m^+)$ in $\D_{s,m-s}$ can be rewritten as 
\[ (\D_m^+)=(R_{m,s,0},\ldots, R_{m,s,s-1}, \ Q_{m,s}, \ldots, Q_{m,m-1}). \]
Using the description \eqref{eq: parabolic invariant (s,m-s)} for $\D_{s,m-s}$, we obtain the desired isomorphism 
\begin{align*}
    \D_{s,m-s}/(\D_m^+) &= \F_q[Q_{s,0},\ldots,Q_{s,s-1},\  Q_{m,s},\ldots, Q_{m,m-1}] / (R_{m,s,0},\ldots, R_{m,s,s-1}, \ Q_{m,s}, \ldots, Q_{m,m-1})\\
    &\cong \D_s/(R_{m,s,0},\ldots,R_{m,s,s-1}).
\end{align*} 
 \end{proof}

 By Proposition \ref{prop: Grobner}, we obtain
	
\begin{cor} \label{cor: Delta as basis for parabolic over Dickson}
    For $m \geq s \geq 1$, the set $\Delta^m_s$ is a basis for the $\mathbb{F}_q$-vector space $\D_{s,m-s}/(\D_m^+)$.
\end{cor}	

This result generalizes so as to answer \cite[Question 12.1]{Reiner-Stanton2010}.
	Given a composition $\alpha=(\alpha_1,\ldots,\alpha_\ell)$ of $m$, let $\D_\alpha$ denote the invariant algebra $\F_q[x_1,\ldots,x_m]^{\Pa_\alpha}$ under the parabolic subgroup $\Pa_\alpha$. The question asks for an explicit basis of the vector space $\D_{\alpha}/(\D^+_m).$

According to Kuhn-Mitchell \cite[Theorem 2.2]{Kuhn1986}, the invariant ring $\D_{\alpha}$ is again a polynomial algebra on the generators of the form $Q_{\bar{\alpha}_i, j}$, where $1 \leq i \leq \ell$, $\bar{\alpha}_{i-1} \leq j \leq \bar{\alpha}_{i}-1$. Thus, we may write the ring $\D_\alpha$ as $\D_{\alpha_1} \otimes \Phi^{\alpha_1} \D_{\alpha_2,\ldots,\alpha_\ell}$, where $\Phi$ is defined in \ref{eq: Phi}. It follows that if $\mathcal B$ is a basis of $\D_{\alpha_2,\ldots,\alpha_\ell}$ over $\D_{\alpha_2+\cdots+\alpha_\ell}$, then 
\begin{eqnarray*}
    \D_\alpha &=& \D_{\alpha_1} \otimes \Phi^{\alpha_1} \D_{\alpha_2,\ldots,\alpha_\ell} \\
        &=& \D_{\alpha_1} \otimes \Phi^{\alpha_1}\D_{\alpha_2+\cdots+\alpha_\ell} \otimes \F_q \{ \Phi^{\alpha_1} \mathcal B \} \\
        &=& \D_{\alpha_1,\alpha_2+\cdots+\alpha_\ell}\otimes \F_q \{ \Phi^{\alpha_1} \mathcal B \}.
\end{eqnarray*} 
By Corollary \ref{cor: Delta as basis for parabolic over Dickson},   $\D_{\alpha_1,\alpha_2+\cdots+\alpha_\ell}=\D_m\otimes \F_q\{\Delta^m_{\alpha_1} \}$, and hence $\Delta^m_{\alpha_1}\cdot \Phi^{\alpha_1} \mathcal B$ is a basis of $\D_\alpha$ over $\D_m$. Induction now yields:

\begin{cor} \label{cor: second basis for Parabolic over Dickson}
The set
    $$\Delta^m_{\alpha_1}\cdot \Phi^{\alpha_1}(\Delta^{m-\alpha_1}_{\alpha_2})\cdot \Phi^{\alpha_1+\alpha_2}(\Delta^{m-\alpha_1-\alpha_2}_{\alpha_3}) \cdot \ldots \cdot \Phi^{\alpha_1+\cdots+ \alpha_{\ell-2} }(\Delta^{m-\alpha_1 -\cdots 
- \alpha_{\ell-2} }_{\alpha_{\ell-1}}),$$
forms a basis for the $\mathbb{F}_q$-vector space $\D_{\alpha}/(\D_m^+).$
\end{cor}

\subsection{Another choice for the basis}\label{subsec: another basis}
We close this section by presenting an alternative basis for $\D_s/\R_{s,m}$ in terms of the Schur functions $S_\lambda$. To this end, for $m \geq s \geq 1$, let $\nabla^m_s$ denote the subset of $\D_s$ formed by the polynomials (in the variables $E_1, \ldots, E_s$) of the form
	\[
	\{S_\lambda E_1^{a_1}\cdots E_s^{a_s}\colon 0\le a_i<q^{\lambda_i}, i = 1, \ldots, s\},
	\]
where $\lambda=(\lambda_1,\ldots,\lambda_s)$ ranges over all partitions fitting inside an $s \times (m-s)$ rectangle. Let $\nabla_s$ denote the union of all $\nabla^m_s$.

 The following result was stated without proof in a talk by D. Stanton \cite{slides-stanton}, in which he credited his co-authors on the project. For this reason, we call $\nabla_s$ the LRSW basis, after Lewis, Reiner, Stanton and White. 
	\begin{thm}[LRSW basis]
    \label{stanton} 
		$\nabla_s$ is an $\mathbb{F}_q$-linear basis for $\D_s$.
	\end{thm}
	\begin{proof} It suffices to show that the elements of $\nabla_s$ are $\F_q$-linearly independent. Indeed, the Hilbert series of the space spanned by $\nabla^m_s$ follows from \cite[Theorem 5.6]{Reiner-Stanton2010}, which is exactly 
    $$\bmt{m\\s}_{q,t}=\prod_{i=0}^{s-1}\frac{1-t^{q^m-q^i}}{1-t^{q^s-q^i}}.$$
 As $m$ tends to infinity, we have  
  $$\lim_{m\to \infty}\bmt{m\\s}_{q,t}=\prod_{i=0}^{s-1}\frac{1}{1-t^{q^s-q^i}},$$ 
  which is the Hilbert series of the Dickson invariant algebra $\D_s$.
       
Given a partition $\lambda$ with at most $s$ parts, and $a= (a_1, \ldots, a_s)$ such that $0 \leq a_i < q^{\lambda_i}$ for $1 \leq i \leq s$, Let $S_\lambda E^a$ denote the Schur polynomial 
\[ 
S_\lambda E_1^{a_1}\cdots E_s^{a_s}\in \nabla_s. 
\]
We claim that the leading terms of $S_\lambda E^a$, considered as a polynomial in $\F_q[x_1,\ldots,x_s]$ under the graded lexicographic order $x_1 > \ldots > x_s$, are all distinct. Indeed, from the definition, it is easy to compute the leading term of $S_{\lambda}$, which is 
\[
x_1^{q^{\lambda_1+s-1}-q^{s-1}} x_2^{q^{\lambda_2+s-2}-q^{s-2}} \cdots x_s^{q^{\lambda_s}-q^{0}}. 
\]
For $S_\lambda E^a$, a direct computation then gives 
\begin{equation}\label{eq: LT of Schur}
\lt(S_\lambda E^a)=x_1^{(q^s-q^{s-1})(a_1+\cdots+a_{s}+[\lambda_1]_q)}x_2^{(q^{s-1}-q^{s-2})(a_2+\cdots+a_{s}+[\lambda_2]_q)} \cdots 
x_s^{(q-1)(a_s+[\lambda_s]_q)}. 
\end{equation}
Now one checks easily that the leading terms distinguish the elements of $\nabla_s$, that is, for $S_\lambda E^a$ and $S_\mu E^b$ in $\nabla_s$, then $\lt(S_\lambda E^a)=\lt(S_\mu E^b)$ if and only if $\lambda=\mu$ and $a=b.$ 
The linear independence of $\nabla_s$ follows.
\end{proof}
	\begin{cor}\label{cor: nabla basis}
	For $m \geq s \geq 1$, the set $\nabla^m_s$ is a basis for the quotient $\D_s/\R_{s,m}$. 
	\end{cor}
	\begin{proof}
		If $S_\lambda E^a$ is an element of $\nabla_s$ with $\lambda_1>m-s$, then $S_\lambda E^a$ lies in the ideal $(\D_m^+)$ of $\D_{s,m-s}$ for any $a$. Indeed, when $\lambda_1 \geq m-s+1$, the bottom row of the determinant 
        in the numerator of $S_{\lambda}$ consists of $q^m$-powers, and an argument using the fundamental equation similar to the proof of Proposition \ref{prop: Dickson to parabolic} can be applied.

  Now the image of the isomorphism $$\pi \colon \D_s/\R_{s,m}\xrightarrow{\cong}\D_{s,m-s}/(\D_m^+)$$ has Hilbert series at most that of $\nabla^m_s$. Since the Hilbert series of $\nabla^m_s$ equals $\bmt{m\\s}_{q,t}$, the result follows. 
	\end{proof}
	%%%%%%%%%%%%%%%%%%%%
    %%%%%%%%%%%%%%%%%%%%%
	\section{The delta operator} \label{sec:delta}
    In this section, we present the key construction of this paper: an operator which produces new invariants of higher rank from old invariants of lower rank. The construction itself, together with its two most important properties, polynomiality and invariance, appears in \cite{HHN-TAMS}, but the proofs given there are rather ad hoc. We develop the basic properties of the delta operator again from the beginning, by more elementary means, and we establish in addition several deeper properties.

 \subsection{Definition and basic properties}

	We now recall the definition of the operator $\delta$ from \cite{HHN-TAMS}. Let $\F_q (X)$ denote the ring of rational functions in $|X|$ variables, for a finite set $X$. 
	\begin{definition}\label{def: delta} Let $m, s,s'$ be nonnegative integers, $s\leq s'$. Define an $\mathbb{F}_q$-linear operator
    \[
    \delta_{s+1;m} \colon \F_q (x_1,\ldots,x_{s'})\to \F_q(x_1,\ldots,x_{s'+1})
    \]
		as follows:  
	\[
    \delta_{s+1;m}(f)=\frac{\begin{vmatrix}
				x_1 & \cdots &x_{s+1} \\
				x_1^q & \cdots &x_{s+1}^q \\
				\vdots & \ddots & \vdots\\
				x_1^{q^{s-1}} & \cdots & x_{s+1}^{q^{s-1}}\\
				x_1^{q^m} f(\widehat{x_1},x_2,\ldots,x_{s'+1})& \cdots & x_{s+1}^{q^m}f(x_1,\ldots,\widehat{x_{s+1}},\ldots,x_{s'+1})
		\end{vmatrix}}{
			\begin{vmatrix}
				x_1 & \cdots &x_{s+1} \\
				x_1^q & \cdots &x_{s+1}^q \\
				\vdots & \ddots & \vdots\\
				x_1^{q^{s}} & \cdots & x_{s+1}^{q^{s}}
		\end{vmatrix}}.
    \]
    Here $f$ is a rational function in $s'$ variables, and the hat over a variable marks its omission. 
	\end{definition}
	Thus $\delta_{s+1;m}$ changes the degree by $q^m-q^{s}$, and it affects only the first $s$ variables. More precisely, if $s' \geq s+1$ and $f$ takes the form 
    \[
     f=\sum_{i} f_i (x_1,\ldots,x_{s}) \cdot g_i(x_{s+1},\ldots, x_{s'}),
    \]
    then 
    \begin{equation}\label{eq: delta affect first s variables}
        \delta_{s+1;m}(f)=\sum_{i} \delta_{s+1;m}(f_i) \cdot g_i(x_{s+2},\ldots,x_{s'+1}).
    \end{equation}
	In particular, for $s=0$ the formula simplifies to
	\begin{equation}\label{eq: delta1}
    \delta_{1;m}(f(x_1, \ldots, x_{s'}))=x_1^{q^m-1} \; f(x_2,\ldots,x_{s'+1}).
    \end{equation}
    
	Expanding the numerator of $\delta_{s+1;m}$ by Laplace along its last row yields another description of the delta operator, which will be useful later:
	\begin{equation}\label{eq: Laplace last row of delta}
    \begin{aligned}
    \delta_{s+1;m}(f)
    =& \frac{1}{L_{s+1}}\sum_{j=1}^{s+1}  (-1)^{s+1-j} L_s (x_1,\ldots,\hat x_j, \ldots,x_{s+1}) f(x_1,\ldots,\hat x_j,\ldots,x_{s+1})x_j^{q^m}\\
    =&\sum_{j=1}^{s+1} \frac{f(x_1,\ldots,\hat x_j,\ldots,x_{s'+1})x_j^{q^m}}{V(x_1,\ldots,\hat x_j, \ldots,x_{s+1},x_j)}.
    \end{aligned}
    \end{equation}

We now record two important properties of the delta operator, both valid without any further hypothesis on the input function. First, the following differential rule already appears in \cite[Proposition 8.4]{HHN-TAMS}, albeit with a rather ad hoc proof. To keep the paper self-contained, we give a simple and direct argument below.  
    
    \begin{prop}\label{prop: differential}
		If $f$ is a rational function of $r$ variables with $r\ge s$ then
		$\delta_{s+2;m}\delta_{s+1;m}(f)=0$.
	\end{prop}
\begin{proof}
From equation \eqref{eq: Laplace last row of delta}, we see that $L_{s+2} \delta_{s+2;m} (\delta_{s+1;m}(f))$ equals
\begin{equation*}
 \sum_{i=1}^{s+2} (-1)^{s+2-i} L_{s+1} (x_1, \ldots, \hat{x_i}, \ldots x_{s+2}) \delta_{s+1;m}(f) (x_1, \ldots, \hat{x_i}, \ldots x_{s+2}) x_i^{q^m}, 
\end{equation*}
and again by \eqref{eq: Laplace last row of delta}  
\begin{multline*}
 L_{s+1} (x_1, \ldots, \hat{x_i}, \ldots x_{s+2}) \delta_{s+1;m}(f) (x_1, \ldots, \hat{x_i}, \ldots x_{s+2}) = \sum_{j=1, j \neq i}^{s+2} (-1)^{s+1-j} L_s (\hat{x_i}, \hat{x_j}) f(\hat{x_i}, \hat{x_j}) x_j^{q^m}.   
\end{multline*}
Combining the above equations, and consider the coefficient of $f(\hat{x_i}, \hat{x_j})$, it suffices to show that 
    \[
\sum_{i=1}^{s+2}(-1)^{s+2+i}x_i^{q^m}\bigg( \sum_{j=1, j\ne i}^{s+2} \epsilon(i,j) x_j^{q^m}L_s(x_1,\ldots,\hat x_i,\ldots, \hat x_j,\ldots,x_{s+2})
\bigg)=0,
    \]
    where $\epsilon(i,j)=(-1)^{s+1+j}$ if $j<i$ and $\epsilon(i,j)=(-1)^{s+2+j}$ if $j>i$. Cancelling the paired opposite terms on the left-hand side yields the desired result.
\end{proof}
Our second result is a commutation rule relating the Dickson invariants and the delta operator. 
	\begin{prop} \label{prop: commutator}
		Let $m \geq 1$ be a positive integer. For each rational function $f$ in $r$ variables with $r\ge s$, and $0 \leq i \leq s-1$, the following identity holds: 
		\[ 
        Q_{s,i}\delta_{s+1;m}(f)- \delta_{s+1;m}(Q_{s,i}f)=\delta_{s;m}(Q_{s-1,i}f).
		\]
	\end{prop} 
	\begin{proof}
    By \eqref{eq: Laplace last row of delta}, the required identity follows from the following statement: for each $1 \leq j \leq s$, 
		\begin{equation}\label{eq: commutation rule - explicit}
		\frac{Q_{s,i}(x_1, \ldots, x_s) -Q_{s,i}(x_1,\ldots,\hat x_j,\ldots,x_{s+1}) }{V_{s+1}(x_1,\ldots,\hat x_j, \ldots,x_{s+1},x_j)}
		= \frac{Q_{s-1,i}(x_1,\ldots,\hat x_j,\ldots,x_{s})}{V_s(x_1,\ldots,\hat x_j,\ldots,x_{s},x_j)}.
			\end{equation}
We make use of the well-known identity  $Q_{s,i} = V_s^{q-1} Q_{s-1,i} + Q_{s-1,i-1}^q$ recalled in \eqref{eq: Q and V relations}. 
\begin{multline*}
Q_{s,i} (x_1, \ldots, x_s) - Q_{s,i}(x_1,\ldots,\hat x_j,\ldots,x_{s+1}) =Q_{s,i} (x_1, \ldots, \hat{x_j}, \ldots,x_s, x_j) - Q_{s,i}(x_1,\ldots,\hat x_j,\ldots,x_{s+1}) \\ =(V_s^{q-1}(x_1, \ldots, \hat{x_j}, \ldots,x_s, x_j) - V_s^{q-1} (x_1, \ldots, \hat{x_j}, \ldots, x_{s+1})) Q_{s-1,i} (x_1 \ldots, \hat{x_j}, \ldots, x_s). 
\end{multline*}
Finally, we invoke another well-known description of the $V$ function \eqref{eq: V function} and the fundamental equation \eqref{eq:fund eq}, the product
\[
[V_s^{q-1}(x_1, \ldots, \hat{x_j}, \ldots,x_s, x_j) - V_s^{q-1} (x_1, \ldots, \hat{x_j}, \ldots, x_{s+1})] V_s^{q-1}(x_1, \ldots, \hat{x_j}, \ldots,x_s, x_j) 
\]
is equal to
\begin{align*}
 \prod_{\lambda \in \mathbb{F}_p} [V_s(x_1, \ldots, \hat{x_j}, \ldots,x_s, x_j) - \lambda V_s (x_1, \ldots, \hat{x_j}, \ldots, x_{s+1})] 
=& \prod_{\lambda \in \mathbb{F}_p} V_s(x_1, \ldots, \hat{x_j}, \ldots,x_s, x_j - \lambda x_{s+1})\\
=& V_{s+1}(x_1,\ldots,\hat x_j, \ldots,x_{s+1},x_j).
\end{align*}
The last equality is essentially the description of the function $V_{s+1}$ as a product of linear terms, following \eqref{eq: V function}. 
  
	\end{proof}   
 
Our next result provides a closer link between the delta operator and Macdonald's $\GL$-Schur functions, which will be used in the proof of the modified parabolic conjecture in subsequent sections. 

\begin{lem}\label{lem: delta of Schur}
Let $s \geq 1$ and $\lambda = (\lambda_1 \geq \ldots \geq \lambda_s \geq 0)$ be a partition with at most $s$ parts. Then 
\begin{equation}\label{eq: delta act on schur}
 \delta_{s+1;m} S_{\lambda} (x_1, \ldots, x_s) = \frac{[\lambda_s+0, \lambda_{s-1}+1, \ldots, \lambda_1 + s-1,m]}{L_{s+1}}. 
\end{equation}
Consequently, 
\begin{enumerate}
    \item[(1)] If $m \geq s+1$, then  $\delta_{s+1;m} (Q_{s,i})= R_{m,s+1,i}$, where $0 \leq i \leq s$, and $R_{m,s+1,i}$ is defined in \ref{def: R generator and ideal}.  
    \item[(2)] More generally, $\delta_{s+1;m}$ adjoins a first row of length $m-s$ to the indexing partition. That is, if $\lambda_1 \leq m-s$, then 
    \[
    \delta_{s+1;m} S_{(\lambda_1, \ldots, \lambda_s)} (x_1, \ldots, x_s) = S_{(m-s, \lambda_1, \ldots, \lambda_s)} (x_1, \ldots, x_{s+1}). 
    \]
\end{enumerate}
\end{lem}
\begin{proof}
The proof is just a simple application of Laplace expansion along the last row of the numerator of $\delta_{s+1;m} (S_{\lambda})$. Indeed, the Laplace expansion has the form
\[
\sum_{i=1}^{s+1} (-1)^{s+1+i} x_i^{q^m} S_{\lambda} (x_1, \ldots, \widehat{x_i}, \ldots  x_{s+1}) L_{s} (x_1, \ldots, \widehat{x_i}, \ldots, x_{s+1}).  
\]
For each summand, the product of the last two terms 
\[
S_{\lambda} (x_1, \ldots, \widehat{x_i}, \ldots  x_{s+1}) L_{s} (x_1, \ldots, \widehat{x_i}, \ldots, x_{s+1})
\]
is the determinant in the numerator of $S_{\lambda} (x_1, \ldots, \widehat{x_i}, \ldots  x_{s+1})$, and we can apply the Laplace expansion (in reverse) to rewrite the alternating sum as an $(s+1) \times (s+1)$ determinant. 
\end{proof}
In general, $\delta_{s+1;m} (S_{\lambda})$ is, up to a sign, another Schur polynomial $S_{\nu}$ in more than $1$ variables, where $\nu$ is obtained by rearranging the numerator of \eqref{eq: delta act on schur} in increasing order. Note that for $i=s$, item (1) reads $\delta_{s+1;m}(1) = R_{m,s+1,s}$, and so  the reduced Gr\"obner basis in Proposition \ref{prop: Grobner basis for Dickson ideal} can be written as $\mathcal{G}_n = \{\delta_{s;n} (1) \colon 1 \leq s \leq n\}$. 

We record here a simple identity relating the classical Dickson invariants and the Macdonald Schur function $R_{m,s,i}$.    
\begin{cor}\label{cor: Relations in R}
For $m \geq s \geq 1$ and for any $0 \leq i \leq s$, we have the following identity
\[
Q_{s,i} R_{m,s+1,s} - R_{m,s+1,i} = R_{m,s,i}. 
\]
\end{cor}
\begin{proof}
Recall from Lemma \ref{lem: delta of Schur} that $R_{m,s+1,s} = \delta_{s+1;m} (Q_{s,s}) = \delta_{s+1;m}(1)$, $R_{m,s+1,i} = \delta_{s+1;m} (Q_{s,i})$, and $R_{m,s,i} = \delta_{s;m} (Q_{s-1,i})$. The required identity follows immediately from the above commutation rule. 
\end{proof}
     \subsection{Polynomial property}\label{subsec: polynomiality}
By construction, it is far from clear when $\delta_{s+1;m}(f)$ is a polynomial. A substantial part of our earlier work addressed this question, since our description of 
    a basis for $\Qcal_m(n)^G$ rests on iterated applications of $\delta$. In what follows we offer a more conceptual approach, with a considerably simpler proof of the main technical criterion for the polynomiality of iterated delta operators. 

We begin with a simple observation. 
\begin{prop}\label{prop:functional equation}
Let $m, s, s'$ be nonnegative integers with $s \leq s'$, and let $f$ be a polynomial in $s'$ variables.
Then $\delta_{s+1;m} (f)$ is a polynomial if and only if $f$ satisfies the following functional equation for all $s$-tuples of scalars $(a_1, \ldots, a_s) \in \mathbb{F}_q^s$:
	\begin{equation}\label{eq: functional eq}
	(\sum_{j=1}^s a_j x_j)^{q^m} f(x_1, \ldots  x_{s'}) =   \sum_{i=1}^s a_i x_i^{q^m} f(x_1, \ldots, \widehat{x_i}, \ldots, x_s, \sum_{j=1}^s a_j x_j, \ldots, x_{s'}). 
	\end{equation}        
\end{prop}

\begin{proof}
Suppose $\delta_{s+1;m}(f)$ is a polynomial. Then the determinant in its numerator vanishes whenever a linear relation holds among the $x_i$, $1 \leq i \leq s+1$, in particular when $x_{s+1} = \sum_{i=1}^s a_i x_i$ for some $a_i \in \mathbb{F}_q$. Subtracting the linear combination $\sum_i a_i (\text{Column i})$ from the $(s+1)$th column then yields equation \eqref{eq: functional eq}. 

Conversely, suppose $f$ satisfies the functional equation \eqref{eq: functional eq}. Taking the $s$-tuple with $a_i = 0$ for all $i \neq j$ and $a_j = 1$, for $1 \leq j \leq s$, we obtain 
\[
f(x_1, \ldots, x_s,x_{s+1} \ldots, x_{s'}) = f(x_1, \ldots, \widehat{x_j}, \ldots, x_s, x_j, x_{s+1} \ldots x_{s'}). 
\]
Hence $f$ is symmetric in the first $s$ variables. By symmetry, the determinant of $\delta_{s+1;m}(f)$ vanishes whenever $x_{k+1}$ is a linear combination of the first $k$ variables, for each $1 \leq k \leq s$. Thus $\delta_{s+1;m}(f)$ is a polynomial.   
\end{proof}
\begin{definition}
A polynomial $f$ is said to be $(s,m)$-good if it satisfies the functional equation \eqref{eq: functional eq}. A polynomial $f$ is $s$-good if it is $(s,m)$-good for all $m \geq 0$. 
\end{definition}
Thus $f$ is $(s,m)$-good if and only if $\delta_{s+1;m}(f)$ is a polynomial. 
In particular, if $f$ is in the kernel of $\delta_{s+1;m}$, then it is $(s,m)$-good. It follows immediately from \eqref{eq: functional eq} that a $(1,m)$-good polynomial is simply one in which the exponent of the first variable, in every monomial of $f$, is divisible by $(q-1)$. 

We record some further properties. 
\begin{prop}\label{prop: sm good properties} Let $s,m$ be nonnegative integers. 
\begin{enumerate}
\item If $f$ is $(s,m)$-good, then it is symmetric in the first $s$ variables. 
\item If $f$ is $(s,m)$-good, then it is $(k,m)$-good for each $k \leq s$. 
    \item If $f$ is $(s,m)$-good, then all exponents of the first $s$ variables are divisible by $(q-1)$. 
    \item If $f$ is $\GL_s$-invariant in the first $s$ variables, then it is $s$-good. 
    \item If for some fixed $s \geq 1$, $f$ is $(s,m)$-good for all $0 \leq m < s$, then it is $s$-good. In this case, $f$ must be $\GL_s$-invariant in the first $s$ variables.  
    \item The set of $(s,m)$-good polynomials, which contains $\D_s$, forms a $\D_s$-submodule of $\mathbb{F}_q[x_1, \ldots, x_{s'}]$ where the Dickson algebra $\D_s$ acts on the first $s$ variables.
\end{enumerate}
\end{prop}
\begin{proof}
The first statement was already proven in the proof above. The second follows 
from the function equation \ref{eq: functional eq} by setting all $a_j =0$ for $k <j \leq s$. The third property follows from (1) and (2) 
because $f$ is symmetric in the first $s$ variables and is $(1,m)$-good. 

For (4), observe that if $a_i \neq 0$, then, $f$ being $\GL_s$-invariant in the first $s$ variables, we have
\[
f(x_1, \ldots, \widehat{x_i}, \ldots, x_s, \sum_{j=1}^s a_j x_j, \ldots, x_{s'}) = f(x_1, \ldots, \widehat{x_i}, \ldots, x_s, x_i, \ldots, x_{s'}) = f(x_1, \ldots, x_s, \ldots, x_{s'}). 
\]
Hence both sides of equation \eqref{eq: functional eq} agree. 

Statement (5) follows from the fundamental equation \eqref{eq:fund eq}: for $1 \leq i \leq s$ we may write 
\[
x_i^{q^m}= \sum_{t=0}^{s-1} (-1)^{s-t-1}  Q_{s,t}^{q^{m-s}} x_i^{q^{m-s+t}}.   
\]
Hence equation \eqref{eq: functional eq} holds for $m$ whenever it holds for $m-1, \ldots, m-s$. 

Now suppose $f$ is $(s,m)$-good for all $m \geq 0$. Take the $s$-tuples $(a_1, \ldots, a_s)$ with $a_j = 0$ for all $j \geq 3$; then equation \eqref{eq: functional eq} becomes
\begin{multline*}
a_1 x_1^{q^m} (f(x_1, \ldots, x_{s'}) - f(x_2, \ldots, x_s, a_1 x_1 + a_2 x_2, \ldots, x_{s'})) =\\  a_2 x_2^{q^m} (f(x_1, \widehat{x_2},  \ldots, x_s, a_1 x_1 + a_2 x_2, \ldots, x_{s'}) - f(x_1, \ldots, x_{s'})).
\end{multline*}
As this holds for all $m \geq 0$, we conclude that, for all $a_2 \neq 0$, 
\[
f(x_1, \ldots, x_{s'}) = f(x_2, \ldots, x_s,  a_1 x_1 +  a_2 x_2, \ldots, x_{s'}). 
\]
Hence $f$ is $\GL_2$-invariant in the first two variables, and the conclusion follows, since $f$ is already symmetric in the first $s$ variables. 

Finally, if $f$ is $(s,m)$-good, then so is $Qf$ for any $\GL_s (\mathbb{F}_q)$-invariant polynomial $Q$ in the first $s$ variables. 
\end{proof}

\begin{cor}
   \label{cor: sm good to s+1m good}
    If $f$ is $(s,m)$-good, then $\delta_{s+1;m}(f)$ is $(s+1,m)$-good.  
\end{cor}

\begin{proof}
    Since $f$ is $(s,m)$-good, $\delta_{s+1;m}(f)$ is a polynomial. By Proposition \ref{prop: differential}, this polynomial is killed by $\delta_{s+2;m}$, so it is $(s+1,m)$-good. 
\end{proof}

 This Corollary allows us to deal with iterated applications of the delta operator (compare with \cite[Corollary 3.2]{HHN-TAMS}.  
 
\begin{cor}\label{cor: polynomiality} Let $k \geq 1$ be a positive integer. Suppose $f_k$ is a $(k-1,m)$-good polynomial and, for each $1 \leq s < k$, let $f_s$ be a $\GL_{s-1}$-invariant polynomial in the first $(s-1)$ variables. Then for any $k$-tuple of non-negative integers $(i_1, \ldots, i_k)$, the function
		\[
\delta_{1;m}^{i_1} (f_1 \delta_{2;m}^{i_2} (f_2 \ldots (\delta_{k;m}^{i_k} f_k)) \ldots ),  
\]
is a polynomial.  
	\end{cor}
  	\begin{proof}
	Since $f_k$ is $(k-1,m)$-good, $\delta_{k;m} (f_k)$ is a polynomial and is $(k,m)$-good. In particular it is again $(k-1,m)$-good, so we may apply $\delta_{k;m}$ once more. Thus $\delta_{k;m}^{i_k}(f_k)$ is a polynomial and $(k-1,m)$-good. Since $f_{k-1}$ is a genuine $\GL_{k-1}$-invariant in the first $(k-1)$ variables, the product $f_{k-1} \delta_{k;m}^{i_k}(f_k)$ remains $(k-1,m)$-good, and we may apply $\delta_{k-1;m}$. The rest of the proof iterates this process. 
	\end{proof} 
    This result guarantees that all of our later constructions involving iterated delta operators are polynomial. Note that the proof requires each $f_s$, for $s<k$, to be a genuine $\GL_{s-1}$-invariant, not merely $(s-1,m)$-good, since the product of two good polynomials need not be good. 	
    
\begin{rmk}
The corollary above lets us produce new good polynomials from old ones. For example, starting with a $(1,m)$-good polynomial such as $f = Q_{1,0}^k$ with $0\le k\le (q^m-q)/(q-1)$, we obtain a $(2,m)$-good polynomial by applying $\delta_{2;m}$:  
% \[
% \delta_{2;m} (Q_{1,0}^2) =  x_1^{q^m-q} x_2^{2(q-1)} + x_1^{q^m-2q+1} x_2^{3(q-1)} + \ldots + x_1^{2(q-1)} x_2^{q^m-q}.
% \]
\[
\delta_{2;m} (Q_{1,0}^k) =  \sum_{i=0}^{(q^m-q)/(q-1)-k}x_1^{q^m-q-i(q-1)}x_2^{(i+k)(q-1)}.
\]
This polynomial, denoted $y_{k}$ in \cite{Goyal}, is not a Dickson polynomial in general.   
\end{rmk}

Determining the $\D_s$-submodule of $\mathbb{F}_q [x_1, \ldots, x_s]$ consisting of all $(s,m)$-good polynomials is an interesting problem. We can prove the following.
\begin{prop}\label{prop: (2,m)-good when q=2}
For $q=2$ and $m \geq 1$, the set of $(2,m)$-good polynomials in $2$ variables is a free module over the Dickson algebra $\D_2$ generated by $1$ and $y_{2} = x_1^{2^m-2}x_2^2 + \ldots + x_2^{2^m-2}x_1^2$ in degree $2^m$. 
\end{prop}
\begin{proof}
Suppose $f$ is a $(2,m)$-good polynomial. Choosing $a_1 = a_2 = 1$, we have from \eqref{eq: functional eq}
\begin{equation}\label{eq: f(x,y) good relation}
    x_1^{2^m} f(x_2, x_1 + x_2) + x_2^{2^m} f(x_1, x_1 + x_2) = (x_1 + x_2)^{2^m} f(x_1, x_2). 
\end{equation} 
On the other hand, $f$ is symmetric, and a basis for the ring of symmetric functions in two variables over the Dickson algebra $\D_2$ is the set
\[
\{1, x_1 + x_2, x_1 x_2\}. 
\]
Hence $f$ takes the form 
\[
f = f_1 + (x_1 + x_2) f_2 + x_1 x_2 f_3,
\]
where $f_1,f_2,f_3 \in \D_2$. Equation \eqref{eq: f(x,y) good relation} above then becomes
\begin{equation}\label{eq: (2,m)-good condition}
 (x_1^{2^m} x_2 + x_1 x_2^{2^m})f_2 + (x_1^{2^m} x_2^2 + x_1^2 x_2^{2^m}) f_3= 0.     
\end{equation}
A direct inspection gives
\[
\gcd (x_1^{2^m} x_2 + x_1 x_2^{2^m}, x_1^{2^m} x_2^2 + x_1^2 x_2^{2^m}) = x_1^2 x_2 + x_1 x_2^2 = Q_{2,0}. 
\]
It follows from \eqref{eq: (2,m)-good condition} that
$f_2 = g\frac{x_1^{2^m} x_2^2 + x_1^2 x_2^{2^m}}{Q_{2,0}}$ and $f_3 = g\frac{x_1^{2^m} x_2 + x_1 x_2^{2^m}}{Q_{2,0}}$ for some polynomial $g\in D_2$, and thus
\begin{align*}
    (x_1 + x_2) f_2 + x_1 x_2 f_3 &= 
g \frac{(x_1 + x_2) (x_1^{2^m} x_2^2 + x_1^2 x_2^{2^m})  + x_1 x_2 (x_1^{2^m} x_2 + x_1 x_2^{2^m})}{Q_{2,0}}  \\
& = g \frac{x_1^{2^m} x_2^3 + x_2^{2^m} x_1^3}{Q_{2,0}} = gy_2. 
\end{align*} 
Thus $f$ is generated by $1$ and $y_2$ over $\D_2$. Finally, since $y_{2}$ is not a genuine $\GL_2$-invariant for $m \geq 1$, the conclusion follows. 
\end{proof}
We expect an analogous statement for $q>2$: that the space of $(2,m)$-good polynomials in two variables is a free module over the Dickson algebra $\D_2$, generated by $1$ and $\{y_{2}, \ldots, y_{q}\}$, where $y_{k}=\delta_{2;m} (Q_{1,0}^k)$ in Goyal's notation. 

\subsection{Invariance property}\label{subsec: invariant property of delta}
We now turn to the invariance of $(s,m)$-good polynomials. Since we work throughout with a fixed $m$, we suppress the $m$ in $\delta_{s+1;m}$ for the remainder of this section. 

We first recall a definition from \cite[Section 4]{HHN-TAMS} concerning the $(s,m)$-invariance property. 

\begin{definition}
   A polynomial $f \in S= \F_q [x_1, \ldots, x_s]$ is \emph{$(s,m)$-invariant} if it satisfies the following conditions: 
\begin{enumerate}
    \item[(1)] $f$ is invariant under the action of the diagonal subgroup of $\GL_s$. In other words, all exponents in $f$ are divisible by $(q-1)$. 
    \item[(2)] $f(x_1, \ldots, x_i, \ldots, x_j+x_i, \ldots, x_s) = f(x_1, \ldots, x_s) + (x_i^{q^m})$ for all $1 \leq i <j \leq s$. 
\end{enumerate}
where $(x_i^{q^m})$ denotes the ideal of $S$ generated by $x_i^{q^m}$. 
\end{definition}
 By definition, an $(s,m)$-invariant polynomial is invariant in $\Qcal_m(s)$ under the Borel subgroup of $\GL_s (\mathbb{F}_q)$. 
The next result shows that goodness leads to even better behavior. 

\begin{prop}\label{prop: good implies invariant}
    If $f$ is $(s,m)$-good, then it is $(s,m)$-invariant. 
\end{prop}
\begin{proof}
We already know that an $(s,m)$-good polynomial is a sum of monomials all of whose exponents are divisible by $(q-1)$. It remains to verify the second property. 

Given a pair of indices $i <j$, apply equation \eqref{eq: functional eq} to the $s$-tuple $(a_1, \ldots, a_s)$ with $a_i = a_j =1$ and all other $a_t$ equal to zero. This gives 
\[
(x_i + x_j)^{q^m} f(x_1 \ldots, x_s) = x_i^{q^m} f(x_1, \ldots, \widehat{x_i}, \dots, x_s, x_i + x_j) + x_j^{q^m} f(x_1, \ldots, \widehat{x_j}, \dots, x_s, x_i + x_j),    
\]
 or equivalently,
 \begin{multline*}
x_i^{q^m} [f(x_1 \ldots, x_s) - f(x_1, \ldots, \widehat{x_i}, \dots, x_s, x_i + x_j)]=
x_j^{q^m} [ f(x_1, \ldots, \widehat{x_j}, \dots, x_s, x_i + x_j) - f(x_1 \ldots, x_s)].    
\end{multline*}
It follows that the difference $f(x_1, \ldots, \widehat{x_j}, \dots, x_s, x_i + x_j) - f(x_1 \ldots, x_s)$ is divisible by $x_i^{q^m}$. Finally, since $f$ is symmetric in the first $s$ variables, we have 
 \[
f(x_1 \ldots, \widehat{x_j}, \ldots, x_s, x_i + x_j) = f(x_1 \ldots, x_i + x_j, \ldots, x_s),
 \]
 where $x_i+x_j$ is in the $j$th position. This completes the proof. 
\end{proof}

\begin{cor}\label{cor: good implies GL invariant}
    If $f$ is $(s,m)$-good, then $f$ is a $\GL_s$-invariant modulo the ideal $I_m$.
\end{cor}

\begin{proof}
    This rests on a well-known fact about the general linear group $\GL_n (\mathbb{F}_q)$: it is generated by the group of permutation matrices (which will be identified with the symmetric group $\Sigma_n$), the invertible diagonal subgroup, and the transvection in the rank  $2$ Borel subgroup $\Bo_2$ that sends $x_1 \mapsto x_1$, $x_2 \mapsto x_2 + x_1$ and fixes all other variables. In our case, if $f$ is $(s,m)$-good, then it is $(s,m)$-invariant, hence invariant modulo $I_m$ under the Borel subgroup $\Bo_s$. Being $(s,m)$-good, it is also symmetric in the first $s$ variables. 
\end{proof}

\begin{prop} [{\cite[Proposition 4.3]{HHN-TAMS}}] \label{k-invariant} Suppose $s \leq r$ and $f$ is both $(r,m)$-invariant and $(s,m)$-good. Then $\delta_{s+1}(f)$ is $(r+1,m)$-invariant.
\end{prop}

	\begin{proof}  
			Let $N$ denote the numerator of $\delta_{s+1} (f)$:  
		$$N  = \begin{vmatrix}
			x_1 & \cdots &x_{s+1} \\
			\vdots & \cdots & \vdots\\
			x_1^{q^{s-1}} & \cdots & x_{s+1}^{q^{s-1}}\\
			x_1^{q^m} f(\widehat{x_1},x_2,\ldots,x_{r+1})& \cdots & x_{s+1}^{q^m}f(x_1,\ldots,\widehat{x_{s+1}},\ldots,x_{r+1})
		\end{vmatrix}.$$
          For $1\le \ell\le s+1$,  let $X_\ell=x_\ell^{q^m}f(x_1,\ldots,\widehat{x_\ell},\ldots,x_{r+1})$ be the $\ell$-th entry in the last row of $N$, and $Y_\ell=L_s(x_1,\ldots,\widehat{x_\ell},\ldots,x_{s+1})$ the corresponding minor.
          
        Consider the operator $\sigma$ that sends $x_j$ to $x_j+x_i$ for some $1\le i<j\le r+1$ and fixes all other $x_{\ell}$, $\ell \neq j$. 
        Since $\sigma(\delta_{s+1;m}(f))=\sigma(N)/\sigma(L_{s+1})=\sigma(N)/L_{s+1}$ is a polynomial, $\sigma(N)$ is divisible by $L_{s+1}$. 
        
        We must show that $\sigma(N)-N$ is divisible by $x_i^{q^m}L_{s+1}$.
        Since $f$ is $(s,m)$-good, $\delta_{s+1}(f)$ is $(s+1,m)$-good, and hence $(s+1,m)$-invariant (Proposition \ref{prop: good implies invariant}). It therefore suffices to assume $j>s+1$, in which case the action of $\sigma$ on $N$ affects only the last row.
    
	If $s+1<i<j$, then $\sigma (X_\ell)=X_\ell \mod (x_i^{q^m})$, since $f$ is $(r,m)$-invariant. By Laplace expansion along the last row, $\sigma (N) -N$ is divisible by $x_i^{q^m}$, and hence by $x_i^{q^m}L_{s+1}$, since $x_i$ does not occur in $L_{s+1}$.
	
	It remains to consider the case $i\le s+1<j$. In this case, it is clear that $Y_{\ell}$, for any $\ell \leq s+1$, is fixed by $\sigma$ since it does not contain $x_j$. We have the following congruences:
	
   \noindent \textbf{Case $\ell=i$:} Since
		\[\sigma(x_i^{q^m}f(x_1,\ldots,\widehat{x_i},\ldots,x_{r+1}) ) = x_i^{q^m}f(x_1,\ldots,\widehat{x_i},\ldots,x_j+x_i,\ldots,x_{r+1})\]
		and $x_i$ divides $f(x_1,\ldots,\widehat{x_i},\ldots,x_j+x_i,\ldots,x_{r+1})-f(x_1,\ldots,\widehat{x_i},\ldots,x_j,\ldots,x_{r+1})$, we get $\sigma(X_i)=X_i \mod (x_i^{q^m+1})$. It follows that $\sigma(X_i Y_i)-X_iY_i$ is divisible by $x_i^{q^m+1}$.
		
\noindent	\textbf{Case $\ell\neq i$:} Since 
		\[\sigma(x_{\ell}^{q^m}f(x_1,\ldots,\widehat{x_\ell},\ldots,x_j, \ldots, x_{r+1}) ) = x_\ell^{q^m}f(x_1,\ldots,\widehat{x_\ell},\ldots,x_j+x_i,\ldots,x_{r+1})\]
		and $f$ is $(r,m)$-invariant, we get $\sigma(X_\ell)=X_\ell \mod (x_i^{q^m})$. Since $Y_\ell$ is divisible by $x_i$, the difference $\sigma(X_\ell Y_\ell)-X_\ell Y_\ell$ is again divisible by $x_i^{q^m+1}$.
	
Using Laplace expansion along the last row, we conclude that $\sigma(N)-N$ is divisible by $x_i^{q^m+1}$, and hence by $x_i^{q^m}L_{s+1}$, since $\LCM(x_i^{q^m+1},L_{s+1})=x_i^{q^m}L_{s+1}$.
\end{proof}

To proceed, we need the following description of iterated delta operators from \cite[Proposition 2.1]{HHN-TAMS}. 
\begin{prop}  \label{prop: iterate-delta} 
		If $f(x_1,\ldots,x_s)$ is a rational function in $s$ variables and $h$ is a positive integer, then the following formula holds: 
		$$\delta_{s+1}^h(f) =\sum_{\substack{I \cup J = [s+h] \\ |I|=s, |J|=h  }} \frac{f({I }) \varphi^m (J) }{V(I,J)}.$$
		Here, if $I=\{i_1<\cdots <i_s\}$ and $J=\{j_1<\cdots <j_h \}$ are complementary subsets of $[s+h]:=\{1,\ldots,s+h\}$, then $f(I)=f(x_{i_1},\ldots,x_{i_s})$, $\varphi^m(J)=(x_{j_1} \ldots x_{j_h})^{q^m}$ and 
		$$V(I,J) =V(x_{i_1},\ldots,x_{i_s},x_{j_1} )\cdots V(x_{i_1},\ldots,x_{i_s},x_{j_h} ).$$
	\end{prop}

\begin{rmk} \label{delta-symmetric}The description above implies, in particular, that if $f$ is symmetric in the first $s$ variables, then $\delta_{s+1}^h(f)$ is symmetric in the first $s+h$ variables.
\end{rmk}
    
Now fix a positive integer $n$. We may regard the iterated delta $\delta_{s+1}^{n-s}$ as an operator from rational functions in $s \leq n$ variables to rational functions in $n$ variables. Define  
\begin{equation}\label{eq: P operator}
\Pb_{n,s}(f):=\sum_{\substack{I \cup J = [n] \\ |I|=s, |J|= n-s  }} \frac{f({I }) \varphi^m (J) }{V(I,J)}.
\end{equation}
By induction on the number of iterations of $\delta_{s+1}$,
the identification of $\delta_{s+1}^{n-s}(f)$ to $\Pb_{n,s}(f)$ follows from the following more general result, which simultaneously generalizes Propositions \ref{prop: iterate-delta} and \ref{prop: differential}. 

\begin{prop}\label{prop: delta acting on Pns} 
For $s+1\le n$ and $r\le n+1$, we have
$$\delta_{r}(\Pb_{n,s}(f)) = \sum_{i=0}^s(-1)^{s-i} \frac{[0,1,\ldots,r-2,i]}{[0,1,\ldots,r-1]} \Pb_{n+1,s}(Q_{s,i}f).$$
In particular, $\delta_{r}(\delta_{s+1}^{n-s}(f))=0$ whenever $r\ge s+2$.
\end{prop}
For $r=1$, this becomes 
\[
\delta_1 (\Pb_{n,s}(f)) = \sum_{i=0}^s (-1)^{s-i} x_1^{q^i-1} \Pb_{n+1,s}(Q_{s,i}f). 
\]
\begin{proof} By definition of the delta operator, we have
	\begin{eqnarray*}
		\delta_{r}(\Pb_{n,s}(f)) &=&  \sum_{j=1}^{r} (-1)^{r-j} \frac{L_{r-1} (x_1,\ldots,\widehat{x_j},\ldots,x_{r})  x_j^{q^m} }{L_{r}} 
		\sum_{\substack{A \cup B = [n+1]\setminus \{j\}\\ |A|=s, |B|=n-s}} \frac{f(A)  \varphi^m(B)}{V(A,B)}.
	\end{eqnarray*} 
    Let $B' = B\sqcup \{j\}$. Then $B' \subseteq [n+1]$ of cardinality $(n-s+1)$, and we may rewrite the identity above as
	\begin{eqnarray*}
		\delta_{r}(\Pb_{n,s}(f)) &=&  \sum_{\substack{A' \cup B' = [n+1]\\ |B'|=n+1-s, |A'|=s}} \sum_{j\in B'\cap [r]} (-1)^{r-j} \frac{L_{r-1}(x_1,\ldots,\widehat{x_j},\ldots,x_{r})}{L_{r}}  \cdot 
		\frac{f(A') \varphi^m(B')}{V(A', B' \setminus \{j\} )}\\
		&=& 
		\sum_{\substack{A' \cup B' = [n+1]\\ |B'|=n+1-s, |A'|=s}} \sum_{j\in B'\cap [r]} (-1)^{r-j} \frac{L_{r-1}(x_1,\ldots,\widehat{x_j},\ldots,x_{r}) V(A',j)}{L_{r}}  \cdot 
		\frac{f(A') \varphi^m (B')}{V(A',B')}. 
	\end{eqnarray*}
	We now extend the right-hand side of the second identity by letting $j$ range over all of $[r]$. This is legitimate because, for each $j\in [r]\setminus B'$, we have $j\in A'$ and hence $V(A',j)=0$. Thus we obtain
    \begin{eqnarray*}
		\delta_{r}(\Pb_{n,s}(f)) 
        &=&
        \sum_{\substack{A' \cup B'= [n+1]\\ |B'|=n+1-s, |A'|=s}} \sum_{j=1}^r (-1)^{r-j} \frac{L(x_1,\ldots,\widehat{x_j},\ldots,x_{r}) V(A',j)}{L_{r}} \cdot 
		\frac{f(A') \varphi^m(B')}{V(A',B')}.
	\end{eqnarray*}
We now invoke the fundamental equation 
\[
V(A',j)= \sum_{i=0}^{s}(-1)^{s-i} x_j^{q^{i}}Q_{s,i}(A'),
\]
    together with the Laplace expansion along the last row of $[0,1,\ldots,r-2,i]$: 
    $$[0,1,\ldots,r-2,i]=\sum_{j=1}^r (-1)^{r-j}L_{r-1}(x_1,\ldots,\widehat{x_j},\ldots,x_{r}) x_j^{q^{i}}.$$
    
Substituting these identities into the expression above for $\delta_{r}(\Pb_{n,s}(f))$ and reordering the summation suitably, we obtain 
\begin{eqnarray*}
		\delta_{r}(\Pb_{n,s}(f))  
         &=&
        \sum_{\substack{A'\cup B'= [n+1]\\ |B'|=n+1-s, |A'|=s}} \sum_{j=1}^r (-1)^{r-j}  \sum_{i=0}^{s}(-1)^{s-i} \frac{L(x_1,\ldots,\widehat{x_j},\ldots,x_{r}) x_j^{q^{i}}Q_{s,i}(A')}{L_{r}} 
		\frac{f(A') \varphi^m(B')}{V(A', B')}\\   
		&=&\sum_{i=0}^s(-1)^{s-i} \frac{[0,1,\ldots,r-2,i]}{[0,1,\ldots,r-1]} \sum_{\substack{A'\cup B'= [n+1]\\ |B'|=n+1-s, |A'|=s}}  
		\frac{Q_{s,i}(A') f(A') \varphi^m (B')}{V(A', B')}\\
		&=&\sum_{i=0}^s(-1)^{s-i} \frac{[0,1,\ldots,r-2,i]}{[0,1,\ldots,r-1]} \Pb_{n+1,s}(Q_{s,i}f).  
	\end{eqnarray*}
  If $0 \leq i \leq r-2$, then the expression $[0, \ldots, r-2,i]$ vanishes. Thus the sum above clearly vanishes when $s \leq r-2$.  
\end{proof}

\begin{cor}[{\cite[Proposition 8.1]{HHN-TAMS}}]\label{cor: GL inv} 
If $0 \leq s \leq n$ and $f \in \D_s$, then $\delta^{n-s}_{s+1;m}(f)$ is a polynomial which is $\GL_n(\mathbb{F}_q)$-invariant in $\Qcal_m(n)$. 
\end{cor}

\begin{proof}
  Since $f$ is $(s,m)$-good, $\delta_{s+1;m}^{n-s} (f)$ is $(s+1,m)$-good by Corollary \ref{cor: sm good to s+1m good}. In particular, it is a polynomial in the $n$ variables $x_1,\ldots,x_n$. By the preceding proposition, $\delta_{n+1;m}$ annihilates this polynomial, so it is $(n,m)$-good, and the result follows from Corollary \ref{cor: good implies GL invariant}. 
\end{proof}

	More generally, for a given positive integer $n$, let $\alpha=(\alpha_1,\ldots,\alpha_\ell)$ be a composition of $n$ and let $\beta = (\beta_1, \ldots, \beta_{\ell})$ be a weak composition - that is, $\beta_i$ may be allowed to be zero. The results above lead to the following conclusion. 
\begin{cor}  \label{cor: Parabolic-invariant}
		Let $\alpha=(\alpha_1,\ldots,\alpha_\ell)$ be a composition of $n$ and $\beta=(\beta_1,\ldots,\beta_\ell)$ a weak composition such that $\beta_i\le \alpha_i$ for all $i$. Put $\bar\beta_i=\beta_1+\cdots+\beta_i$ and let $f_{i}$ be a Dickson polynomial in $\bar\beta_i$ variables. Then 
	\[
    \delta_{\bar\beta_1+1}^{\alpha_1-\beta_1}\bigg(f_1\delta_{\bar\beta_2+1}^{\alpha_2-\beta_2}\big(\cdots f_{\ell-1} \delta_{\bar\beta_\ell+1}^{\alpha_\ell-\beta_\ell}(f_\ell )\big)\bigg)
    \]
is a polynomial which is $\Pa_{\alpha}$-invariant in $\Qcal_m(n)$. 
\end{cor}

 \begin{proof} 
The fact that the expression under consideration is a polynomial follows from Corollary \ref{cor: polynomiality}. 

It is $(n,m)$-invariant by Proposition \ref{k-invariant}: starting from $f_\ell$ which is $(\bar \beta_\ell,m)$-invariant, the iterated application of delta operators yields a new polynomial which is $((\alpha_1-\beta_1)+\cdots+(\alpha_\ell-\beta_\ell)+\bar\beta_\ell,m)=(n,m)$-invariant, which is of course invariant under the Borel subgroup $B_n$. 

Finally, we claim that it is invariant under the action of the Young subgroup $\Sigma_{\alpha_1}\times \cdots \times  \Sigma_{\alpha_{\ell}}$. Indeed, since $f_{\ell} \in \D_{\bar{\beta}_{\ell}}$, we see that $\delta_{\bar{\beta}_{\ell}+1}^{\alpha_{\ell}-\beta_{\ell}}(f_{\ell})$ is symmetric in $\alpha_{\ell} - \beta_{\ell} + \bar{\beta_{\ell}} = \alpha_{\ell} + \bar{\beta}_{\ell-1}$ variables (Remark \ref{delta-symmetric}). The product $f_{\ell-1} \delta_{\bar\beta_\ell+1}^{\alpha_\ell-\beta_\ell}(f_\ell )$ will then be $(\bar{\beta}_{\ell-1}, m)$-good, and is $\Sigma_{\bar{\beta}_{\ell-1}} \times \Sigma_{\alpha_{\ell}}$-invariant. So when we apply 
$\delta_{\bar{\beta}_{\ell-1}+1}^{\alpha_{\ell-1}-\beta_{\ell-1}}$ to this product,  the last $\alpha_{\ell}$ variables are not affected (and remain $\Sigma_{\alpha_{\ell}}$-symmetric) because of \eqref{eq: delta affect first s variables}, and for the first $\bar{\beta}_{\ell}$ variables, we repeat the above argument.   
	\end{proof}

%%%%%%%%%%%%%%%%%%%%%%%%%
\subsection{Deeper properties}\label{subsec: deeper}
In this subsection, we establish several structural properties of the operator $\delta$ and its iterates. In particular, we analyze the interaction between $\delta$ and the truncation at level $q^m$. This analysis will be used in later sections to understand how the action of $\delta$ is reflected in the structure of $\mathcal{Q}_m(n)$. We begin with the following observation:

\begin{rmk} \label{rmk: delta-transfer}
		When $f(x_1,\ldots,x_s)$ is a symmetric rational function, the formula for $\delta_{s+1}^h (f)$ described in Proposition \ref{prop: iterate-delta} takes the form of a transfer
        \[
        \delta_{s+1}^h(f)=\Tr_{\Sigma_s\times \Sigma_h}^{\Sigma_{s+h} } \frac{f(x_1,\ldots,x_s)x^{q^m}_{s+1}\cdots x^{q^m}_{s+h}}{\bar x_{s+1}\cdots \bar x_{s+h} },
        \]
		where $\bar x_{j}=V(x_1,\ldots,x_s,x_j).$ 
        Recall that if $M$ is a $G$-module and $H$ a subgroup of $G$, then the transfer operator $\Tr_H^G:M^H\to M^G$ is given by $\Tr_H^G(x)=\sum_{g\in G/H}g(x)$. In the above formula for $\delta_{s+1}^h(f)$, the symmetric group $\Sigma_{s+h}$ permutes the variables $x_1,\ldots,x_{s+h}$, and we regard the direct product $\Sigma_s\times \Sigma_h$ as a subgroup of $\Sigma_{s+h}$ in the obvious way. For brevity, we henceforth write $\Tr_{s,h}^{s+h}$ for $\Tr_{\Sigma_s\times \Sigma_h}^{\Sigma_{s+h} }$.  
	\end{rmk}

	The transfer form of $\delta_{s+1}^{n-s}$ in Remark \ref{rmk: delta-transfer} implies the following technical property, which is crucial for the proof of Proposition \ref{transition}:
	
	\begin{lem}\label{vanishing}
		Let $n > s \geq 1$ be positive integers. If $f(x_1,\ldots,x_s)$ is $(s,m)$-good and $g(x_{1},\ldots,x_{n-s})$ is a symmetric polynomial of positive degree in $n-s$ variables, then
		\[
        \Tr_{s,n-s}^n\bigg(   \frac{f(x_1,\ldots,x_s)x_{s+1}^{q^m}\cdots x_n^{q^m} g(\bar x_{s+1},\ldots, \bar x_n)}{\bar x_{s+1}\cdots \bar x_n}   \bigg)  
        \]
		is a polynomial and vanishes modulo $I_m$. 
	\end{lem}
	\begin{proof} 
    Since the monomial symmetric functions form a vector-space basis for the ring of symmetric polynomials, it suffices to treat the case $g = m_{\lambda}$, where $\lambda = (\lambda_{1} \geq \ldots \geq \lambda_{k} > 0)$ is a partition with exactly $k$ components, for some $k \leq n-s$. 
     
    For such a partition $\lambda$, note that $m_{\lambda}(\bar x_{s+1},\ldots, \bar x_n)$ can be written as a transfer of $m_{\lambda}(\bar x_{n-k+1},\ldots, \bar x_{n})$:
    \[m_{\lambda}(\bar x_{s+1},\ldots, \bar x_n)= \Tr_{s,n-s-k,k}^{s,n-s}m_{\lambda}(\bar x_{n-k+1},\ldots, \bar x_{n}).\]
    We have
		\begin{eqnarray*}
			&&	\Tr_{s,n-s}^n\bigg(   \frac{f(x_1,\ldots,x_s)x_{s+1}^{q^m}\cdots x_n^{q^m} m_{\lambda}(\bar x_{s+1},\ldots, \bar x_n)}{\bar x_{s+1}\cdots \bar x_n}   \bigg) \\
			&= &
			\Tr_{s,n-s}^n\bigg(   \frac{f(x_1,\ldots,x_s)x_{s+1}^{q^m}\cdots x_n^{q^m} \Tr_{s,n-s-k,k}^{s,n-s}m_{\lambda}(\bar x_{n-k+1},\ldots, \bar x_{n})}{\bar x_{s+1}\cdots \bar x_n}   \bigg) \\
			&=&
			\Tr_{s,n-s-k,k}^n\bigg(   \frac{f(x_1,\ldots,x_s)x_{s+1}^{q^m}\cdots x_n^{q^m} m_{\lambda}(\bar x_{n-k+1},\ldots, \bar x_{n})}{\bar x_{s+1}\cdots \bar x_n}   \bigg)	\\
			&=&
			\Tr_{s,n-s-k,k}^n\bigg(   \frac{f(x_1,\ldots,x_s)x_{s+1}^{q^m}\cdots x_{n-k}^{q^m}  m_{(\lambda_{1}-1,\ldots,\lambda_{k}-1)}(\bar x_{n-k+1},\ldots, \bar x_{n})}{\bar x_{s+1}\cdots \bar x_{n-k}}  x_{n-k+1}^{q^m}\cdots x_n^{q^m} \bigg)	\\
			&=&	\Tr_{n-k,k}^n \bigg[ \Tr_{s,n-s-k}^{n-k}\bigg(   \frac{f(x_1,\ldots,x_s)x_{s+1}^{q^m}\cdots x_{n-k}^{q^m}  m_{(\lambda_{1}-1,\ldots,\lambda_{k}-1)}(\bar x_{n-k+1},\ldots, \bar x_{n})}{\bar x_{s+1}\cdots \bar x_{n-k}} \bigg)	 x_{n-k+1}^{q^m}\cdots x_n^{q^m} \bigg].
		\end{eqnarray*}		
        To show that this expression is a polynomial and vanishes modulo $I_m$, it suffices to show that the second transfer, namely
		 \[
         \Tr_{s,n-s-k}^{n-k}\bigg(   \frac{f(x_1,\ldots,x_s)x_{s+1}^{q^m}\cdots x_{n-k}^{q^m}  m_{(\lambda_{1}-1,\ldots,\lambda_{k}-1)}(\bar x_{n-k+1},\ldots, \bar x_{n})}{\bar x_{s+1}\cdots \bar x_{n-k}} \bigg),
         \]
         is itself a polynomial. But, by the transfer form of an iterated delta operator, this function is none other than 
         \[
         \delta_{s+1;m}^{n-s-k}(fm_{(\lambda_{1}-1,\ldots,\lambda_{k}-1)}(\bar x_{s+1},\ldots, \bar x_{s+k})),
         \]
         which must be a polynomial because $f$ is $(s,m)$-good and 
         $m_{(\lambda_{1}-1,\ldots,\lambda_{k}-1)}(\bar x_{s+1},\ldots, \bar x_{s+k})$ is $\GL_{s}(\mathbb{F}_q)$-invariant in the first $s$ variables (Corollary \ref{cor: polynomiality}). 
\end{proof}

We have seen that iterated application of the delta operator often yields new invariants. Our next result lets us remove redundancy when we apply a series of delta operators. 

For each $g\in \D_s$, the recursive relations $Q_{s,i}=Q_{s-1,i-1}^q+Q_{s-1,i}V_s^{q-1}$ allow a unique decomposition of $g$ into a finite sum:
\begin{equation}\label{eq: rewriting Ds to P(s-1,1)}
g=\sum_{i\ge 0} g_i\cdot V_s^{(q-1)i},
\end{equation}
where $g_i\in \D_{s-1}$. By work of Kuhn-Mitchell \cite{Kuhn1986} (see also Hewett \cite{Hewett96}), the ring of invariants of $\F_q[x_1,\ldots,x_s]$ under the parabolic subgroup $\Pa_{(s-1,1)} \le  \GL_s (\mathbb{F}_q)$ equals
\[
\F_q[x_1,\ldots,x_s]^{\Pa_{(s-1,1)}} = \F_q[Q_{s-1,0},\ldots, Q_{s-1,s-2},V_s^{q-1}],
\]
so equation \eqref{eq: rewriting Ds to P(s-1,1)} simply re-expresses the $\GL_s (\mathbb{F}_q)$-invariant polynomial $g$ in terms of the $\Pa_{(s-1,1)}$-invariants in $\F_q[x_1,\ldots,x_s]$.
 
The following result is essential for the proof of the main theorem. 	
	\begin{prop}\label{transition}
		Let $g\in \D_s$ and let $f$ be $(s-1,m)$-good. Then for any non-negative integer $k$, we have 
		$$\delta_{s+1;m}^k(g\delta_{s;m}(f))=(-1)^k\delta_{s;m}^{k+1}(g_kf) \mod I_m.$$
	\end{prop} 
	\begin{proof}
		From \ref{prop: sm good properties} and Corollary \ref{cor: sm good to s+1m good}, we see that both sides of the expression above are polynomials. By the transfer form of iterated delta \ref{rmk: delta-transfer}, we have 
		\begin{eqnarray*}
			\delta_{s+1;m}^k(g\delta_{s;m}(f))
			&=&\Tr_{s,k}^{s+k} \; \frac{g\Tr_{s-1,1}^{s}\bigg( \frac{f x_s^{q^m}}{V(x_1,\ldots,x_s)}    \bigg) x_{s+1}^{q^m}\cdots x_{s+k}^{q^m}}{V(x_1,\ldots,x_s,x_{s+1}) \cdots V(x_1,\ldots,x_s,x_{s+k}) }  \\
			&=&
			\Tr_{s,k}^{s+k} \; \Tr_{s-1,1,k}^{s,k} \; \frac{g  f x_s^{q^m}  x_{s+1}^{q^m}\cdots x_{s+k}^{q^m}}{V(x_1,\ldots,x_s)V(x_1,\ldots,x_s,x_{s+1}) \cdots V(x_1,\ldots,x_s,x_{s+k}) }  \\
			&=& \Tr^{s+k}_{s-1,1,k}\frac{g f  x_s^{q^m}\cdots x_{s+k}^{q^m} }{V(x_1,\ldots,x_s)V(x_1,\ldots,x_s,x_{s+1}) \cdots V(x_1,\ldots,x_s,x_{s+k})  }.
		\end{eqnarray*}
		Putting $\bar x_j=V(x_1,\ldots,x_{s-1},x_j)$, using the fundamental equation \eqref{eq:fund eq} we have 
		$$V(x_1,\ldots,x_{s-1},x_s,x_j)=V(\bar x_s,\bar x_j)= \bar x_j^{q} -\bar x_j\bar x_s^{q-1}.$$
		Since $g=\sum_i g_i\bar x_s^{(q-1)i}$, we obtain
		\begin{eqnarray*}
			\delta_{s+1;m}^k(g\delta_{s;m}(f))
			&=&\sum_i \Tr_{s-1,1,k}^{s+k}\bigg[
			\frac{g_i f x_s^{q^m}\cdots x_{s+k}^{q^m} }{\bar x_s\cdots \bar x_{s+k} } 
			\cdot  \frac{\bar x_s^{(q-1)i}}{(\bar x_{s+1}^{q-1}  -\bar x_s^{q-1}  )\cdots (\bar x_{s+k}^{q-1} - \bar x_s^{q-1} ) }
			\bigg]\\
			&=&		\sum_i	\Tr_{s-1,k+1}^{s+k}\bigg[
			\frac{ g_i f x_s^{q^m}\cdots x_{s+k}^{q^m} }{\bar x_s\cdots \bar x_{s+k} } 
			\Tr_{s-1,1,k}^{s-1,k+1} \frac{\bar x_s^{(q-1)i}}{(\bar x_{s+1}^{q-1}  -\bar x_s^{q-1}  )\cdots (\bar x_{s+k}^{q-1} - \bar x_s^{q-1} ) }
			\bigg].
		\end{eqnarray*}            
		Setting $X_i:=\bar x_{s+i-1}^{q-1}$, Vandermonde's determinant gives the identity $$\Tr_{1,k}^{k+1} \frac{X_1^{i}}{(X_2 -X_1 )\cdots (X_{k+1}-X_1)}=(-1)^k
		{\vmt{1 & \cdots & 1 \\ 
				X_1 & \cdots& X_{k+1} \\
				\cdots & \cdots & \cdots\\
				X_1^{k-1} & \cdots & X_{k+1}^{k-1} \\
				X_1^{i} & \cdots & X_{k+1}^i }
		} \bigg / { \vmt{1 & \cdots & 1 \\ 
				X_1 & \cdots& X_{k+1} \\
				\cdots & \cdots & \cdots\\
				X_1^{k-1} & \cdots & X_{k+1}^{k-1}\\
				X_1^{k} & \cdots & X_{k+1}^k } }.
		$$
		This bialternant equals zero if $i<k$, equals $1$ if $i=k$, and equals the $(i-k)$-th homogeneous complete symmetric function $h_{i-k}(X_1,\ldots,X_{k+1})$ in the variables $X_1,\ldots,X_{k+1}$ when $i>k$. 
		
		By Lemma \ref{vanishing}, we conclude that $\delta_{s+1;m}^k(g\delta_{s;m}(f))=(-1)^k\delta_{s;m}^{k+1}(g_kf) \mod I_m.$		\end{proof}
    
	\begin{notation} \label{Residue}
    For later use, we call the polynomial $g_k$ in the above proposition the \emph{$k$-th residue} of the $\GL_s$-invariant $g$ with respect to the parabolic subgroup $\Pa_{(s-1,1)}$, or simply the $k$-th residue of $g$, and we denote it by $\Res_k(g)$. Proposition \ref{transition} then reads
    \[
    \delta_{s+1;m}^k(g\delta_{s;m}(f))=(-1)^k\delta_{s;m}^{k+1}(f \Res_k (g)) \mod I_m.
    \]
\end{notation}

\begin{rmk} \label{magic-bis} The congruence in Proposition \ref{transition} remains valid when $g$ has more than $s$ variables and is $\GL_s$-invariant in the first $s$ variables. For example, suppose $g=g(x_1,\ldots,x_s,x_{s+1})$ is such a polynomial. We may write $g$ as a finite sum:
	$$g=\sum_{i\ge 0} g_i\cdot V_s^{(q-1)i},$$ 
	where each $g_i=g_i(x_1,\ldots,x_{s-1},x_{s+1})$ is $\GL_{s-1}$-invariant in the variables $x_1,\ldots,x_{s-1}$.  The congruence above then reads
		$$\delta_{s+1;m}^k(g\delta_{s;m}(f))=(-1)^k\delta_{s;m}^{k+1}(g_k(x_1,\ldots,x_{s-1},x_s)f) \mod I_m.$$
        To deduce this from the congruence in Proposition \ref{transition}, write each $g_i=g_i(x_1,\ldots,x_{s-1},x_{s+1})$ as 
        $$g_i=\sum_j g_{i,j} x_{s+1}^j,$$ 
        with $g_{i,j}\in \D_{s-1}$. Then 
        \begin{eqnarray*}
            \delta_{s+1;m}^k(g\delta_{s;m}(f)) &=& \delta_{s+1;m}^k\bigg(\sum_i \sum_j g_{i,j}x_{s+1}^jV_s^{(q-1)i}\delta_s(f)\bigg) \\
         &=&  \sum_i \sum_j x_{s+1+k}^j\delta_{s+1;m}^k\big(  g_{i,j}V_s^{(q-1)i}\delta_{s;m}(f)\big) \\
        &\equiv& (-1)^k \sum_j x_{s+1+k}^j\delta_s^{k+1}(g_{k,j}f)\\
        &\equiv& (-1)^k \sum_j \delta_{s;m}^{k+1}(g_{k,j}x_{s}^jf)\\
        &\equiv& (-1)^k\delta_{s;m}^{k+1}(g_k(x_1,\ldots,x_{s-1},x_s)f).
        \end{eqnarray*}
\end{rmk}

Note that the proof of Proposition \ref{transition} applies even for the case $k=0$. Indeed, in this case, taking $g=Q_{s,i}$ for example, we obtain 
     \begin{equation}\label{Q on delta}
          Q_{s,i}\delta_{s;m}(f) =\begin{cases}
            \delta_{s;m} (Q_{s-1,i-1}^qf)\mod I_m & \text{if $1\le i\le s-1$,}\\
            0 \mod I_m & \text{if $i=0$.}
        \end{cases}
     \end{equation}
        This is a special case of the following more general result:
	\begin{prop} \label{prop: Dickson acts on iterated delta} If $f$ is $(s,m)$-good, then $Q_{n,n-i}\delta_{s+1;m}^{n-s}(f)=\delta_{s+1;m}^{n-s}(Q^{q^{n-s}}_{s,s-i}f) \mod I_m.$ 
	\end{prop}

	\begin{proof}
		Recall the diagonal formula of Proposition \ref{Macdonald-diagonal}:
\[
Q_{n,n-i}-Q_{s,s-i}^{q^{n-s}}=\sum_{j=1}^iQ_{s,s-i+j}^{q^{n-s-j}} Q_{n-s,n-s-j}(\bar{x}_{s+1}, \ldots \bar{x}_n).
\]
Here, as in \ref{not: V and bar}, $\bar x_j$ denotes $V(x_1,\ldots,x_s,x_j)$ for $s+1\le j\le n$. 
Using the transfer form of the iterated delta operator $\delta_{s+1}^{n-s}$, the proposition follows once we show that 
        \[
\sum_{j=1}^i
\Tr_{s,n-s}^n \bigg( \frac{f(x_1,\ldots,x_s)Q_{s,s-i+j}^{q^{n-s-j}} x_{s+1}^{q^m}\cdots x_n^{q^m} Q_{n-s,n-s-j}(\bar{x}_{s+1}, \ldots \bar{x}_n)}{\bar x_{s+1}\cdots \bar x_n}\bigg) =0\mod I_m.        
        \]
       But this follows from Lemma \ref{vanishing}, since $Q_{n-s,n-s-j}(\bar{x}_{s+1}, \ldots \bar{x}_n)$ is symmetric of positive degree in $\bar x_{s+1},\ldots,\bar x_n$.
\end{proof}     

\begin{cor}\label{cor: Dickson action on iterated delta} If $f$ is $(s,m)$-good, then the Dickson invariants $Q_{n,n-s-1}, Q_{n,n-s-2}, \ldots, Q_{n,0}$ annihilate $\delta_{s+1;m}^{n-s} (f)$ in $\Qcal_m(n)$. 
\end{cor}
This confirms a part of our own conjecture \cite[Conjecture 1.11]{HHN-JA}, predicting that the subspace
$\mathcal{F}_{n,k}$ of $\Qcal_m(n)^{\GL_n}$, spanned by $\bigcup_{s=0}^k\delta_{s+1;m}^{n-s} (\Delta^m_s)$, is annihilated by the Dickson invariants $Q_{n,n-k-1}, Q_{n,n-k-2}, \ldots, Q_{n,0}$. 
 		 
%%%%%%%%%%%%%%%%%%%%%%%%%%%%%%%%%%%%%%%%%%%%%%%%%%%%%
	\section{Proof of Theorem \ref{thm: intro GL}} 
	\label{sec: proof-main}
In this section, we prove our modified conjecture for the full general linear group $\GL_n (\mathbb{F}_q)$. The first step is the following observation on the size of the conjectural basis $\mathcal{B}_m (\alpha)$, which we already used in \cite{HHN-JA} to verify the modified parabolic conjecture in ranks $n \leq 3$. We record it once and for all, since we shall appeal to it both here and in the next section: it is valid for every parabolic subgroup $\Pa_{\alpha}$, and it reduces the proof of the modified conjecture to a spanning statement.

\begin{prop}\label{prop: spanning suffices}
Let $m,n \geq 1$ and let $\alpha$ be a composition of $n$. If $\mathcal{B}_m(\alpha)$ generates the invariant space $\Qcal_m(n)^{\Pa_{\alpha}}$, then $\mathcal{B}_m(\alpha)$ is an $\mathbb{F}_q$-basis of $\Qcal_m(n)^{\Pa_{\alpha}}$, and the Hilbert series of $\Qcal_m(n)^{\Pa_{\alpha}}$ equals $C_{\alpha,m}(t)$. 
\end{prop}

\begin{proof}
By \cite[Proposition 3.1]{HHN-JA}, the total dimension of the graded $\mathbb{F}_q$-vector space $\Qcal_m(n)^{\Pa_{\alpha}}$ is at least $C_{\alpha,m}(1)$. On the other hand, by \cite[Lemma 3.2]{HHN-JA}, the Hilbert series of the subspace of $\Qcal_m(n)^{\Pa_{\alpha}}$ spanned by $\mathcal{B}_m(\alpha)$ does not exceed $C_{\alpha,m}(t)$, coefficientwise. If $\mathcal{B}_m(\alpha)$ generates $\Qcal_m(n)^{\Pa_{\alpha}}$, these two bounds force equality in each degree. Hence $\mathcal{B}_m(\alpha)$ is linearly independent, and its Hilbert series is exactly $C_{\alpha,m}(t)$.
\end{proof}

\subsection{Frobenius lifts}\label{subsec: frob lift}
We need some auxiliary results for the induction. If $\alpha = (\alpha_1, \ldots, \alpha_{k})$ is a composition of $n$ with $k \geq 2$ parts, we write $\alpha' = (\alpha_2, \ldots, \alpha_{k})$ for the induced composition of $n-\alpha_1$.   

	\begin{lem}\label{top-type} Suppose $m\ge 0$, $n\ge 1$, and $\alpha = (\alpha_1, \alpha_2,  \ldots, \alpha_{k})$ is a composition of $n$ such that $\alpha_1 = 1$. If $F=x_1^{q^m-1}f(x_2,\ldots,x_{n})$ is a $\Pa_{\alpha}$-invariant modulo $(x_1^{q^{m}},\ldots,x_{n}^{q^{m}})$, then $f(x_1,\ldots,x_{n-1})$ is $\Pa_{\alpha'}$-invariant modulo $(x_1^{q^{m}},\ldots,x_{n-1}^{q^{m}})$. Conversely, if $f$ is a $\Pa_{\alpha'}$-invariant modulo $(x_1^{q^{m}},\ldots,x_{n-1}^{q^{m}})$, then $F = \delta_{1;m} (f)$ is a $\Pa_{\alpha}$-invariant modulo $(x_1^{q^{m}},\ldots,x_{n}^{q^{m}})$.
	\end{lem}
\begin{proof}
    This follows by direct inspection.   
\end{proof}	
For the case in which the smallest $x_1$-exponent of a monomial in $F$ is strictly less than $q^m-1$, we have the following.  
\begin{lem}\label{lower-type} Suppose $m\ge 1$, $n\ge 1$, $\alpha = (\alpha_1, \alpha_2, \ldots, \alpha_k)$ is a composition of $n$ with $\alpha_1 =1$, and 
		\[
        F=x_1^{(q-1)i} f(x_2,\ldots,x_{n})+ \text{a polynomial divisible by $x_1^{(q-1)(i+1)}$},
        \]
         where $(q-1)i<q^m-1$, is a $\Pa_{\alpha}$-invariant modulo $(x_1^{q^{m}},\ldots,x_{n}^{q^{m}})$. Then $f(x_1,\ldots,x_{n-1})$ equals the $q$-th power of some polynomial $g(x_1,\ldots,x_{n-1})$ and $g(x_1,\ldots,x_{n-1})$ is a $\Pa_{\alpha'}$-invariant modulo $(x_1^{q^{m-1}},\ldots,x_{n-1}^{q^{m-1}})$.  
	\end{lem}
    \begin{proof}
	    The proof is identical to that of \cite[Lemma 5.2]{HHN-TAMS}. For the reader's convenience, we reproduce this proof here. We will use the same technique again in the proof of Lemma \ref{lem: rough spanning set for Q^det} in Section \ref{sec: coinvariant}.

        The second statement about $g$ follows easily once the first is established. 
For the first one, multiplying $F$ by the $\Bo_n$-invariant $x_1^{q^m-q-(q-1)i}$ gives a new $\Bo_n$-invariant modulo $I_m$:
$$F':=x_1^{q^m-q-(q-1)i}F=x_1^{q^m-q}f(x_2,\ldots,x_n)+x_1^{q^m-1}f'(x_1,\ldots,x_n).$$
Write $f(x_2,\ldots,x_n)$ as a linear combination of $x^J:=x_2^{j_2}\ldots x_n^{j_n}$. For each $2\le k\le n$, we show that $j_k$ is divisible by $q$ for all $J$.

Since $F'$ is $\Bo_n$-invariant modulo $I_m$, we have $$F'(x_1,\ldots,x_k+x_1,\ldots,x_n)-F'(x_1,\ldots,x_k,\ldots,x_n)=0\mod I_m.$$ 
The difference
$
x_1^{q^m-1}\big[f'(x_1, \ldots, x_k+x_1, \ldots, x_n) - f'(x_1, \ldots, x_k, \ldots, x_n)\big] 
$
is divisible by $x_1^{q^m}$, so it vanishes in the quotient ring $\Qcal_m(n)$.

On the other hand, the difference $x_1^{q^m-q}[f(x_2, \ldots, x_k+x_1, \ldots, x_n) - f(x_2, \ldots, x_k, \ldots, x_n)]$ is a linear combination of
\begin{eqnarray*}
    d(J)&:=&x_1^{q^m-q}\big[   x_2^{j_2 } \ldots (x_k+x_1)^{j_k} \ldots  x_n^{j_n}  -  x_2^{j_2 } \ldots x_k^{j_k} \ldots  x_n^{j_n} \big] \\
    &=&\sum_{s=1}^{j_k}
\binom{j_k}{s} x_1^{q^m-q+s}  x_2^{j_2} \ldots x_k^{j_k -s} \ldots  x_n^{j_n }. 
\end{eqnarray*}
It is clear that if $J\not=J'$ then $d(J)$ and $d(J')$ share no common nontrivial summand.
It follows that for each $J$, we must have $d(J)=0\mod I_m$. By inspecting the exponents of $x_1$, we see that $\binom{j_k}{s}=0$ for all $1\le s\le q-1$. This implies that $j_k$ is divisible by $q$.
	\end{proof}
Lemmas \ref{top-type} and \ref{lower-type} show that from an invariant $F$ of rank $n$, one can extract an invariant of rank $(n-1)$, namely $f$ in Lemma \ref{top-type} and $g$ in Lemma \ref{lower-type}. We would like to obtain a construction in the opposite direction for the inductive argument. In the situation of Lemma \ref{top-type}, the operator $\delta_{1;m}$ already provides such a construction.    

The key technical point is the corresponding construction in the situation of Lemma \ref{lower-type}:  given $g$ of rank $(n-1)$ and level $(m-1)$, we wish to construct an invariant of rank $n$ and of level $m$ which can play the role of $F$, or more precisely $x_1^{-i(q-1)} F$. Observe that 
in the situation of Lemma \ref{lower-type}, we have 
\[
x_1^{-i(q-1)} F = g (x_2, \ldots, x_n)^q\mod (x_1). 
\]
 This leads to the following definition. 
\begin{definition} \label{def: F-lift}
 A polynomial $f(x_1,\ldots,x_c)$ is a \emph{Frobenius lift} of a polynomial $g(x_1,\ldots,x_{c-1})$ if 
\[
f(x_1, x_2, \ldots, x_c) = g(x_{2},\ldots,x_c)^{q} \mod (x_1). 
\]
More generally, $f(x_1,\ldots,x_c)$ is an $s$-fold \emph{Frobenius lift} of $g(x_1,\ldots,x_{c-s})$ if 
\[
f(x_1, x_2, \ldots, x_c) = g(x_{s+1},\ldots,x_c)^{q^s} \mod (x_1,\ldots,x_s). 
\] 
\end{definition}
Note that a Frobenius lift of $g$ is determined only modulo $(x_1)$, thus it is not unique, and further there is no reason why it can be chosen to be invariant. However, in favourable circumstances, one can write down a Frobenius lift explicitly. For example, if $f$ is a genuine $\GL$-invariant polynomial, then $\Phi f$, as defined in \ref{subsec: macdonald} is a natural choice for a Frobenius lift of $f$. We now show that this is the case for all polynomials obtained from the Dickson invariants by iterated delta operators.

Let $m \geq 0$, let $i_1, \ldots, i_k$ be non-negative integers, and for $1 \leq j \leq k$, let $f_j$ be a Dickson invariant in rank $\geq j-1$. Corollary \ref{cor: polynomiality} guarantees that the expression 
\begin{equation}\label{eq: special form}
    f = \delta_{1;m}^{i_1} (f_1 \delta_{2;m}^{i_2} (f_2 \ldots (\delta_{k;m}^{i_k} f_k)) \ldots ),
\end{equation}
is a polynomial. The next result shows that it too has a natural Frobenius lift. 
\begin{lem} \label{lem: Fractal of delta} 
Let $f$ be a polynomial as above. Then the polynomial
\[
\delta_{2;m+1}^{i_1} ((\Phi f_1) \delta_{3;m+1}^{i_2} ((\Phi f_2) \ldots (\delta_{k+1;m+1}^{i_k} (\Phi f_k))) \ldots )
\]
is a Frobenius lift of $f$. 
 
\end{lem}
By abuse of notation, for an $f$ as in \eqref{eq: special form}, we will denote this Frobenius lift by $\Phi f$. We stress that this is only a notation for a lift, and not an operator on polynomials because $\Phi f$ depends on the expression \eqref{eq: special form} chosen for $f$, and not only on $f$ itself.  For example, if $f=Q_{1,0}^{[m]_q}=\delta_{1;m}(1)$, then $\Phi f$ is either $Q_{2,1}^{[m]_q}$ or $\delta_{2;m+1}(1)$, depending on the expression we choose for $f$. However, the lemma implies that $\Phi f$ is uniquely determined modulo the ideal $(x_1)$.

\begin{proof}[Proof of Lemma \ref{lem: Fractal of delta}]
The proof relies on the following two simple observations: First, the Frobenius lift is well-behaved on the Dickson invariants, in the sense that $\Phi \colon \D_s \to \D_{s+1}$ is even an algebra homomorphism. Second, if $f$ is a Frobenius lift of $g$ and 
$\delta_{a+1;b+1} (f)$ is a polynomial, then $\delta_{a+1;b+1}(f)$ is a Frobenius lift of $\delta_{a;b}(g)$. Indeed, to verify this statement, we just need to set $x_1=0$ in the formula for $\delta_{a+1;b+1}(f)$ and simplify.  

Given these facts, the proof is straightforward by induction on $k$.  
\end{proof}

We will see in the next sections that our bases for the $\Pa_{\alpha}$-invariant subspace of $\Qcal_m(n)$ are all of the form \eqref{eq: special form}, and thus have natural choices of Frobenius lift, which are also invariant under the appropriate parabolic subgroup.  

We now show how to assemble the preceding results. The next proposition shows how to construct a spanning set for the space of $\Pa_{(1, \alpha)}$-invariants of $\Qcal_m(n+1)$ from those for $\Qcal_m(n)^{\Pa_{\alpha}}$ and $\Qcal_{m-1}(n)^{\Pa_{\alpha}}$. 
	
	\begin{prop}\label{From alpha to (1, alpha)}
Fix $m\ge 1$. Suppose $\Bcal_m (\alpha)$ is a spanning set for $\Qcal_m(n)^{\Pa_{\alpha}}$, and $\Bcal_{m-1} (\alpha)$ is a spanning set for $\Qcal_{m-1}(n)^{\Pa_{\alpha}}$ such that each $f\in \Bcal_{m-1}(\alpha)$ 
		has a Frobenius lift, $\Phi f$, which is $\Pa_{(1,\alpha)}$-invariant modulo $I_m$. Then the following two families form a spanning set for $\Qcal_m(n+1)^{\Pa_{1,\alpha}}$: 
		\begin{enumerate}
			\item $\delta_{1;m}\Bcal_m(\alpha):=\{ \delta_{1;m} (f) \colon f \in \Bcal_m(\alpha)  \}$,
			\item $ \Delta^m_1 \Phi \Bcal_{m-1}(\alpha):= \{ x_1^{(q-1)i} \Phi f \colon (q-1)i < q^m-1, f \in \Bcal_{m-1}(\alpha)\}.$
		\end{enumerate}
		Moreover, if $\Bcal_m(\alpha)$ is a basis for $\Qcal_m(n)^{\Pa_\alpha}$ and $\Bcal_{m-1}(\alpha)$ is a basis for $\Qcal_{m-1}(n)^{\Pa_\alpha}$, then the two families above form a basis for $\Qcal_m(n+1)^{\Pa_{(1,\alpha)}}$.       
	\end{prop}

	\begin{proof} We first prove the spanning property of the two families.
		Let $F$ be a $\Pa_{(1, \alpha)}$-invariant element of $\Qcal_{m}(n+1)$, and write $F$ as  
		$$F =x_1^{(q-1)i}F'(x_2,\ldots,x_{n+1})+ 
		\text{a polynomial divisible by $x_1^{(q-1)(i+1)}$},$$
		where $i$ is uniquely determined by $F$, and $(q-1)i\le q^m-1$. 
		
		If $(q-1)i = q^m-1$, then by Lemma \ref{top-type}, $F=\delta_{1;m}(F')$ with $F'\in \Qcal_m(n)^{\Pa_{\alpha}}$, and thus $F$ belongs to the span of the first family. 
		
		If $(q-1)i < q^m-1$, then by Lemma \ref{lower-type}, $F' = f^q$ for some $f$ that is a linear combination of elements of $\Bcal_{m-1}(\alpha)$. By assumption, $\Phi f$ is a Frobenius lift of $f$, so we have 
		\begin{eqnarray*}
			\Phi f=f(x_2,\ldots,x_{n+1})^q + \text{a polynomial divisible by $x_1^{q-1}$.}
		\end{eqnarray*}
         Here we also use the fact that $\Phi f$ is invariant under the diagonal subgroup, so the exponents of the variables are always divisible by $q-1$.
		It follows that 
		\[
		F=  x_1^{(q-1)i} \Phi f  + \text{a polynomial divisible by $x_1^{(q-1)(i+1)}$.}
		\] 
       The second family generates the first summand. Repeating this process with the trailing term ``a polynomial divisible by $x_1^{(q-1)(i+1)}$'' yields the desired result.   
		
		When $\Bcal_m(\alpha)$ is linearly independent in $\Qcal_m(n)^{\Pa_\alpha}$ and $\Bcal_{m-1}(\alpha)$ is linearly independent in $\Qcal_{m-1}(n)^{\Pa_\alpha}$, by considering the parts of lowest $x_1$-degree of polynomials in (1) and (2), it suffices to prove that each $\Bcal_m(\alpha)$ and $\Phi \Bcal_{m-1}(\alpha)$ is linearly independent in $\Qcal_m(n+1)^{\Pa_{1,\alpha}}$. But this is evident from the assumptions imposed on these sets.
	\end{proof}

\begin{rmk} The reader of \cite{HHN-TAMS} may notice that in \cite[Conjecture 8.5]{HHN-TAMS}, 
    the modified parabolic conjecture was stated in an inductive way in terms of $\delta$, $\Phi$, and the core sets $\nabla^m_s$. Unravelling the definition of $\Phi$, we see that the basis in that conjecture is exactly the basis stated in Conjecture \ref{conj: modified parabolic}, up to an interchange of the core sets $\Delta^m_s$ and $\nabla^m_s$.
\end{rmk} 
 
\subsection{A large spanning set}\label{subsec: larger gen set}
We are now ready to prove the modified conjecture for the full general linear group $\GL_n (\mathbb{F}_q)$. The proof proceeds in two steps. 
In the first step, we construct a spanning set for $\mathcal{Q}_m(n)^{\GL_n}$ using the entire Dickson algebra. In the second step, we reduce this spanning set, replacing the Dickson algebra $\D_s$ by a much smaller subset $\Delta^m_s$, to obtain a basis. 

Let $\mathcal{B}'_m (n)$ denote the set 
\[
\mathcal{B}'_m (n) = \{ \delta_{s+1;m}^{n-s}(f) \colon f\in \D_s, 0\le s \le \min(m,n)  \}.
\] 
Note that $\mathcal{B}_m(n)$ is a proper subset of $\mathcal{B}_m'(n)$. Nevertheless, every element of this larger set is still $\GL_n$-invariant modulo $I_m$. 

%\subsection{A slightly larger spanning set}\label{subsec: larger gen set}
In the first step, we establish the following.  
	\begin{prop}\label{gen-set}
		 $\mathcal{B}'_m(n)$ is a spanning set for $\Qcal_{m}(n)^{\GL_n}.$
	\end{prop}	
\begin{proof}
We proceed by double induction on $n\ge 1$ and $m\ge 0$. The case where $m=0$ and $n\ge 1$ is trivial. For $n=1$ and $m\ge 1$, $\mathcal{B}'_m(1)$ is the union of $\D_1$ and $\delta_{1;m}(1)$, which is clearly a spanning set for $\Qcal_m(1)^{\GL_1}$.

   For each $m\ge 1$, assume that $\mathcal{B}'_m(n)$ generates $\Qcal_{m}(n)^{\GL_n}$ and $\mathcal{B}'_{m-1}(n)$ generates $\Qcal_{m-1}(n)^{\GL_n}$. We need to show that  $\mathcal{B}'_m(n+1)$ generates $\Qcal_{m}(n+1)^{\GL_{n+1}}.$ 
By Proposition \ref{From alpha to (1, alpha)}, the following two families form a spanning set for $\Qcal_{m}(n+1)^{\Pa_{1,n}}$:
		\begin{enumerate}
			\item $\{ \delta_{1;m}\delta_{s+1}^{n-s}(f) \colon f\in \D_s, 0\le s \le \min(m,n)  \}$,
			\item $ \{ x_1^{(q-1)i} \cdot \delta_{s+2;m}^{n-s}(\Phi f) \colon (q-1)i<q^m-1 , f\in   \D_s, 0\le s \le \min(m-1,n)  \}.$
		\end{enumerate}
Here for each $f\in \D_s$, $\delta_{s+2;m}^{n-s}(\Phi f)$ is a Frobenius lift of $\delta_{s+1;m-1}^{n-s}(f)$ in $\Bcal'_{m-1}(n)$ (Lemma \ref{lem: Fractal of delta}), which is also $\GL_{n+1}$-invariant modulo $I_{m}$ by Corollary \ref{cor: GL inv}.

For simplicity, below we will write $\delta_s$ for $\delta_{s;m}$.
To obtain a spanning set for the $\GL_{n+1}$-invariants of $\Qcal_{m}(n+1)$, we use the transfer from $\Pa_{1,n}$-invariants to $\GL_{n+1}$-invariants:
\[
\Tr_{\Pa_{1,n}}^{\GL_{n+1}}(F):=\sum_{g\in \GL_{n+1}/\Pa_{1,n}} g(F).
\]
Lemma \ref{transfer} below shows that the transfer carries the first family to 
    $$\{ \delta_{s+1}^{n-s+1}(Q_{s,0}f) \colon f\in \D_s, 0\le s \le \min(m,n)  \},$$
    while Lemma \ref{L-divisible} handles the second family, showing that the transfer carries it to 
    $$ \{  \delta_{s+2}^{n-s}(\Phi f) \colon  f\in   \D_s, 0\le s \le \min(m-1,n)  \}.$$
  These are clearly subsets of 
		$$ \mathcal{B}'_m(n+1)= \{ \delta_{s+1}^{n+1-s}(f) \colon f\in \D_{s}, 0\le s \le \min(m,n+1)  \}.$$
  We conclude that  $\mathcal{B}'_m(n+1)$ generates $\Qcal_{m}(n+1)^{\GL_{n+1}}.$
 \end{proof}

	\begin{lem} \label{transfer}
		For each $f\in \D_s$, we have 
		$$\Tr_{\Pa_{1,n}}^{\GL_{n+1}}\big(\delta_1 \delta_{s+1}^{n-s}(f)\big)=(-1)^s \delta_{s+1}^{n-s+1}(Q_{s,0}f) \mod I_m.$$
	\end{lem}

    \begin{proof} 
    By Proposition \ref{prop: delta acting on Pns} with $r=1$, 
    \[
    \delta_1 \delta_{s+1}^{n-s}(f) = \sum_{i=0}^s (-1)^{s-i} x_1^{q^i-1}  \delta_{s+1}^{n-s+1}(Q_{s,i}f). 
\]
By Corollary \ref{cor: GL inv}, each $\delta_{s+1}^{n-s+1}(Q_{s,i}f)$ is $\GL_{n+1}$-invariant modulo $I_m$. On the other hand, for all $0<i\le s$ we have $\Tr_{\Pa_{1,n}}^{\GL_{n+1}}(x_1^{q^i-1}) = 0$ since no genuine $\GL_{n+1}$-invariant exists in degree $q^i-1$. The lemma follows.
    \end{proof}

	\begin{lem} \label{L-divisible}
 Suppose $k=(q-1)i$ is a positive multiple of $q-1$. Then
		$\Tr_{\Pa_{1,n}}^{\GL_{n+1}}(x_1^k)$ is divisible by $L_{n+1}$. As a consequence, if $s<n$ then for any $g\in \D_{s+1}$,
		\[
		\Tr_{\Pa_{1,n}}^{\GL_{n+1}}(x_1^k\delta_{s+2}^{n-s}(g))=0\mod I_m.
		\]
	\end{lem}
	\begin{proof} 
		Although the first statement is essentially folklore, we present a proof for the reader's convenience. One easily writes down a set of representatives of the left cosets $\GL_{n+1}/\Pa_{1,n}$, which gives
		$$\Tr_{\Pa_{1,n}}^{\GL_{n+1}}(x_1^k)= x_1^k + \sum_{ a_1\in  \F_q } (a_1x_1+x_2)^k + \cdots +\sum_{a_1,\ldots,a_{n}\in \F_q } (a_1x_1+a_2x_2+\cdots+a_nx_n+x_{n+1})^k.$$
		This sum clearly vanishes when $x_{1}=0$, so $x_1$ divides it. Since the transfer is $\GL_{n+1}$-invariant, every linear combination of $x_1, \ldots, x_{n+1}$ divides it as well. Thus $L_{n+1}$ divides $\Tr_{\Pa_{1,n}}^{\GL_{n+1}}(x_1^k)$.

		Now, we know from \ref{cor: GL inv} that $\delta_{s+2;m}^{n-s}(g)$ is $\GL_{n+1}$-invariant modulo $I_m$, it follows that
		\[\Tr_{\Pa_{1,n}}^{\GL_{n+1}}(x_1^k\delta_{s+2;m}^{n-s}(g))= \Tr_{\Pa_{1,n}}^{\GL_{n+1}}(x_1^k) \cdot \delta_{s+2;m}^{n-s}(g) \mod I_m,
		\]
        which implies
      \[\Tr_{\Pa_{1,n}}^{\GL_{n+1}}(x_1^k\delta_{s+2;m}^{n-s}(g))= 0 \mod I_m, 
		\]  
        since $L_{s+2}$ divides $L_{n+1}$ when $s<n$ and $L_{s+2} \delta_{s+2;m}^{n-s}(g)$ is equivalent to $0$ modulo $I_m$. 
	\end{proof}

	\subsection{Minimizing the spanning set} \label{step 2}
	In the final step, we show that 
    \[
    \mathcal{B}_m(n) = \{ \delta_{s+1}^{n-s}(f) \colon f\in \Delta^m_s, 0\le s \le \min(m,n)  \}
    \]
    generates $\Qcal_m(n)^{\GL_n}$.  
    From Proposition \ref{prop: Grobner}, $\Delta^m_s$ is a basis for $\D_s/\R_{s,m}$, where the ideal $\R_{s,m}$ is generated by $R_{m,s,i} = \delta_s (Q_{s-1,i})$, $0 \leq i \leq s-1$. 
    
    Hence any Dickson polynomial  $f \in \D_s$ admits an expression
        \[
        f = f' +\sum_{i=0}^{s-1} h_i\delta_s(Q_{s-1,i}),
        \]
         with $f' \in \Delta^m_s$ and $h_i\in \D_s$. 
		Proposition \ref{transition} then yields  
\[
\delta_{s+1}^{n-s}(f)= \delta_{s+1}^{n-s}(f') +(-1)^{n-s}\sum_{i=0}^{s-1}  \delta_s^{n-s+1}(\Res_{n-s}(h_i)Q_{s-1,i}),
\]
        and so,
        \[
        \delta_{s+1}^{n-s}(\D_s) \subseteq \delta_{s+1}^{n-s}(\Delta^m_s)+\delta_s^{n-s+1}(\D_{s-1}).
        \]
       Repeating this process with $\delta_s^{n-s+1}(\D_{s-1})$, we replace the spanning set $\mathcal{B}_m'(n)$ by the much smaller set $\mathcal{B}_m(n)$, which completes the proof.

	\begin{rmk}\label{rmk: chromatic}
	 The proof above makes it clear that we may replace $\Delta^m_s$ by any basis for $\D_s/\R_{s,m}$.  
     %We discuss this in the final section of the paper.
 The $\GL_n (\mathbb{F}_q)$-invariants of $\Qcal_m(n)$ arise from the various core spaces $\Delta^m_s$, $0 \leq s \leq \min (m,n)$, through application of the operator $\Pb_{n,s} = \delta^{n-s}_{s+1}$. As \cite[Section 8]{HHN-JA} observes, this gives rise to an interesting filtration, which for various $n$ admits a chromatic picture as follows:
	\[ 
	\xymatrix{
		\Delta^m_0\ni f \ar[r]^-{\delta_{1}} &  \Pb_{1,0}(f) \ar[r]^-{\delta_{1}} & \Pb_{2,0}(f) \ar[r]^-{\delta_{1}} & \Pb_{3,0}(f) \ar[r]^-{\delta_{1}} &\cdots \\
		& 	\Delta^m_1\ni f \ar[r]^{\delta_{2}} & \Pb_{2,1}(f)\ar[r]^-{\delta_{2}} & \Pb_{3,1}(f) \ar[r]^-{\delta_{2}}& \cdots \\
		& &	\Delta^m_2\ni  f \ar[r]^-{\delta_{3}}& \Pb_{3,2}(f) \ar[r]^-{\delta_{3}} &\cdots \\
		& & & 	\Delta^m_3\ni f  \ar[r]^-{\delta_{4}} & \cdots \\
        &&&& \cdots 
	}
	\]
	By Theorem \ref{thm: intro GL}, the entries in the $n$th column form a basis for $\Qcal_m(n)^{\GL_n}$. The rows fall into a certain ``periodic'' pattern, and Corollary \ref{cor: Dickson action on iterated delta} shows that the Dickson invariants $Q_{n,n-i}$ annihilate the entries in the first $s$ rows whenever $i>s$. 
\end{rmk}

%%%%%%%%%%%%%%%%%%%%%%%%%%%%%%%
%%%%%%%%%%%%%%%%%%%%%%%%%%%%%%%
\section{Proof of Theorem \ref{thm: intro parabolic}}
\label{sec: parabolic}
In this section, we prove the modified parabolic conjecture for every positive integer $n$ and every composition $\alpha$ of $n$.

\subsection{Strategy}\label{subsec: strategy} 
Throughout, let $\alpha = (n_1, \ldots, n_k)$ be a composition of $n$, and $\alpha' = (n_2, \ldots, n_k)$ be the induced composition of $n-n_1$. We argue by induction on the length $k$. 
The case $k=1$ is Theorem \ref{thm: intro GL}, so we assume $k \geq 2$, and that Conjecture \ref{conj: modified parabolic} holds for the parabolic subgroup $\Pa_{\alpha'}$ and for every $m$.  

The inductive strategy is based on the following two elementary observations. 
\begin{enumerate}
    \item Note that $\Pa_{\alpha}$ contains the direct product $\GL_{n_1} \times \Pa_{\alpha'}$, and $\Qcal_m(n)$ splits in a similar 
way, so that 
\begin{equation}\label{eq: Bcal alpha inductive}
    \Qcal_m(n)^{\Pa_{\alpha}} \subseteq \Qcal_m(n)^{\GL_{n_1} \times \Pa_{\alpha'}} = \Qcal_m(n_1)^{\GL_{n_1}} \otimes \Qcal_m(n-n_1)^{\Pa_{\alpha'}}. 
\end{equation}
By Theorem \ref{thm: intro GL} for $n_1$, every $\Pa_{\alpha}$-invariant $F$ of $\Qcal_m(n)$ can be written in a unique way as a linear combination of
\begin{equation}\label{eq:n1 and others}
    \delta_{s+1}^{n_1-s}(f)\cdot g(x_{n_1+1},\ldots, x_{n_1+\cdots +n_k}),
\end{equation}
in which $\delta_{s+1}^{n_1-s}(f)$ ranges over the canonical basis $\Bcal_{m}(n_1)$ given by Theorem \ref{thm: intro GL}:
 \[
    \mathcal{B}_m(n_1) = \{ \delta_{s+1}^{n_1-s}(f) \colon f\in \Delta^m_s, 0\le s \le \min(m,n_1)\},
    \]
    and $g \in \Qcal_m(n-n_1)^{P_{\alpha'}}$.  
\item  We observe a similar structure concerning the conjectured basis $\Bcal_m (\alpha)$ in \ref{conj: modified parabolic}. Concretely, $\Bcal_m (\alpha)$ is built from the basis of the shorter composition 
\begin{equation}\label{eq: Bcal_m alpha from shorter}
\Bcal_m (\alpha) = \coprod_{0\le s\le \min(m,n_1)} \{ \delta_{s+1}^{n_1-s}(f\Phi^s g) \colon f \in \Delta^{m}_s, g\in \Bcal_{m-s}(\alpha')  \}, 
\end{equation}
where $\Phi^s g$ denotes the $s$-fold Frobenius lift as in Lemma \ref{lem: Fractal of delta}. Each of these elements is $\Pa_{\alpha}$-invariant by Corollary \ref{cor: Parabolic-invariant}. 
\end{enumerate}
Thus, the key idea is to show that the polynomial $g(x_{n_1+1}, \ldots, x_{n_1+ \ldots + n_k})$
in \eqref{eq:n1 and others} can be chosen to be an $s$-fold Frobenius lift. More precisely, let us fix once and for all a total order on the basis $\Bcal_m (n_1)$ of the first factor, which is degree-compatible. A non-zero $\Pa_{\alpha}$-invariant $F$ then has a well-defined minimal term, which corresponds to the smallest $\delta_{s+1}^{n_1-s}(f)$ of \eqref{eq:n1 and others} for which
$g(x_{n_1+1}, \ldots, x_{n_1+ \ldots + n_k})$ is non-zero. The following result, which can be seen as a generalization of both Lemmas \ref{top-type} and \ref{lower-type}, is the key point for the induction.

\begin{prop}\label{prop: LT parabolic} Let $F$ be a non-zero $P_{\alpha}$-invariant of $\Qcal_m(n)$ and let  $\delta_{s+1}^{n_1-s}(f)\cdot g(x_{n_1+1},\ldots, x_{n_1+\cdots +n_k})$ be its minimal term, with $f\in \Delta^m_s$. Then
\[
g(x_{n_1+1},\ldots,x_{n_1+\cdots+n_k})= h(x_{n_1+1},\ldots,x_{n_1+\cdots+n_k })^{q^{s}}
\]
for a polynomial $h(x_1,\ldots,x_{n_2+\cdots+n_k})$ which is $\Pa_{\alpha'}$-invariant in 
    $\Qcal_{m-s}(n-n_1)$.
\end{prop}

Proposition \ref{prop: LT parabolic} is proved by regarding $F$ as an invariant under the parabolic subgroup $\Pa_{n_1,1^{d}}$, $d = n-n_1$ corresponding to the hook-shape partition  $(n_1, 1, \ldots, 1)$ where $1$ occurs $d = n-n_1$ times. In this case, we can construct an explicit basis using previous techniques. 

\begin{prop} \label{basis for hook partition} For all $m, n \geq 1$ and $d \geq 0$, the set 
    \[ \Ycal_m(n,1^d):=
\{  \delta_{s+1}^{n-s}(f\cdot \Phi^s g ) \colon 0\le s\le \min(n,m), f\in \Delta^m_s, g\in \Ycal_{m-s}(1^d) \},
\]
is a basis for $\Qcal_m(n+d)^{\Pa_{n,1^d}}$. 
\end{prop}

Here $\Ycal_{m-s}(1^d)$ is the basis of the Borel invariants constructed in \cite{HHN-TAMS}. The basis for the Borel case will be recalled in \ref{subsec: Borel}. For $g\in \Ycal_{m-s}(1^d)$, $\Phi^sg$ is given by Lemma \ref{lem: Fractal of delta}.

Note that each element of this set is $\Pa_{n,1^d}$-invariant: it is $(n+d,m)$-invariant by Proposition \ref{k-invariant}, and symmetric in the first $n$ variables by the transfer form of $\delta_{s+1}^{n-s}$ (Remark \ref{delta-symmetric}).

We should note that the basis in Proposition \ref{basis for hook partition} is not exactly the basis predicted by the modified conjecture (the difference will be discussed in \S \ref{subsec: Borel} below), but this is good enough to control the form of the lowest part.

We are left to prove Proposition \ref{basis for hook partition}. In \S \ref{subsec: Borel}, we rework the case of the Borel subgroup which was already treated in \cite{HHN-TAMS}. We record some crucial facts about the minimal terms of basis elements for the Borel invariants which will be used in the subsequent subsections. In \S\ref{subsec: (n,1)}, we prove Proposition \ref{basis for hook partition} for the parabolic subgroup $\Pa_{n,1}$. This will be done following the same strategy as in the GL case. Finally, we prove Proposition \ref{basis for hook partition} for the subgroup $\Pa_{n,1^d}$ for arbitrary $n$ and $d$, using induction on $d$ with the help of the analysis of the minimal terms presented in the Borel case.

\subsection{The Borel subgroup $\Bo_n$}\label{subsec: Borel}
The Borel case $\alpha = 1^n$ of the parabolic conjecture was settled in \cite{HHN-TAMS}. We first observe that Proposition \ref{From alpha to (1, alpha)} yields a short proof of this case, which in addition established the refined form of the conjecture. We then compare the basis so obtained with the one constructed in \cite{HHN-TAMS}.

For $\alpha  = 1^n$, the set $\mathcal{B}_m (1^n)$ predicted by Conjecture \ref{conj: modified parabolic} consists of all polynomials 
\begin{equation}\label{eq: Borel basis B}
\delta_{\bar\beta_1+1;m}^{1-\beta_1}\Big(f_1\,\delta_{\bar\beta_2+1;m}^{1-\beta_2}\big(f_2 \cdots \delta_{\bar\beta_n+1;m}^{1-\beta_n}(f_n)\cdots\big)\Big),    
\end{equation}
where $\beta=(\beta_1,\ldots,\beta_n)\in\{0,1\}^n$ satisfies $|\beta|\le m$, and $f_i \in \Phi^{\bar\beta_{i-1}}\Delta^{m-\bar\beta_{i-1}}_{\beta_i}$ for $1\le i\le n$.  Since $\Delta^m_0=\{1\}$, $\Delta^m_1=\{Q_{1,0}^j \colon 0\le j<[m]_q\}$ for $m\ge 1$, and $\Phi^{s}Q_{1,0}=Q_{s+1,s}$, the factors are described explicitly as follows: $f_i=1$ if $\beta_i=0$, and $f_i=Q_{\bar\beta_{i-1}+1,\bar\beta_{i-1}}^{j_i}$ with $0\le j_i<[m-\bar\beta_{i-1}]_q$ if $\beta_i=1$.

We denote $\ell = |\beta|$ so that there are exactly $\ell$ entries of $\beta$ equal to $1$, $0 \leq \ell \leq \min (m,n)$. Suppose $\beta$ takes the form 
\[0^{\mu_1},1,0^{\mu_2},1,\ldots,0^{\mu_\ell},1,0^{\mu_{\ell+1}},\]
where $\mu_j$ denotes the length of the $j$-th block of zeros in $\beta$.
Then an element of the form \eqref{eq: Borel basis B} can be written as 
\begin{equation}\label{eq: Borel basis B - new presentation}
B_m(\mu; \nu) :=\delta_{1;m}^{\mu_1}\Big( Q_{1,0}^{\nu_1}\, \delta_{2;m}^{\mu_2} \big(  Q_{2,1}^{\nu_2}  \cdots  \delta_{\ell;m}^{\mu_\ell}\big(Q_{\ell,\ell-1}^{\nu_\ell}\, \delta_{\ell+1;m}^{\mu_{\ell+1}}(1)\big)  \cdots  \big) \Big),
\end{equation}    
 where $0 \leq \ell \leq \min (m,n)$, and $\mu=(\mu_1,\ldots,\mu_{\ell+1})$, $\nu=(\nu_1,\ldots,\nu_\ell)$ are tuples of non-negative integers satisfying $\mu_1 + \ldots + \mu_{\ell+1} = n-\ell$ and $\nu_1 < [m]_q, \ldots, \nu_\ell < [m-\ell+1]_q$. 

\begin{prop}\label{prop: Borel case}
For all $m\ge 0$ and $n\ge 1$, the set $\mathcal{B}_m(1^n)$ is an $\F_q$-basis for $\Qcal_m(n)^{\Bo_n}$. In particular, Conjecture \ref{conj: modified parabolic}, and hence Conjecture \ref{conj: LRS parabolic}, holds for the Borel subgroup.
\end{prop}
\begin{proof}
We argue by induction on $n$, for all $m$ simultaneously. If $m=0$, then $\Qcal_0(n)=\F_q$, and $\mathcal{B}_0(1^n)$ consists of the single element $\delta_{1;0}^n(1)=1$. If $n=1$ and $m\ge 1$, then $\Qcal_m(1)^{\Bo_1}$ has the basis $\{x_1^{(q-1)j}\colon 0\le j\le [m]_q\}$, which coincides with $\mathcal{B}_m(1)=\Delta^m_1\cup\{\delta_{1;m}(1)\}$, because $\delta_{1;m}(1)=x_1^{q^m-1}$ by \eqref{eq: delta1}.

Now let $n\ge 2$ and $m\ge 1$, and assume that $\mathcal{B}_{m}(1^{n-1})$ and $\mathcal{B}_{m-1}(1^{n-1})$ are bases for $\Qcal_{m}(n-1)^{\Bo_{n-1}}$ and $\Qcal_{m-1}(n-1)^{\Bo_{n-1}}$ respectively. We apply Proposition \ref{From alpha to (1, alpha)} to the composition $\alpha=1^{n-1}$, so that $(1,\alpha)=1^n$. The elements of $\mathcal{B}_{m-1}(1^{n-1})$ are polynomials of the form considered in Corollary \ref{cor: Parabolic-invariant}, each of them admits a Frobenius lift, namely the one given by Lemma \ref{lem: Fractal of delta}, which is $\Bo_n$-invariant modulo $I_m$. Hence the hypotheses of the proposition are satisfied, and
\[
\delta_{1;m}\,\mathcal{B}_m(1^{n-1})\ \cup\ \Delta^m_1\,\Phi\,\mathcal{B}_{m-1}(1^{n-1})
\]
is a basis for $\Qcal_m(n)^{\Bo_n}$.  

It remains to identify this set with $\mathcal{B}_m(1^n)$. If $g$ is the element \eqref{eq: Borel basis B} of $\mathcal{B}_m(1^{n-1})$ corresponding to $\beta'=(\beta_2,\ldots,\beta_n)$, then $\delta_{1;m}(g)$ is the element of $\mathcal{B}_m(1^n)$ attached to $\beta=(0,\beta')$ with $f_1=1$. If $g$ is the element of $\mathcal{B}_{m-1}(1^{n-1})$ attached to $\beta'$ and to factors $f'_2,\ldots,f'_n$, then, by Lemma \ref{lem: Fractal of delta}, $Q_{1,0}^{j}\,\Phi g$ with $0\le j<[m]_q$ is the element of $\mathcal{B}_m(1^n)$ attached to $\beta=(1,\beta')$, with $f_1=Q_{1,0}^{j}$ and $f_i=\Phi f'_i$ for $i\ge 2$. Indeed, both indices of every delta operator are raised by one, which matches the shifts $\bar\beta_i=\bar\beta'_i+1$ and $m-\bar\beta_{i-1}=(m-1)-\bar\beta'_{i-1}$ (with $\bar\beta'_i=\beta_2+\cdots+\beta_i$). Every element of $\mathcal{B}_m(1^n)$ arises in exactly one of these two ways, according to the value of $\beta_1$. This completes the induction.

Finally, by \cite[Lemma 3.2]{HHN-JA}, the Hilbert series of $\mathcal{B}_m(1^n)$ is $C_{1^n,m}(t)$, which yields Conjecture \ref{conj: LRS parabolic} for $\alpha=1^n$.
\end{proof}
We note that unlike the proof in the general linear case, this proof does not require the lower bound for the total dimension from \cite[Proposition 3.1]{HHN-JA}: linear independence is part of the conclusion of Proposition \ref{From alpha to (1, alpha)}, where it follows by comparing parts of lowest $x_1$-degree.

Now let us denote by $\Ycal_m(1^n)$ the basis\footnote{This was denoted by $\Bcal_m(n)$ in \cite{HHN-TAMS}.} of the invariant space $\Qcal_m(n)^{\Bo_n}$
 used in \cite{HHN-TAMS}. Recall that $\Ycal_m(1^n)$ consists of elements 
 \begin{equation}\label{eq: YIJ}
 Y_m(I; J) :=  \delta_{1;m}^{i_1}( Q_{1,0}^{j_1} \delta_{2;m}^{i_2} (  Q_{2,1}^{j_2}  (   \cdots    ( \delta_{k;m}^{i_k}(Q_{k,k-1}^{j_k})   )  \cdots  )  ) ),  
\end{equation}
where the sequences $I=(i_1,\ldots,i_k)$ and $J=(j_1,\ldots,j_k)$ of non-negative integers satisfy:
 \begin{equation}\label{eq: admissible IJ}
 \begin{cases}
	i_1+\cdots+i_k=n-k,\\ 
	j_t < [m-t+1]_q \quad \text{for $1 \leq t \leq k-1$,}\\
	j_k\le [m-k+1]_q.
\end{cases}
\end{equation}
Here $k$ runs from $0$ to $\min(n,m+1)$, and by convention, $Y_m(I;J)=1$ applies when $k=0$. 

\begin{rmk}\label{rem: Ycal basis from Prop 4.5}
The basis $\Ycal_m(1^n)$ can also be produced by Proposition \ref{From alpha to (1, alpha)}. The only change concerns the initial step of the induction. As a set, the basis $\{Q_{1,0}^j \colon 0\le j\le[m]_q\}$ of $\Qcal_m(1)^{\Bo_1}$ coincides with $\Delta^m_1\cup\{\delta_{1;m}(1)\}$, since $\delta_{1;m}(1)=Q_{1,0}^{[m]_q}$. As explained after Lemma \ref{lem: Fractal of delta}, however, a Frobenius lift depends on the expression chosen for a polynomial, and not only on the polynomial itself: the lift of $Q_{1,0}^{[m-1]_q}$ is $Q_{2,1}^{[m-1]_q}$, whereas that of $\delta_{1;m-1}(1)$ is $\delta_{2;m}(1)$. If the induction is run with the first expression, it produces $\Ycal_m(1^n)$.
\end{rmk}

\begin{rmk}\label{rem: 2 Borel bases}
 The two bases $\mathcal{B}_m (1^n)$ and $\Ycal_m(1^n)$ can be matched explicitly by comparing the definition of $Y_m (I; J)$ in \eqref{eq: YIJ} with the description given in \eqref{eq: Borel basis B - new presentation}. Indeed, if the last term $j_k$ of $J$ is strictly less than $[m-k+1]_q$, then $Y_m (I;J)$ equals the element $B_m(\mu;\nu)$ in \eqref{eq: Borel basis B - new presentation} associated to the tuples $\mu=(i_1,\ldots,i_k,0)$ and $\nu=(j_1,\ldots,j_k)$. When $j_k = [m-k+1]_q$, we simply replace the last term $Q_{k,k-1}^{[m-k+1]_q}$ of $Y_m (I;J)$ by $\delta_{k;m} (1)$ so that $Y_m (I;J)$ corresponds to $B_m(\mu;\nu)$ associated to the tuples $\mu = (i_1, \ldots, i_{k-1}, i_k+1)$ and $\nu=(j_1, \ldots, j_{k-1})$. 
\end{rmk}

Each basis has its own advantage. The basis $\mathcal{B}_m(1^n)$ has exactly the form predicted by Conjecture \ref{conj: modified parabolic}. The basis $\Ycal_m(1^n)$, on the other hand, is indexed by a single uniform range $0\le j_k\le[m-k+1]_q$ for the last exponent. In Proposition \ref{basis for hook partition}, a basis of $\Qcal_m(n+d)^{\Pa_{n,1^d}}$ is described in terms of $\Ycal_m(1^n)$, since it involves fewer cases. 

We order the monomials of $\F_q [x_1, \ldots, x_n]$ lexicographically. 
Recall also from \cite[Corollary 5.4]{HHN-TAMS} that, in the lexicographic order with $x_1<\cdots<x_n$, the minimal monomial of the basis element $Y_m (I; J)$ equals 
\begin{multline}\label{lowest term of Y}
    \big(x_1^{q^m-1} \cdots x_{i_1}^{q^m-1} x_{i_1+1}^{j_1(q-1)} \big) \cdot \\ \big(x_{i_1+2}^{q^m-q}\cdots x_{i_1+i_2+1}^{q^m-q} x_{i_1+i_2+2}^{j_2q(q-1)}\big) \cdots  \big(x_{i_1+\cdots +i_{k-1}+k}^{q^m-q^{k-1}} \cdots x_{i_1+\cdots +i_k+k-1}^{q^m-q^{k-1}} x_{i_1 + \cdots+ i_k +k}^{j_k q^{k-1}(q-1)}\big).
\end{multline}
\begin{rmk}\label{rmk: proof minimal monomial Borel}
    Using Lemma \ref{lem: Fractal of delta}, this can be checked by induction on $k$, by writing 
\[
Y_m(I;J)=\delta_{1;m}^{i_1}(Q_{1,0}^{j_1}\Phi Y_{m-1}(I';J'))
\] 
where $I'=(i_2,\ldots,i_k)$ and $J'=(j_2,\ldots,j_k)$. The term on the first line of \eqref{lowest term of Y} is $\delta_{1;m}^{i_1}(Q_{1,0}^{j_1})$ and the second line corresponds to the minimal monomial of $\Phi Y_{m-1}(I';J')$. 
\end{rmk}

\begin{definition}  \label{def: mn-admissible}
    A monomial $x_1^{e_1}\cdots x_n^{e_n}$ of the form \eqref{lowest term of Y} where the sequences $I=(i_1,\ldots,i_k)$ and $J=(j_1,\ldots,j_k)$ satisfy \eqref{eq: admissible IJ} is called \emph{$(m,n)$-admissible.}
\end{definition} 

The following will be crucial later.

\begin{lem} \label{lem: admissible properties} 
\begin{enumerate}
    \item The $(m,n)$-admissible monomials are pairwise distinct. 
\item Suppose $n\ge 2$, $x_1^{e_1}\cdots x_{n-1}^{e_{n-1}}$ is $(m-s,n-1)$-admissible and $x_1^{e_1 q^s}\cdots x_{n-1}^{e_{n-1} q^s} x_n^{e_n'}$ is $(m,n)$-admissible. Then $e_n'=e_nq^s$ for some $e_n$ and $x_1^{e_1}\cdots x_{n-1}^{e_{n-1}}x_n^{e_n}$ is $(m-s,n)$-admissible. 
\end{enumerate}
\end{lem} 

\begin{proof} The conditions imposed on $I$ and $J$ above ensure that the minimal terms of $Y_m(I;J)$ are pairwise distinct.

To prove the second, note that for $n\ge 2$, the last two exponents of an $(m,n)$-admissible monomial have one of the following forms:
\begin{enumerate}
	\item $\big( q^m-q^{a}, jq^{a}(q-1) \big)$ with $0\le j\le [m-a]_q$,
	\item $\big( \iota q^{a-1}(q-1), jq^{a}(q-1) \big)$ with $0\le \iota <[m-a+1]_q$ and $0\le j\le [m-a]_q.$
\end{enumerate}
The first form of the last two exponents arises when the last index $i_k$ of $I$ is positive, the second when $i_k=0$.

Suppose $x_1^{e_1}\cdots x_{n-1}^{e_{n-1}}$ is the minimal term of a basis element $Y_{m-s}(I;J)$ of $\Ycal_{m-s}(1^{n-1})$ for some pair of $k$-tuples $I=(i_1,\ldots,i_k)$, $J=(j_1,\ldots,j_k)$ satisfying the condition \eqref{eq: admissible IJ}. In particular, the exponent of $x_{n-1}$ in this term has the form $j_kq^{k-1}(q-1)$.
 
Since $x_1^{e_1 q^s}\cdots x_{n-1}^{e_{n-1} q^s} x_n^{e_n'}$ is $(m,n)$-admissible, its last two exponents must take the forms described above. 
We distinguish two cases.  
\begin{enumerate}
	\item If $j_k=[m-s-k+1]_q$, then the exponent of $x_{n-1}$ equals $$j_kq^{s+k-1}(q-1)=q^{s+k-1}(q^{m-s-k+1}-1)=q^m-q^{s+k-1}.$$ By the first form (1) of the last two exponents of an admissible monomial described above, the exponent $e_n'$ of $x_{n}$ must have the form $q^{s+k-1}(q-1)c$ for some $0\le c\le [m-s-k+1]_q$. Putting $e_n=q^{k-1}(q-1)c$, we check that $x_1^{e_1}\cdots x_{n-1}^{e_{n-1}}x_n^{e_n}$ is the minimal monomial of $Y_{m-s}(I';J')$ where $I'=(i_1,\ldots,i_{k-1},i_k+1)$ and $J'=(j_1,\ldots, j_{k-1},c)$. 
	\item 	If  $0\le j_k<[m-s-k+1]_q$, then we claim that the exponent $e_n'$ is divisible by $q^{s+k}$ by considering the following two subcases.  
	\begin{enumerate}
		\item If $j_kq^{s+k-1}(q-1)=q^{m}-q^a$ for some $a$, then necessarily $a\ge s+k-1$. If $a=s+k-1$, then $j_k=[m-s-k+1]_q$, which is excluded. If $a\ge s+k$, then, by the first form (1), $q^{s+k}$ divides $e_n'$.   
		
		\item If $j_kq^{s+k-1}(q-1)$ is not of the form $q^{m}-q^a$, then, by the second form (2), $q^{k+s}$ again divides $e_n'$.
	\end{enumerate}
	Thus in both subcases, the exponent $e_n'$ of $x_{n}$ is divisible by $q^{k+s}$, and since it is always divisible by $q-1$, it must have the form $q^{k+s}(q-1)c$ for some $0\le c\le [m-s-k]_q$. Putting $e_n=q^{k}(q-1)c$, we check that  $x_1^{e_1}\cdots x_{n-1}^{e_{n-1}}x_n^{e_n}$ is the minimal monomial of $Y_{m-s}(I';J')$ where $I'=(i_1,\ldots,i_k,0)$ and $J'=(j_1,\ldots, j_{k},c)$.
\end{enumerate}
\end{proof}

%%%%%%%%%%%%%%%%%%%%%%%%%%%%%%%%%%%%%%%%%%%%%%%%
\subsection{The parabolic subgroup $\Pa_{n,1}$}\label{subsec: (n,1)}
The next step is to prove Proposition \ref{basis for hook partition} for the case $d=1$ and $n$ arbitrary. We follow the same strategy as in the $\GL$ case. First we construct a slightly larger spanning set, then we reduce it to the desired one.  
\begin{lem}\label{lem: (n,1)}
 The following set 
\[
\Ycal'_m(n,1) := \{  \delta_{s+1;m}^{n-s}(f Q_{s+1,s}^a) \colon 0\le s\le \min(n,m), f\in \D_s, 0\le a \le [m-s]_q \},
\]
is a spanning set for the invariant space $\Qcal_m(n+1)^{\Pa_{n,1}}$. 
\end{lem}
\begin{proof} From Corollary \ref{cor: Parabolic-invariant}, applied for the case $\alpha = (n,1)$ and $\beta = (s,1)$, we see that each element of this set is $\Pa_{n,1}$-invariant modulo $I_m$. We prove the lemma by induction on $n\ge 0$. The base case $n=0$ is immediate. Suppose, then, that the lemma holds for the composition $(n,1)$. By Proposition \ref{From alpha to (1, alpha)}, the following is a spanning set for the $\Pa_{(1,n,1)}$-invariant subspace of $\Qcal_m(n+2)$:
    \begin{enumerate}
        \item[(1)] $\delta_{1;m}\Ycal_m'(n,1) = \{  \delta_{1;m}\delta_{s+1;m}^{n-s}(f Q_{s+1,s}^a)$ \}, where $0\le s\le \min(n,m), f\in \D_s, 0\le a \le [m-s]_q $.
        \item[(2)] $ \Delta^m_1\Phi \Ycal_{m-1}'(n,1) = \{ x_1^{(q-1)i} \delta_{s+2;m}^{n-s}( \Phi f \cdot Q_{s+2,s+1}^a)\}$, where $(q-1)i < q^m-1,  0\le s\le \min(n,m-1), f\in \D_s, 0\le a \le [m-1-s]_q$.
    \end{enumerate}

Taking the transfer from $\Pa_{(1,n,1)}$ to $\Pa_{(n+1,1)}$, and noting that Lemmas \ref{transfer} and \ref{L-divisible} again apply since the transfer only involves the first $(n+1)$ variables, we see that the transfer carries the first family to 
\[\{  \delta_{s+1;m}^{n-s+1}(Q_{s,0}f Q_{s+1,s}^a) \colon 0\le s\le \min(n,m), f\in \D_s, 0\le a \le [m-s]_q \}\]
and the second to 
\[\{   \delta_{s+2;m}^{n-s}( \Phi f \cdot Q_{s+2,s+1}^a) \colon  0\le s\le \min(n,m-1), f\in \D_s, 0\le a \le [m-1-s]_q \}.\]
Both are subsets of $\Ycal_m'(n+1,1)$, and the required result follows. 
\end{proof}

Next, we describe how to reduce the spanning set $\Ycal_m'(n,1)$ to 
\[
\Ycal_m(n,1)=\{  \delta_{s+1;m}^{n-s}(f\cdot Q_{s+1,s}^a) \colon 0\le s\le \min(n,m), f\in \Delta^m_s, 0\le a \le [m-s]_q \}, 
\]
that is, how to replace the condition $f\in \D_s$ by $f\in \Delta^m_s$.  Here and below, $\delta_s$ again stands for $\delta_{s;m}$.
We may use a strategy similar to the one in the $\GL$ case. The main point is that $Q_{s+1,s}$, and hence $Q_{s+1,s}^a$ for any $a \geq 0$, can be written as a polynomial in $V_{s}^{q-1}$, $Q_{s-1,s-2}$ and $Q_{s,s-1}(x_1,\ldots,x_{s-1},x_{s+1})$. Indeed, Macdonald's diagonal formulas (Proposition \ref{Macdonald-diagonal}) give
\begin{eqnarray*}
Q_{s+1,s}&=&Q_{s-1,s-2}^{q^2}+Q_{2,1}(\bar x_s, \bar x_{s+1})\\
	Q_{s,s-1}(x_1,\ldots,x_{s-1},x_{s+1})&= &Q_{s-1,s-2}^q+\bar x_{s+1}^{q-1},
\end{eqnarray*}
 where $\bar x=V(x_1,\ldots,x_{s-1},x)$.  The first equality shows that $Q_{s+1,s}$ is a polynomial in $Q_{s-1,s-2}$, $\bar x_s^{q-1}$, and $\bar x_{s+1}^{q-1}$. The second then expresses $\bar x_{s+1}^{q-1}$ in terms of $Q_{s,s-1}(x_1,\ldots,x_{s-1},x_{s+1})$ and $Q_{s-1,s-2}$. Now if $0\le a\le [m-s]_q$, then in the expression 
 \[ 
 Q_{s+1,s}^a=\sum_{i,j,k}c_{i,j,k} Q_{s-1,s-2}^i Q_{s,s-1}^j(x_1,\ldots,x_{s-1},x_{s+1}) V_s^{(q-1)k},\quad c_{i,j,k}\in \F_q, 
\]
 degree considerations force $0\le j < [m-s+1]_q$.

As in the proof for the GL case, it suffices to show that any $\Pa_{(n,1)}$-invariant polynomial of the form 
\[
\delta_{s+1}^{n-s} (g \delta_{s} (h) Q^a_{s+1,s}), \quad g\in \D_s, h=Q_{s-1,r} \in \D_{s-1}, a \leq [m-s]_q,
\]
lies in the span of the polynomials of the form
\[
\delta_s^{n-s+1} (u Q^j_{s,s-1}), \quad  u \in \D_{s-1}, j < [m-s+1]_q. 
\]
Indeed, the expression for $Q_{s+1,s}^a$ above shows that the product $gQ_{s+1,s}^a$ is a linear combination of $$g_iQ_{s,s-1}^j(x_1\ldots,x_{s-1},x_{s+1})V_s^{(q-1)k}$$ with $g_i\in \D_{s-1}$, $j< [m-s+1]_q$ and $k\ge 0$. In particular, the $V_s^{(q-1)(n-s)}$-homogeneous part of $gQ_{s+1,s}^a$, that is $\Res_{n-s}(gQ_{s+1,s}^a)$ following Notation \ref{Residue}, is a linear combination of $$g_iQ_{s,s-1}^j(x_1\ldots,x_{s-1},x_{s+1})$$ with $g_i\in \D_{s-1}$ and $j< [m-s+1]_q$. By Remark \ref{magic-bis}, $\delta_{s+1}^{n-s} (g \delta_{s} (h) Q^a_{s+1,s})$ is then congruent, modulo $I_m$, to a linear combination of the $\delta_s^{n-s+1} (hg_i Q^j_{s,s-1})$ with $g_i \in \D_{s-1}$ and $j < [m-s+1]_q$.  

This establishes the case $d=1$ of Proposition \ref{basis for hook partition}, for all $n$.

\subsection{The parabolic subgroup $\Pa_{n,1^d}$ for arbitrary $d$}\label{subsec: hook shape} 
In the final step, we prove Proposition \ref{basis for hook partition} for $d \geq 1$. We argue by induction on $d$, the base case $d=1$ having been verified already. Assume $d \geq 2$. The strategy of the proof in this case is to combine the known result for $\GL$ and an argument using lowest monomials in the Borel case.  
 
By the results of Section \ref{sec: proof-main}, the $\GL_n\times \GL_1^{\times d}$-invariant subspace of $\Qcal_m(n+d)$ has a basis $\mathcal{B}_m (n \times 1^{\times d})$ consisting of polynomials of the form 
\[
\delta_{s+1}^{n-s}(f)\cdot x_{n+1}^{e_1}\cdots x_{n+d}^{e_{d}},
\]
where $0\le s\le \min(n,m)$, $f\in \Delta^m_s$, and $0\le e_i=(q-1)e_i'\le q^m-1$. Clearly,
\[
\mathcal{B}_m (n \times 1^{\times d}) = \mathcal{B}_m(n) \times \mathcal{B}_m(1)^{\times d}.
\]
We define an order on this basis by fixing an arbitrary degree-increasing order on $\mathcal{B}_m(n)$ and then taking the lexicographic order on the Cartesian product of these $(d+1)$ ordered sets. Every $\Pa_{n,1^d}$-invariant polynomial in $\Qcal_m(n+d)$ then has a unique expression as a linear combination of elements of $\mathcal{B}_m (n \times 1^{\times d})$, and hence a unique minimal term in the order just described.

Recall that $\Ycal_{m}(n,1^d)$ is defined by
\[
\Ycal_{m}(n,1^d)=\{  \delta_{s+1}^{n-s}(f\cdot \Phi^s g ) \colon 0\le s\le \min(n,m), f\in \Delta^m_s, g\in \Ycal_{m-s}(1^d) \}.
\]
Elements of $\Ycal_{m}(n,1^d)$ are $\Pa_{n,1^d}$-invariant by Corollary \ref{cor: Parabolic-invariant}. Our goal is to show that the set $\Ycal_{m}(n,1^d)$
forms a basis for the $\mathbb{F}_q$-vector space of $\Pa_{n,1^d}$-invariants in $\Qcal_m(n+d)$. 
This is done by proving the following two lemmas: the first implies that $\Ycal_{m}(n,1^d)$ is linearly independent and the second ensures that $\Ycal_{m}(n,1^d)$ is a spanning set. 

\begin{lem}\label{lem: minimal elements unique}
The minimal terms of elements in $\Ycal_{m}(n,1^d)$ are distinct.  
\end{lem}

\begin{proof}
Suppose $f \in \Delta^m_s$ is a polynomial in the first $s$ variables and $g \in \Ycal_{m-s} (1^d)$ so that $\Phi^s g$ is a polynomial in $s+d$ variables.
By Lemma \ref{lem: Fractal of delta}, $\Phi^s g$ is an $s$-fold Frobenius lift of $g$, so we can write 
\[
\Phi^sg=g(x_{s+1},\ldots,x_{s+d})^{q^s} +\sum_{i} g_i'(x_1,\ldots,x_s) \cdot g_i''(x_{s+1},\ldots,x_{s+d}) 
\]
for some polynomials $g_i',g_i''$ with $\deg(g_i')>0$. By equation \eqref{eq: delta affect first s variables},  
\begin{eqnarray*}
   \delta_{s+1}^{n-s}(f\cdot \Phi^s g ) &=& \delta_{s+1}^{n-s}(f) \cdot g(x_{n+1},\ldots,x_{n+d})^{q^s} + \sum_{i} \delta_{s+1}^{n-s}(fg'_i) \cdot g_i''(x_{n+1},\ldots,x_{n+d}).
\end{eqnarray*} 
Now suppose $x_{1}^{a_1}\cdots x_{d}^{a_{d}}$ is the minimal monomial of $g \in \Ycal_{m-s} (1^d)$. In the above equation, the order is degree-increasing in the first factor, and $\deg g_i' > 0$ forces every other term to have a strictly larger first factor. Hence $\delta_{s+1}^{n-s}(f)\cdot x_{n+1}^{q^s a_1}\cdots x_{n+d}^{q^s a_{d}}$ is the minimal term of $\delta_{s+1}^{n-s}(f\cdot \Phi^s g )$. 
Since the minimal terms in $\Ycal_{m-s} (1^d)$ are distinct, the same holds for the elements of $\Ycal_m (n, 1^d)$.  
\end{proof}

\begin{lem}\label{lem: same minimals}
Given any $\Pa_{n,1^d}$-invariant polynomial $F$ in $\Qcal_m(n+d)$, there exists an $F' \in \Ycal_{m}(n,1^d)$ with the same minimal term. 
\end{lem}
\begin{proof} 
Regarding $F$ as an invariant under the group $\Pa_{n,1^{d-1}}\times \GL_1$, and assuming by induction that the case $\Pa_{n,1^{d-1}}$ has been established, we may write $F$ as a linear combination of expressions of the form
\[
\delta_{s+1}^{n-s}(f\cdot \Phi^s g )\cdot x_{n+d}^{b},
\]
where $0\le s\le \min(n,m), f\in \Delta_s^m, g \in \Ycal_{m-s}(1^{d-1}) $ and $0\le b=(q-1)b' \le q^m-1$. 
By an argument similar to that in Lemma \ref{lem: minimal elements unique}, the minimal term of $F$ must take the form \[
\delta_{s+1}^{n-s}(f)\cdot x_{n+1}^{q^s a_1}\cdots x_{n+d-1}^{q^s a_{d-1}}\cdot x_{n+d}^{b},
\] 
where the monomial $x_{n+1}^{q^s a_1}\cdots x_{n+d-1}^{q^s a_{d-1}}$ is the $q^s$-power of the $n$-shift of variables of the minimal term of some basis element $Y_{m-s}(I;J)$ of $\Ycal_{m-s}(1^{d-1})$. 
On the other hand, we may also regard $F$ as an invariant under the group $\GL_n\times \Bo_d$. The monomial $x_{1}^{q^s a_1}\cdots x_{d-1}^{q^s a_{d-1}}\cdot x_{d}^{b}$ 
must therefore arise from the minimal monomial of a basis element of $\Ycal_m(1^d)$, that is, the monomial is $(m,d)$-admissible. By Lemma \ref{lem: admissible properties}, $x_{1}^{q^s a_1}\cdots x_{d-1}^{q^s a_{d-1}}\cdot x_{d}^{b}$ is the $q^s$-power of an $(m-s,d)$-admissible monomial. Suppose this $(m-s,d)$-admissible monomial is the minimal term of a basis element $Y_{m-s}(I';J')$ of $\Ycal_{m-s}(1^d)$. We take $F'$ to be $\delta_{s+1}^{n-s}(f\cdot \Phi^s Y_{m-s}(I';J') )$.
\end{proof}

Given Lemmas \ref{lem: minimal elements unique} and \ref{lem: same minimals}, we can now proceed by a descending induction argument. 

\subsection{Proof of Theorem \ref{thm: intro parabolic} }\label{subsec: proof modified parabolic}
Now given this Proposition \ref{basis for hook partition}, we proceed to prove Proposition \ref{prop: LT parabolic} and finish the proof of Theorem \ref{thm: intro parabolic}.

Suppose $F$ is a non-zero $P_{\alpha}$ invariant of $\Qcal_m(n)$. 
%and let 
% \[
% \delta_{s+1}^{n_1-s}(f)\cdot g(x_{n_1+1},\ldots, x_{n_1+\cdots +n_k}),
% \]
% be its minimal term for some $f\in \Delta^m_s$. 
Regard $F$ as an invariant under the parabolic subgroup $P_{n_1, 1^d}$ where $d = n-n_1$. It follows that one can write $F$ as a linear combination of 
elements in $\Ycal_m(n_1,1^d)$, which are of the form 
\[  
\delta_{s+1}^{n-s}(f\cdot \Phi^s g ),
\]
where $0\le s\le \min(n,m), f\in \Delta^m_s, g\in \Ycal_{m-s}(1^d)$. Fix a total order on the basis $\mathcal{B}_m(n_1)$, then the minimal term of each of this basis element has the form 
\[  
\delta_{s+1}^{n-s}(f) \cdot g (x_{n_1+1}, \ldots, x_n)^{q^s}.
\]
It follows that the mimimal term of $F$ must be of the form 
\[
\delta_{s+1}^{n_1-s}(f)\cdot h(x_{n_1+1},\ldots, x_{n})^{q^s},
\]
for some $f \in \Delta^m_s$ and $h \in \Ycal_{m-s}(1^d)$. On the other hand, since $F$ is $P_{\alpha}$-invariant, we must have
$h^{q^s}$ is a $P_{\alpha'}$-invariant, and thus $h$ itself must be $P_{\alpha'}$-invariant modulo $I_{m-s}$. The proof of Proposition \ref{prop: LT parabolic} is finished. 

 Now we finish the proof of Theorem \ref{thm: intro parabolic} as follows. Let $F$ be a nonzero $\Pa_\alpha$-invariant
with minimal term $\delta_{s+1}^{n_1-s}(f)\cdot h^{q^s}$. By the inductive
hypothesis we may write $h=\sum_i c_i h_i$ with $c_i\in\F_q$ and
$h_i\in\Bcal_{m-s}(\alpha')$, and we set
\[
F'=\sum_i c_i\,\delta_{s+1}^{n_1-s}\bigl(f\,\Phi^{s} h_i\bigr),
\]
which lies in the span of $\Bcal_m(\alpha)$ by \eqref{eq: Bcal alpha inductive}.
Since $\Phi^s h_i$ is an $s$-fold Frobenius lift of $h_i$, the computation of
Lemma \ref{lem: minimal elements unique} gives
\[
\delta_{s+1}^{n_1-s}(f\,\Phi^{s}h_i)=\delta_{s+1}^{n_1-s}(f)\cdot
h_i(x_{n_1+1},\ldots,x_n)^{q^{s}}+(\text{terms with strictly larger first
factor}),
\]
so $F$ and $F'$ have the same minimal term. The minimal element of
$F-F'$ is therefore strictly larger than that of $F$, and since $\Bcal_m(n_1)$ is
finite the process terminates. Hence $\Bcal_m(\alpha)$ spans
$\Qcal_m(n)^{\Pa_{\alpha}}$, and by the dimension count recalled at the beginning
of \S\ref{sec: proof-main} (\cite[Proposition 3.1]{HHN-JA} and
\cite[Lemma 3.2]{HHN-JA}) it is a basis. This proves Theorem
\ref{thm: intro parabolic}.

%%%%%%%%%%%%%
%%%%%%%%%%%%%%%%%%%%%%%%%%%%%%%%%%%%%%%%%%%%%%%%%%%%%%%%%%%%%%%%%%%%%%%%
\section{Invariants of the coinvariant algebra of $\GL_n(\F_q)$}\label{sec: coinvariant}
%%%%%%%%%%%%%%%%%%%%%%%%%%%%%%%%%%%%%%%%%%%%%%%%%%%%%%%%%%%%%%%%%%%%%%%%
In this last section, we apply the results obtained above to a question of a different nature. To any pseudo-reflection group one associates an ascending chain of ideals of the polynomial algebra, introduced by Kac and Peterson, whose first term is the Hilbert ideal. This chain measures how far the coinvariant algebra is from having no invariant in positive degree. There is a further ideal, the ideal of generalized invariants, which lies between the first term of the chain and its union, and whose origin is topological. For the general linear group, these three ideals are conjectured to be the same. We prove this for the ideal of generalized invariants over every finite field, and for the ideal of stable invariants when $q>2$. For the remaining case $q=2$, we reduce the question to a computation inside $\Qcal_n(n)^{\GL_n}$, which can be carried out in the basis constructed in \S\ref{sec: proof-main}.

Throughout this section, $G=\GL_n(\F_q)$ acts on $S=\F_q[x_1,\ldots,x_n]$ as before, and $\D=\D_n=S^G$ denotes the Dickson algebra. Recall that in general, if $A$ is a graded connected algebra over a field and $G$ a group of algebra automorphisms of $A$, then the coinvariant algebra of $A$ by $G$ is defined to be the quotient algebra $A/(A^G_{+})$, where $(A^G_{+})$ denotes the ideal of $A$ generated by the $G$-invariant elements of positive degree. In the literature, $(A^G_{+})$ is also known as the Hilbert ideal of $G$ in $A$.

The coinvariant algebra of a Weyl group acting on a polynomial ring has been studied extensively, and has deep connections with algebra, combinatorics and geometry. In characteristic zero, and in many cases of interest such as those of complex reflection groups, the coinvariant algebra is isomorphic to the regular representation, now with an additional grading. Much work has been devoted to the use of this supplementary combinatorial information and of its links with algebra and geometry. In positive characteristic, on the other hand, very little is known when the characteristic of the field divides the order of $G$. Nevertheless, a theorem of Mitchell \cite{Mit85} says that the coinvariant algebra of a pseudo-reflection group is Brauer equivalent to the regular representation.

\subsection{Stable and generalized invariants}\label{subsec: stable and generalized}
The Hilbert ideal $(S^G_+)$ is merely the first term in a remarkable ascending chain of ideals introduced by Kac and Peterson \cite{kac1985torsion, kacpeterson1985}, see also Kitchloo \cite{kitchloo2013topology} for a detailed exposition, and studied later by Neumann, Neusel and Smith \cite{neumann-neusel-smith1996, neuman-neusel-smith-contempmath-1996}. Following \cite[Remark 3.1]{kacpeterson1985} (see also \cite{neumann-neusel-smith1996}), set $J_0 = (0)$ and write $J_1 = J_1 (G)$ for the Hilbert ideal $(S^G_+)$. For $k \geq 1$, define the ideal $J_k$ inductively by:
\begin{equation}\label{eq: J_k}
J_k (G) =\bigg( \{f \in S \colon g (f) - f \in J_{k-1} \; \text{for all $g \in G$} \}\bigg).
\end{equation}
Here and below, if $X$ is a subset of $S$, then $(X)$ denotes the ideal of $S$ generated by $X$.
The ideals $J_k$, $0 \leq k$, form an ascending chain of ideals
\begin{equation}\label{eq: J chain}
(0) = J_0 \subseteq J_1 \subseteq J_2 \subseteq \ldots  \subseteq S,
\end{equation}
each of which is stable under the $G$-action, and $S/J_{k}$ is precisely the coinvariant algebra of $S/J_{k-1}$. Let $J_{\infty}$ denote the union of all $J_k$, $k \geq 1$. The ideal $J_{\infty}$ is called the \emph{ideal of stable invariants} of $G$. The ideal $J_{\infty}$ enjoys the following universal property: the action of $G$ on the quotient algebra $S/J_{\infty}$ is fixed-point free in positive degrees or, equivalently, its $G$-invariants are concentrated in degree $0$ alone. Moreover, $J_{\infty}$ is universal among those ideals whose associated quotient algebra is fixed-point free in positive degree under the induced $G$-action.

In the non-modular case, it is easy to see that this chain of ideals is constant, that is, $J_{\infty} = J_1$. In the modular case, however, the chain can be much more complicated, see \cite[Example 1.10]{neumann-neusel-smith1996}. The original motivation for this construction was to obtain an approximation to another ideal $\mathcal I$, the \emph{ideal of generalized invariants}, which was also introduced in the work of Kac \cite{kac1985torsion} and of Kac and Peterson \cite{kacpeterson1985}.

We now recall the definition of $\mathcal I$ and its relation with the chain of ideals above.
Suppose that $\mathcal{G}$ is a compact connected Lie group, that $\mathcal T \subset \mathcal G$ is a maximal torus, and that $\mathcal W$ is the Weyl group of $\mathcal G$ with respect to $\mathcal T$. There is then a fibration
\[
\mathcal G/\mathcal T \xrightarrow[]{\psi} B \mathcal T \xrightarrow[]{} B\mathcal G,
\]
which yields a map in mod-$p$ cohomology
\[
\psi^* \colon H^*(B\mathcal{T}; \mathbb{F}_p) \to H^*(\mathcal G/\mathcal T; \mathbb{F}_p).
\]
Kac \cite{kac1985torsion} identified the kernel of $\psi^*$ with a certain ideal $\mathcal I$, which he termed the \emph{ideal of generalized invariants} and which admits the following algebraic description. Let $\{\alpha_1,\alpha_2,\ldots,\alpha_n\}$ be a set of simple roots of the weight lattice of $\mathcal G$, and let $r_i\in \mathcal W$ be the reflection associated with $\alpha_i$. Identify $H^*(B\mathcal{T}; \mathbb{F}_p)$ with the polynomial algebra $S=\F_p[x_1,\ldots,x_n]$, and the Weyl group $\mathcal W$ with a subgroup of $\GL_n(\F_p)$. For each $1 \leq i \leq n$, let $\partial_i$ denote the divided difference operator on $S$ given by
\begin{equation}\label{eq: partial}
\partial_{i}(f)=\frac{f- r_i(f)}{\alpha_i}.
\end{equation}
These divided difference operators, which go back to Chevalley \cite{Chevalley1955}, are ubiquitous in combinatorics and representation theory. Kac \cite{kac1985torsion} showed that the kernel of $\psi^*$ coincides with the ideal $\mathcal I$ defined by
\begin{equation}\label{eq: gen ideal}
\mathcal I=\{ f\in S^+ \colon \partial_{i_1}\cdots \partial_{i_k}(f)\in S^+ \quad  \text{for any $k$-tuple $1 \leq i_1,\ldots,i_k \leq n$}\}.
\end{equation}
where $S^+$ denotes the augmentation ideal of the graded algebra $S$. The chain of ideals \eqref{eq: J chain} and the ideal of generalized invariants $\mathcal I$ may be constructed in the same fashion for an arbitrary pseudo-reflection group $G$ and any set $\mathscr S$ of pseudo-reflections in $G$. Write $G_{\mathscr S}$ for the pseudo-reflection group generated by $\mathscr S$. The ideal of generalized invariants $\mathcal I(\mathscr S)$ is related to the ideal of stable invariants of $G_{\mathscr S}$ through the following inclusions \cite{neumann-neusel-smith1996}:
\begin{equation}\label{eq: J and I}
J_1 ( G_{\mathscr S}) \subseteq \mathcal I(\mathscr S)  \subseteq J_{\infty} (G_{\mathscr S}).
\end{equation}
These three ideals coincide in many cases of interest, usually under a non-modularity hypothesis. In the modular case, however, very little is known.

The problem of computing these ideals for the pseudo-reflection group $\GL_n (\mathbb{F}_q)$ has been considered by several authors, see for example, Neumann, Neusel and Smith \cite{neumann-neusel-smith1996}, Kapitel 4 of Kuhnigk's thesis \cite{Kuhnigk-thesis}, and Aguad\'e \cite{aguade2016}. In the introduction to \cite{aguade2016}, Aguad\'e observed that for $\GL_n (\mathbb{F}_q)$ all three ideals above were conjectured to coincide, which would reveal a certain rigidity property of the Dickson algebra.

The remaining subsections are organized as follows. In \S\ref{subsec: det invariants}, we determine the determinant-relative invariants of $\Qcal_m(n)$, and we deduce that for $q>2$ the coinvariant algebra of $\GL_n(\F_q)$ has no invariant in positive degree. This gives the equality $J_1 = J_\infty$ for all fields other than $\F_2$. In \S\ref{subsec: gen inv ideal}, we prove by a different and more elementary argument that $\mathcal I(\mathscr S)$ always coincides with the Hilbert ideal, over every finite field and for every choice of $\mathscr S$. The only case which then remains open is a description of $J_\infty(\GL_n(\F_2))$. In \S\ref{subsec: stable inv F2}, we reduce this case to the determination of the $\D$-annihilated elements of $\Qcal_n(n)^G$, we carry out the computation for $n\le 4$, and we propose a conjecture.

\subsection{Determinant-relative invariants and the case $q>2$}\label{subsec: det invariants}
We begin by describing the strategy, which replaces a question about the coinvariant algebra by a question about the truncated algebra. Unravelling the definition \eqref{eq: J_k}, we see that $J_1 = J_{\infty}$ if and only if the $G$-invariant subspace of $S/(\D^{+}) = S/J_1$ is trivial in positive degree. Recall, on the other hand, from Section \ref{sec: dickson} that when $m=n$ the ideal $\R_{n,m}$ is exactly $(\D^{+})$, so that the coinvariant algebra of $G = \GL_n (\mathbb{F}_q)$ may be identified with the quotient ring $S/\R_{n,n}$. We note that in Section \ref{sec: dickson} we regarded $\R_{n,m}$ as an ideal of the Dickson algebra $\D_n$ rather than of the polynomial ring $S$; for ease of notation, we will continue to write $\R_{n,m}$ for the ideal generated by $R_{m,n,i}$ in $S$. The problem thus reduces to computing the $G$-invariant subspace of $S/\R_{n,n}$.

The link with the truncated algebra is given by multiplication by $L_n$, which embeds $S/\R_{n,m}$ into $\Qcal_m(n)$ and sends $G$-invariants to $\det$-relative invariants. We work with an arbitrary $m$ and specialize to the case $m=n$ later.

Below, for simplicity, write $R_i$ for the generator $R_{m,n,i}$ and $\R_m$ for the ideal $\R_{n,m}$.

Observe that both $(x_1^{q^m}, \ldots, x_n^{q^m})$ and $(R_0,\ldots,R_{n-1})$ are regular sequences of maximal length in the polynomial algebra $S = \mathbb{F}_q [x_1, \ldots, x_n]$. By \cite[Theorem 5.4.1]{NS02}, the quotient algebras $\Qcal_m (n)=S/I_m$ and $S/\R_{m}$ are Poincar\'e duality algebras (PDA), of formal dimensions $n(q^m-1)$ and $n (q^m-1) - [n]_q$ respectively. Both algebras are, moreover, stable under the action of $G$.

By construction, the product $L_n R_i$ is a determinant of a matrix whose last row consists of the $q^m$-th powers of $x_1, \ldots, x_n$, so that $ L_n R_i \in I_m$ for every $0 \leq i \leq n-1$. We thereby obtain an $\mathbb{F}_q$-linear map
\begin{equation}
    \mu_m \colon S/\R_m \to S/I_m, \quad f \mapsto L_n f,
\end{equation}
which is $\SL_n (\mathbb{F}_q)$-equivariant, since $L_n$ is invariant under the action of $\SL_n (\mathbb{F}_q)$.

\begin{lem}\label{lem: mult Ln} $\mu_m$ is a monomorphism.
\end{lem}
\begin{proof}
We will show that $\mu_m$ carries the fundamental class, defined up to a non-zero scalar, of the PDA $S/\R_m$ to the fundamental class of $\Qcal_m(n)$. Injectivity then follows by a formal argument.  

Consider the following monomial in the top degree of $S/\R_m$:
\[
[\R_m] = x_1^{q^m-q^0-1} x_2^{q^m-q^1-1} \ldots x_n^{q^m-q^{n-1}-1}.
\]
By direct inspection, we have
\[
\mu_m ([\R_m]) = (x_1 \cdots x_n)^{q^m-1},
\]
where the right-hand side is the fundamental class of $\Qcal_m(n)$. It follows that $[\R_m]$ is non-zero in $S/\R_m$, and is precisely the fundamental class of this PDA.
\end{proof}

\begin{rmk} \label{rmk: relation with Mitchell work} When $m=n$, this map was also exploited by Mitchell \cite[Lemma 3.4]{Mit85} in order to prove the non-vanishing of a special class in the Steinberg summand of $S/(\D^+)$.
\end{rmk}

Since $L_n$ is $\SL_n(\F_q)$-invariant and transforms under $\GL_n(\F_q)$ by the determinant character, passing to $G$-invariants turns $\mu_m$ into a monomorphism of graded vector spaces, raising the degree by $\deg(L_n)$:
\begin{equation}
    \label{eq: mu_m restrict to invariant}
\mu_m \colon  (S/\R_m)^G \hookrightarrow (S/I_m)^{\det} = \Qcal_m(n)^{\det}.
\end{equation}
Here, for an $\F_q[\GL_n]$-module $M$, the symbol $M^{\det}$ denotes the subspace of invariants of $M$ relative to the determinant representation. 
More generally, if $H$ is a subgroup of $\GL_n (\mathbb{F}_q)$ and $h$ is an integer, the $\det^h$-invariant subspace $M^{H, \det^h}$ is defined as follows: 
\begin{equation}\label{eq: det^h space}
M^{H, \det^h} = \{v \in M \colon \sigma(v)=\det(\sigma)^{h} v, \;\text{for all} \; \sigma\in H\}.  
\end{equation}
It remains to identify the two sides of \eqref{eq: mu_m restrict to invariant}. This is the content of the following theorem, which is the main result of this subsection.
\begin{thm} \label{thm: basis for S/R} Suppose $q>2$ and $m\ge n$. Then $\Delta^m_n$ is a basis for $(S/\R_m)^G$ and $\Delta^m_n\cdot L_n$ is a basis for $(S/I_m)^{\det}.$
\end{thm}

The proof uses the following lemma, which gives a first spanning set for $\Qcal_m(n)^{\det}$. Theorem \ref{thm: basis for S/R} is then obtained by reducing this spanning set by means of the Gr\"obner basis of \S\ref{sec: dickson}. The proof of the lemma is a $\det$-relative version of the technique of \cite[Lemma 5.2]{HHN-TAMS}. We first work with the maximal parabolic subgroup $\Pa_{1,n-1}$, where an explicit induction is available, and we then apply the $\det$-relative transfer to pass to $\GL_n$.

\begin{lem} \label{lem: rough spanning set for Q^det}
Suppose $q>2$. Then $\D_n\cdot L_n$ spans $\Qcal_m(n)^{\det}$ over $\F_q$.
\end{lem}

\begin{proof}  We argue by double induction on $m \geq 0$ and $n \geq 1$. The base cases $m=0$ or $n=1$ are obvious. We will need to make use of the $\det^h$-relative transfer
% \begin{equation}\label{eq: det^h relative transfer}
% \widetilde \Tr^{G,h} \colon M \to M^{\det^h}, \quad  v \mapsto \sum_{\sigma \in G}\det(\sigma)^{-h} \sigma(v). 
% \end{equation}
\begin{equation}\label{eq: det^h relative transfer}
 \Tr_H^{G,\det^h} \colon M^{H, \det^h} \to M^{G,\det^h}, \quad  v \mapsto \sum_{\sigma \in G/H}\det(\sigma)^{-h} \sigma(v). 
\end{equation}
Assume the result for $n-1$ and $m-1$. We will show that the set
\[
\{ x_1^{(q-1)i}\Phi (\D_{n-1}) L_n\colon i \geq 0\},
\]
is a spanning set for the space of $\det^1$-relative $\Pa_{1,n-1}$-invariants in $\Qcal_m(n)$. Granting this, it suffices to apply the $\det^1$-relative transfer to $\GL_n$. For every $v\in \Phi(\D_{n-1})\subset \D_n$, we have
\[  \Tr_{\Pa_{1,n-1}}^{\GL_n,\det^1} (x_1^{(q-1)i} v L_n) =\sum_{\sigma\in \GL_n/\Pa_{1,n-1} } \det(\sigma)^{-1} \sigma(x_1^{(q-1)i}vL_n   )  =
\sum_{\sigma\in \GL_n/\Pa_{1,n-1} }\sigma(x_1^{(q-1)i})\cdot vL_n,
\]
which clearly lies in $\D_n \cdot L_n$.

Now let $F$ be a homogeneous $\det$-relative $\Pa_{1,n-1}$-invariant. Using the action of the diagonal matrices $\diag(1,\ldots,1,\lambda,1,\ldots,1)$, $\lambda\in \F_q^\times$, one shows easily that the exponents of the monomials in $F$ are all congruent to $1$ modulo $q-1$.

 Write
$$F(x_1,\ldots,x_n)=x_1^{(q-1)i+1}f(x_2,\ldots,x_n)+ x_1^{(q-1)(i+1)+1}f'(x_1,x_2,\ldots,x_n)$$
and call $x_1^{(q-1)i+1}f(x_2,\ldots,x_n)$ the $x_1$-lowest part of $F$.
Note that the exponents of $x_1$ can never reach the top degree $q^m-1$.
Multiplying $F$ by the $\Pa_{1,n-1}$-invariant $x_1^{q^m-q-(q-1)i}$ yields a new $\det$-relative $\Pa_{1,n-1}$-invariant modulo $I_m$ (note that the second term of $F$ is annihilated by this multiplication):
$$F'= x_1^{q^m-q+1}f(x_2,\ldots,x_n).$$
Write $f(x_2,\ldots,x_n)$ as a linear combination of $x^J:=x_2^{j_2}\ldots x_n^{j_n}$. For each $2\le k\le n$, we show that $j_k$ is divisible by $q$ for all $J$.
Since $F'$ is invariant modulo $I_m$ under the substitution $x_k\mapsto x_k+x_1$, we have $$x_1^{q^m-q+1}[f(x_2, \ldots, x_k+x_1, \ldots, x_n) - f(x_2, \ldots, x_k, \ldots, x_n)]=0\mod I_m.$$
 This difference is a linear combination of the polynomials
\begin{eqnarray*}
    d(J)&:=&x_1^{q^m-q+1}\big[   x_2^{j_2 } \ldots (x_k+x_1)^{j_k} \ldots  x_n^{j_n}  -  x_2^{j_2 } \ldots x_k^{j_k} \ldots  x_n^{j_n} \big] \\
    &=&\sum_{s=1}^{j_k}
\binom{j_k}{s} x_1^{q^m-q+1+s}  x_2^{j_2} \ldots x_k^{j_k -s} \ldots  x_n^{j_n }.
\end{eqnarray*}
Since $F$ is homogeneous, it is clear that for $J\not=J'$ the polynomials $d(J)$ and $d(J')$ share no non-trivial summand.
It follows that $d(J)=0\mod I_m$ for each $J$. Inspecting the exponents of $x_1$ (those that are $\le q^m-1$), we see that
\begin{equation} \label{eq: binomial coeff vanish}
    \binom{j_k}{s}=0 \mod p
\end{equation}
for all $1\le s\le q-2$. Note that the hypothesis $q>2$ is used here. If $q=2$, the range of $s$ is empty and no conclusion can be drawn. Write $j_k=aq+b$ with $0\le b\le q-1$. By Lucas's theorem, if $1\le b\le q-2$, then $\binom{aq+b}{b}=1\mod p$. If $b=q-1$, then again by Lucas's theorem $\binom{aq+q-1}{s}\ne 0\mod p$ for all $1\le s\le q-2$. It follows that $b=0$, that is, $j_k$ is divisible by $q$.

We have thus shown that $f(x_2,\ldots,x_n)$ is a $q$-th power of some polynomial $g(x_2,\ldots,x_n)$. It is then clear that $g(x_2,\ldots,x_n)$ is a $\det$-relative $\GL(x_2,\ldots,x_n)$-invariant modulo $(x_2^{q^{m-1}},\ldots,x_n^{q^{m-1}})$.
By induction, $g=u L_{n-1}$ for some $u\in \D_{n-1}$. The $x_1$-lowest part of $x_1^{(q-1)i}\Phi (u)L_n$ then coincides with that of $F$. Thus the difference $F-x_1^{(q-1)i}\Phi (u)L_n$ has $x_1$-lowest part strictly higher than that of $F$, and iterating this process we conclude that $\{ x_1^{(q-1)i}\Phi (\D_{n-1})L_n \}$ is a spanning set for the $\det$-relative $\Pa_{1,n-1}$-invariants in $\Qcal_m(n)$.
\end{proof}

\begin{proof}[\textbf{Proof of Theorem \ref{thm: basis for S/R}}]
By Proposition \ref{prop: Grobner}, every element of $\D_n$ can be written as $$f+ \sum_{i=0}^{n-1} g_iR_i,$$ with $f\in \Delta^m_n$ and $g_i\in \D_n$.
     Since each $L_nR_i$ vanishes in $\Qcal_m(n)$, the spanning set $\D_n\cdot L_n$ of $\Qcal_m(n)^{\det}$ furnished by Lemma \ref{lem: rough spanning set for Q^det} may be reduced to $\Delta^m_n\cdot L_n$.

     On the other hand, since $S$ and $\D_n$ are both free over $\F_q[R_0,\ldots, R_{n-1}]$, there is an inclusion
      \[
     \D_n/\R_m \hookrightarrow S/\R_m.
     \]
     Passing to $G$-invariants and noting that $\D_n/\R_m$ is already $G$-invariant, we obtain a composition of two monomorphisms:
     \[
     \D_n/\R_m \hookrightarrow (S/\R_m)^G \stackrel{\mu_m}{\hookrightarrow} \Qcal_m(n)^{\det}.
     \]
     By Proposition \ref{prop: Grobner}, $\Delta^m_n$ is a basis for $\D_n/\R_m$. Since the composite has image the whole of $\Qcal_m(n)^{\det}$, both maps are isomorphisms, and we conclude simultaneously that $\Delta^m_n$ is a basis for $(S/\R_m)^G$ and that $\Delta^m_n\cdot L_n$ is a basis for $\Qcal_m(n)^{\det}$.
\end{proof}

\begin{rmk} The proof that $f$ is a $q$-th power in Lemma \ref{lem: rough spanning set for Q^det} above proceeds along the same lines as that of \cite[Lemma 5.2]{HHN-TAMS}. Unfortunately, this argument fails for $\Qcal_m(n)^{\det^h}$ when $2\le h \le q-2$: in the $\det^h$-case the congruence \eqref{eq: binomial coeff vanish} holds only for $1\le s\le q-1-h$, which does not suffice to force the exponent $j_k$ to be divisible by $q$. We nonetheless expect that $$(S/I_m)^{\det^h}\cong \F_q\{\Delta^m_n\cdot L_n^h\}$$ for all $1\le h\le q-2.$ This holds\footnote{So at least when $q=p$, the spaces of relative invariants $(S/I_m)^{\det^h}$ can be assembled to give a description for the invariant space $(S/I_m)^{\SL_n(\F_p)}$.} when $q=p$, since the argument above applies: it suffices to take $s=1$ in the congruence \eqref{eq: binomial coeff vanish} to conclude that $j_k$ is divisible by $p$. Further evidence is provided by the Poincar\'e duality algebra structure of $S/I_m$, which can be used to deduce the result for $\Qcal^{\det^{q-2}}$ from that for $\Qcal^{\det}$.
\end{rmk}

We now take $m=n$ in Theorem \ref{thm: basis for S/R}. In this case, $\R_n$ is the Hilbert ideal $(\D^+)$ generated by the Dickson invariants of positive degree, and $\Delta^n_n$ is concentrated in degree $0$. Thus the theorem says that the coinvariant algebra has no invariant other than the constants, and we obtain the following consequence for the chain \eqref{eq: J chain}.
\begin{cor}\label{cor: no G-inv when q>2} If $q>2$, then $(S/\D^+)^G=\F_q.$ Consequently, for $q>2$ the stable invariant ideal of $\GL_n (\mathbb{F}_q)$ coincides with its Hilbert ideal.
\end{cor}
Note that here $q$ denotes the cardinality of the field, and not its characteristic. Thus the corollary applies for example over $\F_4$, even though the characteristic is $2$ in this case.

\subsection{The ideal of generalized invariants}\label{subsec: gen inv ideal}
The middle term $\mathcal I(\mathscr S)$ of the chain \eqref{eq: J and I} can be determined without any restriction on $q$. For $q>2$, it is already identified with the Hilbert ideal by Corollary \ref{cor: no G-inv when q>2}. In this subsection, we show that this identification in fact holds over every finite field, and more generally for any pseudo-reflection group whose invariant ring satisfies a condition on the degrees of its generators. The main point is that the generators of $S^G$ are close enough to each other in degree that there is no room for $\mathcal I$ to be larger than $(S^G_+)$.

More precisely, suppose that $G \leq \GL_n (\mathbb{F}_q)$ is a pseudo-reflection group acting, as usual, on the polynomial ring $S = \mathbb{F}_q [x_1, \ldots, x_n]$. Let $\mathscr S$ be a set of pseudo-reflection generators for $G$, and let $\mathcal{I} = \mathcal{I}(\mathscr S)$ denote the ideal of generalized invariants corresponding to $\mathscr S$.

\begin{prop} \label{I=D criterion} Suppose $S^G$ is a polynomial ring generated by $n$ homogeneous polynomials $f_1, \ldots, f_n$, arranged in increasing degrees $|f_1| < |f_2| < \ldots < |f_n|$ such that $|f_n| < 2|f_1|$. Then the generalized invariant ideal $\mathcal I$ is the same as the Hilbert ideal of $G$.
\end{prop}

\begin{proof}
Kac and Peterson \cite{kacpeterson1985} proved that the ideal of generalized invariants $\mathcal I$ is generated by a regular sequence, which we denote by $(h_1,\ldots,h_n)$, with increasing degrees $d_1 \leq d_2 \leq \ldots \leq d_n$. Note that $\mathcal I$ contains the Hilbert ideal $(f_1, \ldots, f_n)$.

By the $\partial$-closedness of $\mathcal I$ \cite[Lemma 2.2]{neumann-neusel-smith1996}, we have $\partial_s h_1 \in \mathcal I$ for every $s \in \mathscr S$. Since $\partial_s h_1$ has degree strictly smaller than $d_1$, it must vanish. Thus $\partial_s h_1 = 0$ in $S$ for all $s\in \mathscr S$, whence $h_1 \in S^G$. As the degree of $h_1$ is at most $|f_1|$, the element $h_1$ must, up to a non-zero scalar, coincide with $f_1$.

Fix $i\ge 2$ and suppose that $f_i \in (h_1, \ldots, h_k)$ but not in $(h_1, \ldots, h_{k-1})$ for some $k$ (depending on $i$). This yields an equation
\begin{equation}
    \label{f_i in terms of h}
    f_i = g_1 h_1 + \ldots + g_k h_k,
\end{equation}
where $g_k\not = 0$. We first observe that, since $|f_i|=|g_k|+|h_k|\ge |g_k|+|f_1|$, we have $|g_k|\le  |f_i|-|f_1|$. The hypothesis on the sequence of degrees therefore gives
\[|g_k|<|f_1|.\]

Applying $\partial_s$ to \eqref{f_i in terms of h} yields:
\begin{equation}\label{partial_fk}
    0 = [(\partial_s g_1) h_1 + s(g_1) \partial_s h_1] + [(\partial_s g_2) h_2 + s(g_2) \partial_s h_2] + \ldots + [(\partial_s g_k) h_k + s(g_k) \partial_s h_k].
\end{equation}
We have $\partial_s h_j \in \mathcal I$ for every $j$, and for degree reasons $\partial_s h_j$ belongs to $(h_1, \ldots, h_{j-1})$ (by convention the trivial ideal when $j=1$).
It follows from \eqref{partial_fk} that
\[
(\partial_s g_k) h_k \in (h_1, \ldots, h_{k-1}).
\]
Since $(h_1, \ldots, h_k)$ is a regular sequence, we must have
\[
\partial_s g_k \in (h_1, \ldots, h_{k-1}).
\]

If $\partial_s g_k \neq 0$ in $S$ for some $s\in \mathscr S$, then $k\ge 2$, for otherwise the ideal $(h_1, \ldots, h_{k-1})$ would be trivial. Hence the degree of $\partial_sg_k$ is at least $|h_1| = |f_1|$, and hence $|g_k|\ge 1+|f_1|$, contradicting the inequality $|g_k|<|f_1|$ observed above.

If instead $\partial_s g_k = 0$ in $S$ for all $s\in \mathscr S$, then $g_k$ is $G$-invariant. Since the degree of $g_k$ is less than $|f_1|$ and $f_1$ is the first non-trivial $G$-invariant, $g_k$ must be a non-zero constant. In particular, $h_k$ and $f_i$ have the same degree.

We have thus shown that each $f_i$ shares its degree with some $h_k$. Since the degrees of the $f_i$ are distinct, the degrees of $h_i$ and $f_i$ agree for all $1 \leq i \leq n$, and equation \eqref{f_i in terms of h} may be rewritten as
\[ f_i = g_1 h_1 + \ldots + g_{i-1} h_{i-1} +g_i h_i,\]
for some non-zero constant $g_i$. Hence $f_i = h_i \mod (h_1, \ldots, h_{i-1})$, and therefore the Hilbert ideal $(f_1, \ldots, f_n)$ and $\mathcal{I}$ coincide.
\end{proof}

The Dickson invariants have degrees $q^n-q^{n-1} < \cdots < q^n - 1$, and all of these lie in the interval $[d_1, 2d_1)$. Hence the hypothesis of Proposition \ref{I=D criterion} is satisfied by $\GL_n(\F_q)$ for every $q$.
\begin{cor}\label{cor: I = hilbert}
For every set $\mathscr S$ of pseudo-reflection generators of the general linear group $\GL_n (\mathbb{F}_q)$, the associated generalized invariant ideal $\mathcal{I}(\mathscr S)$ coincides with the Hilbert ideal $(\D^+)$, and is thus independent of the spanning set $\mathscr S$.
\end{cor}
\begin{proof}
By Dickson's theorem \ref{thm: Dickson}, $S^G$ is a polynomial ring generated by the Dickson invariants $Q_{n,i}$ in degrees $q^n -q^i$, $0 \leq i \leq n-1$, and the condition $(q^n-q^0)< 2(q^n - q^{n-1})$ is easily verified.
\end{proof}

\begin{proof}[Proof of Theorem \ref{thm: S/D has no G-inv}]
Part (1) follows from Corollary \ref{cor: I = hilbert} and Part (2) follows from  Corollary \ref{cor: no G-inv when q>2}. 
\end{proof}
Combining Corollaries \ref{cor: no G-inv when q>2} and \ref{cor: I = hilbert}, we see that the conjecture recorded by Aguad\'e holds for every finite field except $\F_2$. Over $\F_2$, the only ideal which remains to be determined is $J_\infty$. This is the subject of the next subsection.

\subsection{The ideal of stable invariants over $\F_2$}\label{subsec: stable inv F2}
Over $\F_2$, the coinvariant algebra $S/(\D^+)$ does have invariants in positive degree, and the chain \eqref{eq: J chain} is not constant. In order to compute with it, we use once more the map $\mu_n$ of \S\ref{subsec: det invariants}. This time it is used not to prove a vanishing statement, but to translate invariants of the coinvariant algebra into elements of $\Qcal:=\Qcal_n(n)$ which are annihilated by the Dickson algebra. Since \S\ref{sec: proof-main} provides an explicit basis for $\Qcal^G$, the problem obtained in this way is a finite computation.

For a graded $\D$-module $M$, we write
\[
\Pcal_\D(M) = \{ v\in M \colon \D^+\cdot v = 0\}
\]
for the subspace of \emph{$\D$-primitive}, or $\D$-annihilated, elements of $M$.

\begin{prop} \label{prop: mu_n and D-primitives}
    The map $\mu_n$ induces an isomorphism of graded vector spaces:
    \[ S/\D^+ \xrightarrow[\cong]{\mu_n} \Pcal_\D(\Qcal).\]
Passing to $G$-invariants yields
\[
(S/\D^+)^{G} \xrightarrow{\cong} \Pcal_\D(\Qcal^{\det}),
\]
    or more generally,
\[
(S/\D^+)^{\det^{h-1}} \xrightarrow{\cong} \Pcal_\D(\Qcal^{\det^{h}}).
\]
\end{prop}

\begin{proof} The image of this map is annihilated by every Dickson invariant, so $\mu_n$ induces a monomorphism
\[
S/\D^+ \hookrightarrow \Pcal_\D(\Qcal).
\]
This map is surjective since if $[f]=f+I\in \Pcal_\D(\Qcal)$, then $\D^+\cdot f\subset I$, or equivalently, $f$ is a member of the ideal quotient, or colon ideal, $(I\colon \D^+)$. But following Meyer-Smith \cite[Lemma IV.1.2]{meyer2005poincare}, $(I\colon \D^+)=(L_n)+I$. It follows that modulo $I$, $f$ is of the form $f'L_n$ for some $f'\in S$, and so $\mu_n([f'])=[f]$.

Since $(\Pcal_\D(\Qcal))^{\det}\cong \Pcal_\D(\Qcal^{\det})$, passing to $G$-invariants on both sides of the isomorphism $S/\D^+ \cong \Pcal_\D(\Qcal)$ yields the desired result.
\end{proof}

Determining the space $\Pcal_{\D}(\Qcal^G)$ is therefore the same as determining $(S/\D^+)^{\det^{-1}}$, which for $q=2$ is the invariant subspace of the coinvariant algebra $S/\D^+$. 

%The space $\Pcal_{\D}(\Qcal^G)$ also occurs in another problem.

\begin{rmk} \label{rmk: minimal spanning set of S_G}
    The primitive subspace $\Pcal_{\D}( \Qcal^G)$ also arises in the problem of determining a minimal spanning set for the cofixed space $S_G=S/\langle gf-f \colon g\in G, f\in S\rangle$ as a module over the Dickson algebra. Indeed, for all $m\ge n$, the natural surjection $S\twoheadrightarrow S/I_m$ induces an isomorphism 
    $$\F_q\otimes_{\D} S_G \cong \F_q\otimes_{\D} \Qcal_m(n)_G.$$ 
    This can be checked using the inclusion $I_m\subset \D^+$. Using the duality between $\D$-primitives and $\D$-indecomposables, and the PDA structure of $\Qcal_m(n)$, one obtains an isomorphism 
		$$\F_q\otimes_{\D} \Qcal_m(n)_G \cong  \Pcal_{\D} (\Qcal_m(n)^G).$$
        It follows that a linear basis for $\Pcal_{\D}( \Qcal_m(n)^G)$ gives rise to a minimal spanning set for the $\D$-module $S_G$.
\end{rmk}

We now turn to the computation of $\Pcal_{\D}(\Qcal^G)$. By Theorem \ref{thm: intro GL}, every element of $\Qcal_n(n)^G$ is a linear combination of elements of the form $\delta_{s+1;n}^{n-s}(f)$ with $f \in \D_s$. A simpler question is therefore which of these elements are annihilated by $\D^+$. By Proposition \ref{prop: Dickson acts on iterated delta}, we are led to the system of congruences:
 \[ Q_{n,n-s+i} \delta_{s+1;n}^{n-s} (f)\equiv    0 \pmod {I_n} , \quad i=0,1,\ldots,s-1, \]
 or equivalently, 
 \[ \delta_{s+1;n}^{n-s} (Q_{s,i}^{q^{n-s}}f)\equiv 0 \pmod {I_n}, \quad i=0,1,\ldots,s-1. \]
 
 Recall that $\R_{s,n}$ denotes the ideal of $\D_s$ generated by $R_{n,s,j}=\delta_{s;n}(Q_{s-1,j})$,  $j=0,\ldots,s-1$. 
We observe that given $F\in \D_s$, if $\delta_{s+1;n}^{n-s}(F)$ vanishes in $\Qcal_n(n)$, then $F$ must be a member of the ideal $\R_{s;n}$. This is because, in the contrary case, the argument in \S\ref{step 2} shows that $\delta_{s+1;n}^{n-s}(F)$ can be written as a sum of a non-zero element in $\delta_{s+1;n}^{n-s}(\Delta^n_s)$ and some other elements in $\bigcup_{i\ge 1} \delta_{s+1-i;n}^{n-s+i}(\Delta^n_{s-i})$. Then we can apply the linear independence of $\Bcal_n(n)$ established by Theorem \ref{thm: intro GL}.  

The above congruences then imply that $Q_{s,i}^{q^{n-s}}f$ must be in the ideal $\R_{s,n}$ of $\D_s$ for all $i=0,\ldots,s-1$.
 In other words, $f$ is a member of the ideal quotient $(\R_{s,n} \colon  \D_s^{[q^{n-s}]})$. Here and below, the Frobenius $q^k$-th power $I^{[q^k]}$ of an ideal $I$ is defined to be the ideal generated by the $q^{k}$-powers of the elements of $I$.
 
 % If $Q_{s,i}^{q^{n-s}}f$ is not a member of $\R_{s;n}$ for some $i$, then, using the argument as in Step 2 of the proof of the GL conjecture (\S\ref{step 2}), we see that $\delta_{s+1;n}^{n-s} (Q_{s,i}^{q^{n-s}}f)$ is non-trivial in $\Qcal^G$. 
 
 Our first task is therefore to compute the ideal quotient $(\R_{s,n} \colon  \D_s^{[q^{n-s}]})$. For this, following Meyer-Smith \cite[Proposition VI.3.1]{meyer2005poincare}, we write the transition between the generators of these ideals as an explicit matrix, whose determinant is a power of the Euler class.

 \begin{prop} \label{prop: ideal quotient} For $n\ge s$,
	\[(\R_{s,n} \colon  \D_s^{[q^{n-s}]})=(L_s^{q^{n-s}-1})+\R_{s,n},\qquad
	(\R_{s,n}\colon L_s^{q^{n-s}-1})= \D_s^{[q^{n-s}]}
	.\]
	More generally, for $n\ge k\ge s$,
	\[
	(\R_{s,n}\colon  \R_{s,k}^{[q^{n-k}]} ) = (L_s^{q^{n-k}-1})+\R_{s,n},	\qquad
	(\R_{s,n} : L_{s}^{q^{n-k}-1}) = \R_{s,k}^{[q^{n-k}]}.
	\]
\end{prop}

\begin{proof}
Recall that 
\[R_{n,s,i}= \frac{[0,1, \ldots, \hat{i}, \ldots, s-1, n]}{L_s}.\] 
For $i=0$, one checks easily that
$$R_{n,s,0}=Q_{s,0}R_{n-1,s,s-1}^q.$$
For $1\le i\le s-1$, the following identity holds:
\[
R_{n,s,i} = Q_{s,i} R^q_{n-1,s,s-1} - R^q_{n-1,s,i-1}.
\]
Indeed, using the fundamental equation, we have
\[
\sum_{j=0}^s(-1)^jQ_{s,j}
\frac{[1, \ldots, \hat{i}, \ldots,s-1,j  , n]}{ [1,\ldots,s] }=0.
\]
The determinant $[1, \ldots, \hat{i}, \ldots,s-1,j  , n]$ is non-zero only if $j$ equals $0$, $i$ or $s$, and this gives the desired identity.

In matrix form, the above expressions of $R_{n,s,i}$ for all $0\le i\le s-1$ are rewritten as
\[
\bmt{ R_{n,s,0} \\   R_{n,s,1}\\  \vdots \\ R_{n,s,s-1}  }=
\bmt{0  & \cdots &  0 & Q_{s,0}  \\
	-1 & \cdots & 0 & Q_{s,1} \\
	\vdots  & \ddots & \vdots & \vdots  \\
	0  	 &  \cdots & -1 & Q_{s,s-1}
 }
\bmt{ R_{n-1,s,0}^q \\ R_{n-1,s,1}^q \\  \vdots \\  R_{n-1,s,s-1}^q  }.
\]
Let $C$ denote this transition matrix. By an iterated application of this identity, we arrive at the following
\[
\bmt{ R_{n,s,0} \\   R_{n,s,1}\\  \vdots \\ R_{n,s,s-1}  }= D\bmt{ R_{k,s,0}^{q^{n-k}} \\ R_{k,s,1}^{q^{n-k}} \\  \vdots \\  R_{k,s,s-1}^{q^{n-k}}  },
\]
where $D$ is the product $C\cdot C^{[q]} \cdots C^{[q^{n-k-1}]}$,   $C^{[q^i]}$ denoting the matrix obtained from $C$ by replacing each entry by its $q^i$-power. It is clear that the determinant of $C$ is $Q_{s,0}$, and thus that of the product $D$ is $L_{s}^{q^{n-k}-1}$. The proposition now follows from \cite[Proposition VI.3.1]{meyer2005poincare}.
\end{proof}

Proposition \ref{prop: ideal quotient} says that, modulo the ideal $\R_{s,n}$, the elements $f$ we are looking for are exactly the multiples of $L_s^{q^{n-s}-1}$. Writing $f = L_s^{q^{n-s}-1}F$, the annihilation condition can then be tested on the single Dickson polynomial $F$, by means of the residue operator $\Res$ (see Notation \ref{Residue}).

 \begin{prop} \label{prop: ann criterion}
 	Let $F$ be a Dickson polynomial in $\D_s$.
    \begin{enumerate}
    \item If $\Res_{n-s}(F)=0$, then $\delta_{s+1;n}^{n-s}(L_s^{q^{n-s}-1}F)$ is $\D_n$-annihilated in $\Qcal_n(n)^G$.
    %\item Suppose $\deg F<q^{n-s}(q^s-q^{s-2})  + q^{s-1}(q-1)(n-s)$.
    \item If $\delta_{s+1;n}^{n-s}(L_s^{q^{n-s}-1}F)$ is $\D_n$-annihilated in $\Qcal_n(n)^G$, then $\Res_{n-s}(F)$ is a member of $\R_{s-1,s}^{[q^{n-s}]}$.
    \end{enumerate}
 \end{prop}

 \begin{proof}By definition, it is easy to verify the following identity
 	 	\[ \delta_{s;n}(Q_{s-1,i}^{q^{n-s}} L_{s-1}^{q^{n-s}-1} )= Q_{s,i}^{q^{n-s}} L_s^{q^{n-s}-1} . \]
 It follows that
    \begin{eqnarray*}
        Q_{n,n-s+i} \delta_{s+1;n}^{n-s}(L_s^{q^{n-s}-1}F)  &\equiv& \delta_{s+1;n}^{n-s}(Q_{s,i}^{q^{n-s}} L_s^{q^{n-s}-1}F)\\
        &=&
 	\delta_{s+1;n}^{n-s} (F\delta_{s;n} (Q_{s-1,i}^{q^{n-s}} L_{s-1}^{q^{n-s}-1} )  ) \\
    &\equiv& (-1)^{n-s} \delta_{s;n}^{n-s+1} ( \Res_{n-s}(F)  Q_{s-1,i}^{q^{n-s}} L_{s-1}^{q^{n-s}-1} ).
    \end{eqnarray*}
   The first congruence follows from Proposition \ref{prop: Dickson acts on iterated delta}, the second from the above identity, and the third from Proposition \ref{transition}. 
 Part (1) follows.

For the second, suppose that $\delta_{s+1;n}^{n-s}(L_s^{q^{n-s}-1}F)$ is $\D_n$-annihilated in $\Qcal_n(n)^G$. In particular,  $\delta_{s+1;n}^{n-s}(L_s^{q^{n-s}-1}F)$ is annihilated by the lowest degree Dickson invariant $Q_{n,n-1}$, and the above congruences give
		 $$\delta_{s;n}^{n-s+1} ( \Res_{n-s}(F)   L_{s-1}^{q^{n-s}-1} )\equiv 0.$$
		 It follows that $\Res_{n-s}(F)   L_{s-1}^{q^{n-s}-1}\in \R_{s-1,n}$, or equivalently,  $\Res_{n-s}(F)\in (\R_{s-1,n} : L_{s-1}^{q^{n-s}-1})$. By Proposition \ref{prop: ideal quotient}, $\Res_{n-s}(F)\in  \R_{s-1,s}^{[q^{n-s}]}$, and the second part follows.
\end{proof}

We now write down some $\D$-annihilated elements of the form $\delta_{s+1;n}^{n-s}(L_s^{q^{n-s}-1}F)$ for $s=0,1,2$.

\begin{prop}\label{prop: D-annihilator}
\begin{enumerate}
    \item The top-degree element $\delta_{1;n}^n (1) = (x_1 \ldots x_n)^{q^n-1}$ is $\D$-annihilated.
    \item For $0\le e\le q^{n-1}-1$, $\delta_{2;n}^{n-1} ( L_1^{q^{n-1}-1} Q_{1,0}^e)$ is $\D$-annihilated if and only if $e \neq n-1$.
\item  For $0 \leq k, \ell \leq q^{n-2}-1$,  $\delta_{3;n}^{n-2} ( L_2^{q^{n-2}-1 } Q_{2,1}^k Q_{2,0}^{\ell})$ is $\D$-annihilated if and only if either $\ell>n-2$, or else $\ell \le n-2$ and $\binom{k}{n-2-\ell}=0 \pmod{p}$.
\item If $\ell = n-2=aq$ and $\binom{k+a(q+1)}{aq} = -1 \pmod p$, then
\[
\delta_{3;n}^{n-2} \big( L_{2}^{q^{n-2}-1}(Q_{2,1}^k Q_{2,0}^{aq} + Q_{2,1}^{k+ a(q+1)} )\big)
\]
is $\D$-annihilated.
\end{enumerate}
\end{prop}

\begin{proof} By Proposition \ref{prop: ann criterion}, we need to compute $\Res_{n-s}(F)$ for suitable $F$ in each case. The first case is clear. The second is also clear since $\Res_{n-1}(Q_{1,0}^e)=1$ iff $e=n-1$.

For the third case, putting $F=Q_{2,1}^k Q_{2,0}^{\ell}$, we have
\[
F = (Q_{1,0}^q + V_2^{q-1})^k Q_{1,0}^\ell V_2^{(q-1)\ell}.
\]
If $\ell > n-2$, it is clear that $\Res_{n-2}(F) = 0$, and so $\delta_3^{n-2} (L_2^{q^{n-2}-1 } F)$ is $\D$-annihilated by Proposition \ref{prop: ann criterion}.
 If $\ell \le n-2$, we have
\[
\Res_{n-2}(F) = \binom{k}{n-2-\ell} Q_{1,0}^{q(k+\ell -n+2)+\ell }.
\]
Now $\R_{1,2}^{[q^{n-2}]}$ is the principal ideal of $\D_1$ generated by $\delta_{1;2}(1)^{q^{n-2}}=Q_{1,0}^{q^{n-1}+q^{n-2}}$, and
\[q(k+\ell -n+2)+\ell  \le q(q^{n-2}-1) +n-2<q^{n-1} +q^{n-2}.\]
It follows that $\Res_{n-2}(F)$ is not a member of $\R_{1,2}^{[q^{n-2}]}$ if $\binom{k}{n-2-\ell}\ne 0\pmod{p}$, and so we conclude by Proposition \ref{prop: ann criterion} that $\delta_3^{n-2} (L_2^{q^{n-2}-1 }F )$ is $\D$-annihilated iff $\binom{k}{n-2-\ell}=0\pmod{p}$.

For the last case, if $\ell=n-2 = aq$,  we have
\[\Res_{n-2}(Q_{2,1}^k Q_{2,0}^{aq} + Q_{2,1}^{k+ a(q+1)} )= \bigg(1+\binom{k+a(q+1)}{aq} \bigg)Q_{1,0}^{(k+a)q }=0,\]
and the result follows.
\end{proof}

We now specialize to the base field $\F_2$, over which the invariant subspace $(S/\D^+)^{G}$ is highly non-trivial. Taken together, Propositions \ref{prop: mu_n and D-primitives}, \ref{prop: ann criterion} and \ref{prop: D-annihilator} give a practical way to compute the $G$-invariants of the finite dimensional algebra $S/\D^+$, and hence the ideal $J_2$. We illustrate this in the first cases which do not appear in the literature. The case $n=2$ was treated in \cite[Example 1.10]{neumann-neusel-smith1996}, where it was shown that
\[
J_2 (\GL_2 (\mathbb{F}_2)) = J_{\infty} (\GL_2 (\mathbb{F}_2)) = (Q_{2,0}, Q_{2,1}, x_1^2 x_2).
\]
\begin{example}\label{ex: m=n=3}
When $m=n=3$, using the above proposition, one verifies by direct computation that the following elements form a basis for $\Pcal_{\D}(\Qcal_3(3)^G)$:
\[
\delta_3(Q_{2,0}),\quad \delta_2\delta_2(Q_{1,0}^3), \quad \delta_2\delta_2(Q_{1,0}^4), \quad \delta_2\delta_2(Q_{1,0}^6), \quad \delta_1\delta_1\delta_1(1).
\]
These lie in degrees $7,15,16,18,21$ respectively, so the invariant subspace $(S/\D^+)^G$ is one-dimensional in degrees $0,8,9,11,14$. Here is an explicit formula (the details are left to the interested reader):
\begin{eqnarray*}
    f_0 &=& 1\\
f_8 &=& x_1^2x_2^4x_3^2 + x_1^4x_2^2x_3^2 + x_1^3x_2^4x_3 + x_1^5x_2^2x_3 + x_1^6x_2x_3\\
f_9 &=& x_1^3x_2^4x_3^2 + x_1^5x_2^2x_3^2 + x_1^6x_2x_3^2 + x_1^4x_2^4x_3 \\
f_{11} &=& x_1^5x_2^4x_3^2 + x_1^6x_2^3x_3^2 + x_1^6x_2^5 \\
f_{14} &=& x_1^6x_2^5x_3^3.
\end{eqnarray*}
Thus,
\[
J_2 (\GL_3 (\mathbb{F}_2)) = (Q_{3,0}, Q_{3,1}, Q_{3,2}, f_8, f_9, f_{11}, f_{14}).
\]
 To proceed, we require a detailed analysis of the invariant ring of
a non-abelian subgroup $H \subset \GL_3 (\mathbb{F}_2)$ of order $21$, due to Singer
 \cite{Sin89}. Singer computed the Hilbert series of the invariant ring $S^H$:
\[
\frac{1+ t^3 + t^5 + t^6 + t^8 + t^9 + t^{11}+t^{14}}{(1-t^4)(1-t^6)(1-t^7)}.
\]
More explicitly, by \cite[Proposition 8.5]{Sin89}, a basis for $S^H$, regarded as a free module over the Dickson algebra $\D=\F_2[Q_{3,0}, Q_{3,1}, Q_{3,2}]$, consists of the following $8$ polynomials:
\[
\{ X^i(\Sq^2(X))^j \colon 0\le i\le 3, 0\le j\le 1\}.
\]
 Here $X$ denotes the orbit sum $X=\sum_{h\in H} h(x_1x_2x_3)$ and $\Sq^2$ the second Steenrod square. One checks that, modulo the Hilbert ideal $\D^{+}$, the elements $X\Sq^2(X)$, $X^3$, $X^2\Sq^2(X)$, $X^3\Sq^2(X)$ are precisely the polynomials $f_8, f_9, f_{11}, f_{14}$ given above.
We set $f_0=1$, $f_3=X$, $f_5=\Sq^2(X)$, and $f_6=X^2$ so that $\{f_i \colon i=0,3,5,6,8,9,11,14 \}$ is a basis of $S^H$ over the Dickson algebra $\D$. 

Now we claim that $S/J_2$ has no $G$-invariant in positive degrees. To this end, we follow the proof of \cite[Proposition 1.3]{neumann-neusel-smith1996}, which shows that each $J_k$, $k\ge 1$, is generated by certain positively graded $H$-invariants. Suppose $f\in (S/J_2)^G$ is a homogeneous polynomial so that $gf\equiv f \mod J_2$ for all $g\in G$. Summing these over $H$ and noting that $|H|\equiv 1\mod 2$, we get \[f\equiv \Tr^H(f)\mod J_2.\]  Since $\Tr^H(f)$ is $H$-invariant, it is a $\D$-linear combination of $\{f_i \}$. Looking at the description above of $J_2$, we see that 
\[ f\equiv a_0f_0+a_3f_3+a_5f_5+a_6f_6 \mod J_2\]
for some scalars $a_0,a_3,a_5,a_6\in \F_2$. But $S/J_2$ doesn't have any $G$-invariant in positive degrees up to $6$, since in this range of degrees, $J_2=(\D^+)$ and $S/\D^+$ has no $G$-invariant.

% But since $J_2 = J_1=(\D^+)$ in degrees up to $7$ and $(S/\D^+)^G$ has no invariant of positive degree $\le 7$,  we get that $S/J_2$ has no invariant in positive degrees up to $7$. It follows that $f$ must be an element in the ground field.

We conclude that $J_3$ admits no new generators, and the sequence $\{J_k\}$ stabilizes from $k=2$:
\[
J_2 = J_3 = \ldots = J_{\infty}.
\]

\end{example}

\begin{example}\label{ex: n=4}
 For $n=4$, we have the following list of $19$ $\D$-annihilated elements in $\Qcal_4(4)^G$:
 \begin{enumerate}
     \item[(1)] $\delta_1^4(1)$;
     \item[(2)] $\delta_2^3 (Q_{1,0}^e)$, \quad  $7 \leq e < 15$ and $e \neq 10$;
     \item[(3a)] $\delta_3^2 (Q_{2,1}^k Q_{2,0}^{3+\ell})$, \quad  $(k, \ell) \in \{(0,0), (1,0), (0,1), (2,1), (0,3), (1,3), (2,3), (3,3)\}$;
     \item[(3b)] $\delta_3^2 (Q_{2,0}^5 + Q_{2,1}^3 Q_{2,0}^3), \quad  \delta_3^2 (Q_{2,1}^3 Q_{2,0}^5 + Q_{2,1}^6 Q_{2,0}^3)$;
     \item[(4)] $\delta_4(Q_{3,0})$.
 \end{enumerate}
 Elements in families (1), (2), (3a), (3b) are provided by Proposition \ref{prop: D-annihilator}. The last one,  $\delta_4(Q_{3,0})$, is $\D$-annihilated by Proposition \ref{prop: ann criterion} (in this case $F=1$ and $\Res_1(F)=0$). Note that in family (3b), the second element can be rewritten as a sum of $\delta_3^2 (Q_{2,1}^3 Q_{2,0}^5 )\in \delta_3^2(\Delta^4_2)$ and $ \delta_2^3( Q_{1,0}^3)\in \delta_2^3(\Delta^4_1)$, each of which is not $\D_4$-annihilated.
 
 A brute force computer calculation shows that the list above forms a basis for the subspace of all $\D$-annihilated elements of $\Qcal_4(4)^G$. Hence $(S/\D^+)^G$ is a $19$-dimensional space. It also yields $(S/J_2)^G$ is non-zero only in degree $0$ and $37$, each of which is $1$-dimensional. It follows that for $n=4$, the sequence $J_k(\GL_4 (\mathbb{F}_2))$ stabilizes as soon as $k  \geq 3$.
\end{example}

In Examples \ref{ex: m=n=3} and \ref{ex: n=4}, the chain $J_k(\GL_n(\F_2))$ becomes constant at $k=n-1$ for $n=3,4$. There remains the question of computing the ideals $J_{k}$ of $\GL_n (\mathbb{F}_2)$ for $k \geq 2$ in general. On the basis of these computations, we propose the following:
 \begin{conj}\label{conj: stable ideal F2} For $n \geq 3$, we have
     $J_\infty(\GL_n(\F_2))=J_{n-1}(\GL_n(\F_2))$.
 \end{conj}

\bibliographystyle{amsalpha}
\bibliography{mybibliography}

@misc{slides-stanton,
  author={Stanton, Dennis},
  title = {Another $(q,t)$-world},
  howpublished = {\url{https://semflajolet.math.cnrs.fr/wp-content/uploads/2022/03/Stanton-slides-IHP.pdf}},
  year = {2015},
  note = {Accessed: {2026–09-02}}
}

@article {Mit85,
    AUTHOR = {Mitchell, Stephen A.},
     TITLE = {Finite complexes with {$A(n)$}-free cohomology},
   JOURNAL = {Topology},
  FJOURNAL = {Topology. An International Journal of Mathematics},
    VOLUME = {24},
      YEAR = {1985},
    NUMBER = {2},
     PAGES = {227--246},
      ISSN = {0040-9383},
   MRCLASS = {55P99 (55S10)},
  MRNUMBER = {793186},
MRREVIEWER = {Donald\ M.\ Davis},
       DOI = {10.1016/0040-9383(85)90057-6},
       URL = {https://doi.org/10.1016/0040-9383(85)90057-6},
}

@article {Chevalley1955,
    AUTHOR = {Chevalley, Claude},
     TITLE = {Invariants of finite groups generated by reflections},
   JOURNAL = {Amer. J. Math.},
  FJOURNAL = {American Journal of Mathematics},
    VOLUME = {77},
      YEAR = {1955},
     PAGES = {778--782},
      ISSN = {0002-9327,1080-6377},
   MRCLASS = {20.0X},
  MRNUMBER = {72877},
MRREVIEWER = {J.\ Dieudonn\'e},
       DOI = {10.2307/2372597},
       URL = {https://doi.org/10.2307/2372597},
}

@book{stanley1999enumerative,
  title     = {Enumerative Combinatorics: Volume 2},
  author    = {Richard P. Stanley},
  year      = {1999},
  publisher = {Cambridge University Press},
  series    = {Cambridge Studies in Advanced Mathematics},
  volume    = {62},
  isbn      = {9780521560696}
}

@book{meyer2005poincare,
  title={Poincar{\'e} Duality Algebras, {M}acaulay's Dual Systems, and {S}teenrod Operations},
  author={Meyer, Dagmar M. and Smith, Larry},
  series={Cambridge Studies in Advanced Mathematics},
  volume={100},
  year={2005},
  publisher={Cambridge University Press},
  isbn={0521850649},
  }

@article{Deng_2023,
  title = {Torsions in cohomology of {${\rm SL}_2(\mathbb{Z})$} and congruence of modular forms},
  author = {Deng, Taiwang},
  journal = {Journal of Number Theory},
  volume = {246},
  pages = {87--156},
  year = {2023},
  doi = {10.1016/j.jnt.2022.11.018},
  url = {https://www.sciencedirect.com/science/article/abs/pii/S0022314X22002529},
  note = {MR4531581}
}

@incollection{Boardman1993,
  title     = {Modular representations on the homology of powers of real projective space},
  author    = {Boardman, J. Michael},
  booktitle = {Algebraic topology ({O}axtepec, 1991)},
  series    = {Contemporary Mathematics},
  volume    = {146},
  pages     = {49--70},
  publisher = {American Mathematical Society},
  address   = {Providence, RI},
  year      = {1993}
}

@article {DrescherShepler2020,
    AUTHOR = {Drescher, C. and Shepler, A. V.},
     TITLE = {Invariants of polynomials mod {F}robenius powers},
   JOURNAL = {J. Algebra},
  FJOURNAL = {Journal of Algebra},
    VOLUME = {556},
      YEAR = {2020},
     PAGES = {908--935},
      ISSN = {0021-8693,1090-266X},
   MRCLASS = {20F55 (13A50)},
  MRNUMBER = {4088444},
MRREVIEWER = {Lei\ Yang},
       DOI = {10.1016/j.jalgebra.2020.02.041},
       URL = {https://doi.org/10.1016/j.jalgebra.2020.02.041},
}

@article {Kuhn1987,
    AUTHOR = {Kuhn, Nicholas J.},
     TITLE = {The {M}orava {$K$}-theories of some classifying spaces},
   JOURNAL = {Trans. Amer. Math. Soc.},
  FJOURNAL = {Transactions of the American Mathematical Society},
    VOLUME = {304},
      YEAR = {1987},
    NUMBER = {1},
     PAGES = {193--205},
      ISSN = {0002-9947,1088-6850},
   MRCLASS = {55N22 (19L99)},
  MRNUMBER = {906812},
MRREVIEWER = {W.\ Stephen\ Wilson},
       DOI = {10.2307/2000710},
       URL = {https://doi.org/10.2307/2000710},
}

@article {ReinerStantonWhite2004,
    AUTHOR = {Reiner, V. and Stanton, D. and White, D.},
     TITLE = {The cyclic sieving phenomenon},
   JOURNAL = {J. Combin. Theory Ser. A},
  FJOURNAL = {Journal of Combinatorial Theory. Series A},
    VOLUME = {108},
      YEAR = {2004},
    NUMBER = {1},
     PAGES = {17--50},
      ISSN = {0097-3165,1096-0899},
   MRCLASS = {05A15 (05A30 05E99 20B05 20F55)},
  MRNUMBER = {2087303},
MRREVIEWER = {Timothy\ Y.\ Chow},
       DOI = {10.1016/j.jcta.2004.04.009},
       URL = {https://doi.org/10.1016/j.jcta.2004.04.009},
}

@phdthesis{Kuhnigk-thesis,
    author = {Kuhnigk, Kathrin},
    title = {Der Transfer in der modularen Invariantentheorie},
    school = {Diplomarbeit, Göttingen},
    year = {1997}
}

@article{kitchloo2013topology,
  title     = {On the Topology of {K}ac--{M}oody groups},
  author    = {Kitchloo, Nitya},
  journal   = {Mathematische Zeitschrift},
  volume    = {276},
  number    = {3-4},
  pages     = {727--756},
  year      = {2013},
  publisher = {Springer},
  doi       = {10.1007/s00209-013-1220-3},
  url       = {https://link.springer.com/article/10.1007/s00209-013-1220-3}
}

@misc{aguade2016,
      title={Generalized invariants of reflection groups in rank two}, 
      author={Jaume Aguadé},
      year={2016},
      eprint={1606.09096},
      archivePrefix={arXiv},
      primaryClass={math.RT},
      howpublished = {\url{https://arxiv.org/abs/1606.09096}},
}

@incollection {neuman-neusel-smith-contempmath-1996,
    AUTHOR = {Neumann, Frank and Neusel, Mara D. and Smith, Larry},
     TITLE = {Rings of generalized and stable invariants and classifying
              spaces of compact {L}ie groups},
 BOOKTITLE = {Higher homotopy structures in topology and mathematical
              physics ({P}oughkeepsie, {NY}, 1996)},
    SERIES = {Contemp. Math.},
    VOLUME = {227},
     PAGES = {267--285},
 PUBLISHER = {Amer. Math. Soc., Providence, RI},
      YEAR = {1999},
      ISBN = {0-8218-0913-X},
   MRCLASS = {55R40 (13A50 57T10)},
  MRNUMBER = {1665470},
MRREVIEWER = {Jay\ A.\ Wood},
       DOI = {10.1090/conm/227/03262},
       URL = {https://doi.org/10.1090/conm/227/03262},
}

@article {neumann-neusel-smith1996,
    AUTHOR = {Neumann, Frank and Neusel, Mara D. and Smith, Larry},
     TITLE = {Rings of generalized and stable invariants of
              pseudoreflections and pseudoreflection groups},
   JOURNAL = {J. Algebra},
  FJOURNAL = {Journal of Algebra},
    VOLUME = {182},
      YEAR = {1996},
    NUMBER = {1},
     PAGES = {85--122},
      ISSN = {0021-8693,1090-266X},
   MRCLASS = {13A50 (20F55)},
  MRNUMBER = {1388859},
MRREVIEWER = {Joseph\ P.\ Brennan},
       DOI = {10.1006/jabr.1996.0163},
       URL = {https://doi.org/10.1006/jabr.1996.0163},
}

@incollection {kacpeterson1985,
    AUTHOR = {Kac, Victor G. and Peterson, Dale H.},
     TITLE = {Generalized invariants of groups generated by reflections},
 BOOKTITLE = {Geometry today ({R}ome, 1984)},
    SERIES = {Progr. Math.},
    VOLUME = {60},
     PAGES = {231--249},
 PUBLISHER = {Birkh\"auser Boston, Boston, MA},
      YEAR = {1985},
      ISBN = {0-8176-3290-5},
   MRCLASS = {14L30 (15A72 20H20)},
  MRNUMBER = {895156},
MRREVIEWER = {A.\ E.\ Zalesski\u i},
}

@article{kac1985torsion,
  title={Torsion in cohomology of compact {L}ie groups and {C}how rings of reductive algebraic groups},
  author={Kac, Victor G},
  journal={Inventiones mathematicae},
  volume={80},
  number={1},
  pages={69--80},
  year={1985},
  publisher={Springer}
}

@book{Sturmfels-algorithms,
author = {B. Sturmfels},
title = {Algorithms in invariant theory. 2nd ed.},
url = {http://link.springer.com/book/10.1007%2F978-3-211-77417-5},
language = {English},
pages = {vii   197},
publisher = {Wien: Springer},
year = {2008},
edition = {2},
}

@article{mora2003grobner,
  title={On the {G}r{\"o}bner bases of some symmetric systems and their application to Coding Theory},
  author={Mora, Ferdinando and Sala, Massimiliano},
  journal={Journal of Symbolic Computation},
  volume={35},
  number={2},
  pages={181--197},
  year={2003},
  publisher={Elsevier}
}

@article{SezerUnlu2009,
  author = {Sezer, M\"ufit and \"Unl\"u, \"Ozg\"un},
  title = {Gröbnerian {D}ickson polynomials},
  journal = {Proceedings of the American Mathematical Society},
  year = {2009},
  volume = {137},
  number = {4},
  pages = {1169--1173},
  doi = {10.1090/S0002-9939-08-09758-X},
  url = {https://www.ams.org/proc/2009-137-04/S0002-9939-08-09758-X/}
}

@article{campbell1996,
  title={Bases for rings of coinvariants},
  author={Campbell, H. E. A. and Hughes, I. P. and Shank, R. J. and Wehlau, D. L.},
  journal={Transformation Groups},
  volume={1},
  number={4},
  pages={307--336},
  year={1996},
  publisher={Springer}
}

@book{cox2015,
  title={Ideals, Varieties, and Algorithms: An Introduction to Computational Algebraic Geometry and Commutative Algebra},
  author={Cox, David and Little, John and O'Shea, Donal},
  year={2015},
  publisher={Springer},
  edition={4th},
  series={Undergraduate Texts in Mathematics},
  isbn={978-3-319-16720-6}
}

@article{stanley1979,
  title={Invariants of finite groups and their applications to combinatorics},
  author={Stanley, Richard P},
  journal={Bulletin of the American Mathematical Society},
  volume={1},
  number={3},
  pages={475--511},
  year={1979},
  publisher={American Mathematical Society},
  doi={10.1090/S0273-0979-1979-14597-X},
  url={https://doi.org/10.1090/S0273-0979-1979-14597-X}
}

@article {Goyal,
    AUTHOR = {Goyal, Pallav},
     TITLE = {Invariant theory of finite general linear groups modulo
              {F}robenius powers},
   JOURNAL = {Comm. Algebra},
  FJOURNAL = {Communications in Algebra},
    VOLUME = {46},
      YEAR = {2018},
    NUMBER = {10},
     PAGES = {4511--4529},
      ISSN = {0092-7872,1532-4125},
   MRCLASS = {13A50 (13D40)},
  MRNUMBER = {3847131},
MRREVIEWER = {Hanbin\ Zhang},
       DOI = {10.1080/00927872.2018.1448842},
       URL = {https://doi.org/10.1080/00927872.2018.1448842},
}

@inproceedings {Wilkerson1983,
    AUTHOR = {Wilkerson, Clarence},
     TITLE = {A primer on the {D}ickson invariants},
 BOOKTITLE = {Proceedings of the {N}orthwestern {H}omotopy {T}heory
              {C}onference ({E}vanston, {I}ll., 1982)},
    SERIES = {Contemp. Math.},
    VOLUME = {19},
     PAGES = {421--434},
 PUBLISHER = {Amer. Math. Soc., Providence, RI},
      YEAR = {1983},
   MRCLASS = {55S10 (11T06 15A72)},
  MRNUMBER = {711066},
MRREVIEWER = {J. F. Adams},
       DOI = {10.1090/conm/019/711066},
       URL = {https://doi.org/10.1090/conm/019/711066},
}

@article {HHN-TAMS,
	AUTHOR = {Ha, Le Minh and Hai, Nguyen Dang Ho and Nghia, Nguyen Van},
     TITLE = {A proof of the {L}ewis-{R}einer-{S}tanton conjecture for the
              {B}orel subgroup},
   JOURNAL = {Trans. Amer. Math. Soc.},
  FJOURNAL = {Transactions of the American Mathematical Society},
    VOLUME = {377},
      YEAR = {2024},
    NUMBER = {11},
     PAGES = {8221--8243},
      ISSN = {0002-9947,1088-6850},
   MRCLASS = {05E10 (05A30 13A50 20J06 55N10)},
  MRNUMBER = {4806208},
MRREVIEWER = {Timothy\ Y.\ Chow},
       DOI = {10.1090/tran/9253},
       URL = {https://doi.org/10.1090/tran/9253},
        }

@article {HHN-JA,
    AUTHOR = {Ha, Le Minh and Hai, Nguyen Dang Ho and Nghia, Nguyen Van},
     TITLE = {On modular invariants of the truncated polynomial rings in low
              ranks},
   JOURNAL = {J. Algebra},
  FJOURNAL = {Journal of Algebra},
    VOLUME = {683},
      YEAR = {2025},
     PAGES = {319--354},
      ISSN = {0021-8693,1090-266X},
   MRCLASS = {13A50 (14E20 46E25 55S10)},
  MRNUMBER = {4930456},
       DOI = {10.1016/j.jalgebra.2025.06.034},
       URL = {https://doi.org/10.1016/j.jalgebra.2025.06.034},
}

@incollection {Macdonald-Schur,
	AUTHOR = {Macdonald, I. G.},
	TITLE = {Schur functions: theme and variations},
	BOOKTITLE = {S\'{e}minaire {L}otharingien de {C}ombinatoire ({S}aint-{N}abor,
	1992)},
	SERIES = {Publ. Inst. Rech. Math. Av.},
	VOLUME = {498},
	PAGES = {5--39},
	PUBLISHER = {Univ. Louis Pasteur, Strasbourg},
	YEAR = {1992},
	MRCLASS = {05E05},
	MRNUMBER = {1308728},
	MRREVIEWER = {Naihuan Jing},
	DOI = {10.1108/EUM0000000002757},
	URL = {https://doi.org/10.1108/EUM0000000002757},
}

@article {Reiner-Stanton2010,
	AUTHOR = {Reiner, Victor and Stanton, Dennis},
	TITLE = {{$(q,t)$}-analogues and {${\rm GL}_n(\mathbb F_q)$}},
	JOURNAL = {J. Algebraic Combin.},
	FJOURNAL = {Journal of Algebraic Combinatorics. An International Journal},
	VOLUME = {31},
	YEAR = {2010},
	NUMBER = {3},
	PAGES = {411--454},
	ISSN = {0925-9899},
	MRCLASS = {05E45 (05A10 05A30 20G40 33D15)},
	MRNUMBER = {2610291},
	MRREVIEWER = {Riccardo Biagioli},
	DOI = {10.1007/s10801-009-0194-z},
	URL = {https://doi.org/10.1007/s10801-009-0194-z},
}

@article {LewisReinerStanton2017,
	AUTHOR = {Lewis, J. and Reiner, V. and Stanton, D.},
	TITLE = {Invariants of {${\rm GL}_n(\mathbb F_q)$} in polynomials modulo
	{F}robenius powers},
	JOURNAL = {Proc. Roy. Soc. Edinburgh Sect. A},
	FJOURNAL = {Proceedings of the Royal Society of Edinburgh. Section A.
	Mathematics},
	VOLUME = {147},
	YEAR = {2017},
	NUMBER = {4},
	PAGES = {831--873},
	ISSN = {0308-2105},
	MRCLASS = {13A50 (13D40)},
	MRNUMBER = {3681566},
	MRREVIEWER = {Kenneth A. Brown},
	DOI = {10.1017/S0308210516000366},
	URL = {https://doi.org/10.1017/S0308210516000366},
}

@article {Kuhn1986,
    AUTHOR = {Kuhn, N. J. and Mitchell, S. A.},
     TITLE = {The multiplicity of the {S}teinberg representation of {${\rm
              GL}\sb n{\bf F}\sb q$} in the symmetric algebra},
   JOURNAL = {Proc. Amer. Math. Soc.},
  FJOURNAL = {Proceedings of the American Mathematical Society},
    VOLUME = {96},
      YEAR = {1986},
    NUMBER = {1},
     PAGES = {1--6},
      ISSN = {0002-9939},
     CODEN = {PAMYAR},
   MRCLASS = {20G40 (20G05 20J06 55R40 55S10)},
  MRNUMBER = {813797 (87h:20084)},
       DOI = {10.2307/2045639},
       URL = {http://dx.doi.org/10.2307/2045639},
}

@Article{Hewett96,
	author = {Hewett, T. J.},
	title = {Modular invariant theory of parabolic subgroups of {${\rm               GL}\sb n({\bf F}\sb q)$} and the associated {S}teenrod               modules},
	journal = {Duke Math. J.},
	fjournal = {Duke Mathematical Journal},
	volume = 82,
	year = 1996,
	number = 1,
	pages = {91--102},
	issn = {0012-7094},
	coden = {DUMJAO},
	mrclass = {13A50 (15A72 20G05 55S10)},
	mrnumber = {1387223 (97c:13002)},
	mrreviewer = {Frank D. Grosshans},
	doi = {10.1215/S0012-7094-96-08204-6},
	url = {http://dx.doi.org/10.1215/S0012-7094-96-08204-6}
}

@Article{Sin89,
	author = {Singer, William M.},
	title = {The transfer in homological algebra},
	journal = {Math. Z.},
	fjournal = {Mathematische Zeitschrift},
	volume = 202,
	year = 1989,
	number = 4,
	pages = {493--523},
	issn = {0025-5874},
	coden = {MAZEAX},
	mrclass = {55T15 (55S10)},
	mrnumber = {MR1022818 (90i:55035)},
	mrreviewer = {Donald M. Davis},
	doi = {10.1007/BF01221587},
	url = {http://dx.doi.org/10.1007/BF01221587}
}

@Article{Mui75,
	author = {Huynh Mui},
	title = {Modular invariant theory and cohomology algebras of symmetric               groups},
	journal = {J. Fac. Sci. Univ. Tokyo Sect. IA Math.},
	fjournal = {Journal of the Faculty of Science. University of Tokyo.               Section IA. Mathematics},
	volume = 22,
	year = 1975,
	number = 3,
	pages = {319--369},
	issn = {0040-8980},
	mrclass = {20J05},
	mrnumber = {MR0422451 (54 \#10440)},
	mrreviewer = {A. Babakhanian}
}

@Article{Dickson11,
	author = {Dickson, Leonard Eugene},
	title = {A fundamental system of invariants of the general modular linear group with a solution of the form problem},
	journal = {Trans. Amer. Math. Soc.},
	fjournal = {Transactions of the American Mathematical Society},
	volume = 12,
	year = 1911,
	number = 1,
	pages = {75--98},
	issn = {0002-9947},
	coden = {TAMTAM},
	mrclass = {13A50},
	mrnumber = {MR1500882}
}

@book {NS02,
    AUTHOR = {Neusel, Mara D. and Smith, Larry},
     TITLE = {Invariant theory of finite groups},
    SERIES = {Mathematical Surveys and Monographs},
    VOLUME = {94},
 PUBLISHER = {American Mathematical Society, Providence, RI},
      YEAR = {2002},
     PAGES = {viii+371},
      ISBN = {0-8218-2916-5},
   MRCLASS = {13A50 (55S10)},
  MRNUMBER = {1869812},
MRREVIEWER = {Frank\ D.\ Grosshans},
       DOI = {10.1086/342122},
       URL = {https://doi.org/10.1086/342122},
}

\end{document}